\documentclass{amsart}
\usepackage[foot]{amsaddr} 
\usepackage[utf8]{inputenc}
\usepackage{csquotes}
\usepackage[greek,english]{babel}
\usepackage{polski}

\usepackage{tikz}
\usetikzlibrary{decorations.pathmorphing}

\usepackage{subcaption}
\usepackage{soul}

\usepackage{graphicx}
\usepackage[margin=1in]{geometry} 

\usepackage{amsthm}
\usepackage{amssymb}
\usepackage{amsfonts}
\usepackage{amsmath}

\newcommand{\norm}[1]{\left\lVert#1\right\rVert}

\usepackage{algorithm}
\usepackage{algpseudocode}

\usepackage{hyperref}
\usepackage[noabbrev, capitalize]{cleveref} 
\crefalias{algo}{Algorithm}

\usepackage{xcolor}
\usepackage{tcolorbox}

\newtheorem{theorem}{Theorem}[section]
\newtheorem{corollary}[theorem]{Corollary}
\newtheorem{lemma}[theorem]{Lemma}
\newtheorem{proposition}[theorem]{Proposition}

\theoremstyle{definition}
\newtheorem{definition}[theorem]{Definition}
\theoremstyle{remark}
\newtheorem{remark}[theorem]{Remark}
\newtheorem{example}[theorem]{Example}

\theoremstyle{definition}

\crefname{equation}{equation}{equation} 

\DeclareFontFamily{U}{mathx}{\hyphenchar\font45}
\DeclareFontShape{U}{mathx}{m}{n}{
      <5> <6> <7> <8> <9> <10>
      <10.95> <12> <14.4> <17.28> <20.74> <24.88>
      mathx10
      }{}
\DeclareSymbolFont{mathx}{U}{mathx}{m}{n}
\DeclareMathSymbol{\bigtimes}{1}{mathx}{"91}

\title[Tractable Schrödinger Equations for sparse BCOT]{
Tractable Schrödinger Equations for sparse \\ bicausal optimal transport}

\author{Linn Engström$^\dagger$ and Sigrid Källblad$^\dagger$}
\address{$^\dagger$Department of Mathematics, KTH Royal Institute of Technology, 100 44 Stockholm, Sweden.}
\email{linneng@kth.se, sigrid.kallblad@math.kth.se}

\thanks{The authors thank the audiences at the JFRP workshop (June 24--26, 2026, Berlin), at the 13th Bachelier World Congress (June 29--July 3 2026, Bologna), at the International Conference of Computational Finance 2026 (September 1--4 2026, Oxford), and at the Workshop in Stochastic Control (November 20, 2026, Stockholm) for insightful questions and comments on this work. The second author gratefully acknowledges financial support from the Swedish Research Council (VR) under grant 2020-03449.}

\begin{document}

\begin{abstract}
    We consider a class of entropy regularized bicausal optimal transport problems and give a low-dimensional version of their Schrödinger equations. Such multiperiod problems typically suffers from the curse of dimensionality, but by providing a Markovization-type of result we show 
    how they can be identified with a new family of entropy regularized problems, which are sparse. By modifying the classical duality arguments for constrained optimal transport to suit our sparse setting, we show how these structures translate to the dual side, giving rise to a novel entropic dual problem whose optimal solutions are characterized by low-dimensional bicausal Schrödinger equations.
\end{abstract}

\maketitle

\section{Introduction} \label{sec:intro}
The bicausal optimal transport (BCOT) problem has in the last decade come forward as an attractive alternative to classical optimal transport (OT) theory for the dynamic setting; by incorporating additional causality constraints into the OT problem, one obtains a version of the problem which correctly takes the structure resulting from the flow of information into account. As a result, there is a surge for computational methods for efficiently addressing such BCOT problems, and for understanding what additional assumptions are needed to do so --- it turns out that general BCOT problems, like many other multiperiod OT problems, suffer from the curse of dimensionality. They are therefore difficult to handle computationally, especially when formulated over a large number of periods.

Inspired by recent advances in the computational theory for large multiperiod OT problems, we here consider BCOT problems where the given marginal laws are Markov probability measures and where the cost function has a certain separable structure. We demonstrate how these assumptions can be exploited for inducing sparse structures to the problem, also in the presence of a regularizing entropy term. By translating these sparse structures to the dual side, we provide a ``low-dimensional version'' of the bicausal Schrödinger equations, where each individual equation involves variables corresponding to at most two subsequent time points. These equations are dual optimality conditions for the entropy regularized BCOT problem, and may thus be used as a starting point for an efficient implementation of the bicausal version of Sinkhorn's algorithm, previously introduced by Eckstein and Pammer \cite{EcksteinPammer2024}.

\subsection*{Background and overview of the literature}
The OT problem is an old problem, originating in the seminal work by Monge and Kantorovich. Given two ``nice'' spaces $\mathcal{X}$ and $\mathcal{Y}$ --- each equipped with a probability measure $\mu$ and $\nu$, respectively --- and a cost function $c: \mathcal{X} \times \mathcal{Y} \rightarrow \mathbb{R}$, it amounts to finding a probability measure on the product space $\mathcal{X} \times \mathcal{Y}$ which minimizes the total associated cost, while respecting the given marginal laws. Mathematically, this is put as 
\begin{align*} 
    \inf_{\pi \in \Pi(\mu, \nu)} \int c(x,y) \pi(\mathrm{d} x, \mathrm{d} y),
\end{align*}
where $\Pi(\mu, \nu)$ denotes the set of couplings of the given marginals, $\mu$ and $\nu$. We refer to the works by Brenier \cite{Brenier1991}, McCann \cite{McCann1995}, and Gangbo and McCann \cite{GangboMcCann1996} for examples of modern developments of this problem, and to Villani \cite{Villani2003} for an overview; its numerous variants and generalizations include multimarginal OT (see, for example, R\"{u}schendorf \cite{Ruschendorf1995}), unbalanced OT (see Liero, Mielke and Savaré \cite{LieroMielkeSavare2018}), weak OT (see Gozlan et al. \cite{GozlanRobertoSamsonTetali2017}), martingale OT (see Beiglböck et al. \cite{BeiglböckHenry-LaborderePenkner2013}, and Galichon et al. \cite{GalichonHenry-LabordereTouzi2014}), and many more. Apart from giving rise to fascinating theoretical developments, OT theory has also found a plethora of uses in modern applied mathematics; it turns out that many real-world phenomena can be modeled or investigated using this theory.

Practically interesting OT problems are typically very large in terms of the number of variables used (when restricting to a finite grid); this made them difficult to handle computationally, using traditional linear programming methods. The vast adoption of OT techniques in applied mathematics has thus been accelerated by recent developments of computational methods for such problems, among which entropic regularization, introduced by Cuturi \cite{Cuturi2013} --- see also the work by Benamou et al. \cite{BenamouCarlierNennaPeyre2015}, Altschuler et al. \cite{AltchulerNiled-WeedRigollet2017}, and Genevay et al. \cite{GenevayChizatBachCuturiPeyre2019} --- is the most prominent. Adding a regularizing entropy term renders the OT problem a strictly convex optimization problem, whose dual problem contains considerably fewer variables than the original problem. Moreover, any optimal solution to the entropic dual problem is characterized by relatively simple formulas, called the Schrödinger equations, 
\begin{equation*}
\begin{aligned}
    e^{-f(x)} &= \int_{\mathcal{Y}} e^{g(y) - c(x,y)} \nu(\mathrm{d} y), \\
    e^{-g(y)} &= \int_{\mathcal{X}} e^{f(x) - c(x,y)} \mu(\mathrm{d} x), 
\end{aligned} 
\quad x \in \mathcal{X}, 
\; y \in \mathcal{Y},
\end{equation*}
which can be efficiently evaluated in practice. By iteratively updating estimates of the optimal dual variables according to the Schrödinger equations, one can thus formulate an efficient coordinate dual ascent-type of algorithm for computing the optimal solution of the entropy regularized OT problem; this algorithm is in an OT context referred to as Sinkhorn's algorithm, and we refer the reader to the lecture notes by Peyré and Cuturi \cite{PeyreCuturi2019} and by Nutz \cite{Nutz2022} for more details. While entropic regularization has turned out to be very efficient for handling OT problems formulated over one period, it is typically not enough for also addressing problems formulated over many periods. The number of variables then becomes too large, and one must therefore combine entropic regularization with the exploitation of sparse structures inherent in the problem. Elvander et al. \cite{ElvanderHaaslerJakobssonKarlsson2020}, Fan et al. \cite{FanHaaslerKarlssonChen2022}, and Haasler et al. \cite{HaaslerRinghChenKarlsson2021} showed how this can be done for multimarginal OT problems (where one marginal typically corresponds to one time point) when the cost function decouples according to an underlying graph. In previous work, see \cite{EngstromKallbladKarlsson2025}, the current authors extended these ideas to a family of multimarginal martingale OT problems by relaxing the additional martingale constraint, hence reducing the path dependency of the problem and rendering it sparse.

We are here interested in a bimarginal, multiperiod setting --- that is, $\mathcal{X}$ and $\mathcal{Y}$ are of the form $\mathcal{X} = \mathcal{X}_1 \times \dots \times \mathcal{Y}_T$ and $\mathcal{Y} = \mathcal{Y}_1 \times \dots \times \mathcal{Y}_T$, respectively, for a finite time horizon $T \in \mathbb{N}$. Loosely speaking, a probability measure, say $\pi$, on the product space $\mathcal{X} \times \mathcal{Y}$ is said to be \emph{causal} if at any time point $t \in \{1, 2, \dots , T\}$ the law of the variable $y_t \in \mathcal{Y}_t$ under $\pi$ is independent of the future $(x_{t+1}, \dots , x_{T}) \in \mathcal{X}_{t+1} \times  \dots \times \mathcal{X}_{T}$ of the variable $x \in \mathcal{X}$, given that the history $(x_1, \dots , x_{t}) \in \mathcal{X}_1 \times \dots \times \mathcal{X}_{t}$ of $x$ up to time $t$ is known; the probability measure $\pi$ is said to be  \emph{bicausal} if this also holds with the roles of $x$ and $y$ reversed. The requirement that a transport plan should be causal thus implies that at any given time point one should decide where to allocate mass, based only on the information available at that time point --- one cannot look into the future. This idea dates back at least to Yamada and Watanabe \cite{YamadaWatanabe1971} (see also Kurtz \cite{Kurtz2007}) and was popularized by Lassalle \cite{Lassalle2018}, who named the resulting problem a causal OT (COT) problem; the symmetric notion of bicausal transport plans was, to the best of our knowledge, introduced by R{\"u}schendorf \cite{Ruschendorf1985}. Backhoff et al. \cite{BackhoffBeglbockYiqingZalashko2017} explored the recursive properties of the COT problem and of its symmetric analogue, the bicausal OT (BCOT) problem, and provided dynamic programming principles where each problem instance can be viewed as an unconstrainted, bimarginal OT problem; Pflug and Pichler \cite{PflugPichler2012, PlugPichler2014} introduced the related ``nested distance'' independently of the above-mentioned developments. Duality and dual attainment was recently established by Kr\v{s}ek and Pammer \cite{KrsekPammer2025} for COT and BCOT problems under very general assumptions. The BCOT literature is today vast and fast-growing, and recent generalizations include multicausal OT, a ``multimarginal version'' of BCOT introduced by Acciaio, Kr\v{s}ek and Pammer \cite{AcciaioKrsekPammer2025} (see also \cite{KrsekPammer2025}), who explored its connection to the adapted Wasserstein barycenter problem. See Bion-Nadal and Talay \cite{Bion-NadalTalay2019} (cf. also \cite{BackhoffKallbladRobinson2025}) for BCOT problems featuring laws of SDEs. Cheridito and Eckstein \cite{ChereditoEckstein2025} considered COT and BCOT problems where causality is defined using general directed acyclical graphs (DAGs), rather than the usual (linear) temporal structure; these ideas have been further developed by Obłój and Tuchilus \cite{OblojTuchilus2026}. We also mention the work by Backhoff et al. \cite{BackhoffBeiglbockEderPichler2020}, Beiglböck, Pammer and Schrott \cite{BeiglbockPammerSchrott2025}, and Pammer \cite{Pammer2024}. Applications of COT and BCOT theory includes mathematical finance (see, for example, the work by Glanzer, Pflug and Pichler \cite{GlanzerPflugPichler2019}, Backhoff et al. \cite{BackhoffBartlBeiglbockEder2020}, Bartl and Wiesel \cite{BartlWiesel2023}, and Jiang and Obłój \cite{JiangObloj2025}; see also \cite{AcciaioKrsekPammer2025}), machine learning (see, for example, Xu et al. \cite{XuWenliangMunnAcciaio2020}, Acciaio, Kratsios and Pammer \cite{AcciaioKratsiosPammer2024}, and Acciaio, Eckstein and Hou \cite{AcciaioEcksteniHou2026}), and mathematical statistics (see, for example, the work by Larsson, Park and Wiesel \cite{LarssonParkWiesel2026} and Blanchet, Wiesel and Zhang \cite{BlanchetWieselZhang2026}).

Early computational methods for BCOT problems relied on exploitation of the recursive structure inherent in the problem (cf. \cite{BackhoffBeglbockYiqingZalashko2017}); for example, \cite[Algorithm 2.1]{PlugPichler2014} is based on this idea, and solves each problem instance of the backward recursion as a linear programming problem. A similar strategy was used by Pichler and Weinhardt \cite{PichlerWeinhardt2022}, who applied entropic regularization to each problem instance of the backward recursion separately, in order to approximately compute it via Sinkhorn's algorithm. An important step forward was taken by Eckstein and Pammer \cite{EcksteinPammer2024}, who established a comprehensive theoretical foundation for applying entropic regularization to COT and BCOT problems. Amongst their many contributions is a causal and bicausal version of the Schrödinger equations; they also showed that a causal and bicausal version of Sinkhorn's algorithm converges to the optimal solution of the entropy regularized (B)COT problem. Bayraktar and Han \cite{BayraktarHan2025} recently provided a fitted value iteration (FVI) method for BCOT problems, which exploits the recursive structure of such problems in combination with methods from reinforcement learning. Cao et al. \cite{CaoHoekstraXuXuZhang2026} removed the marginal and bicausal constraints altogether, using the relative entropy to penalize any deviations from them, before applying a policy gradient method.

\subsection*{Our contribution}
The goal of this work is to complement the work of \cite{EcksteinPammer2024} by providing a low-dimensional version of the bicausal Schrödinger equations that are tractable for practical computations, and to demonstrate how Markovian structures in the given marginal laws and in the cost function enable this reduction of dimension. To achieve this goal, we make a threefold contribution. First, we show that when the cost function is of the form 
\begin{align} \label{eqn:assumption_c}
    c(x,y) = \sum_{t=2}^T c_t(x_{t-1}, x_t, y_{t-1}, y_t), \quad (x,y) \in \mathcal{X} \times \mathcal{Y},
\end{align}
for a family of functions $c_t : \mathcal{X}_{t-1} \times \mathcal{X}_t \times \mathcal{Y}_{t-1} \times \mathcal{Y}_t \rightarrow \mathbb{R}$, 
and when the given marginal laws are Markov probability measures, the (entropy regularized) BCOT problem may be identified with an (entropy regularized) relaxed version of the problem, which is sparse. Specifically, we introduce a novel set of probability measures on the product space --- we refer to
this set of probability measures as the relaxed bicausal couplings --- and define two problems, the (entropy regularized) relaxed bicausal OT (RBCOT) problem, by minimizing the (entropy regularized) cost functional over the set of relaxed bicausal couplings. This is a Markovization-type of result, which, to the best of our knowledge, is the first of its kind to address also entropy regularized problems. Second, we provide novel dual problems to the (entropy regularized) BCOT problems, and show that strong duality holds. Our dual problems are formulated by taking a supremum over a class of functions of the form \eqref{eqn:assumption_c}, and strong duality is achieved by modifying the classical arguments from constrained OT to suit our sparse setting; specifically, we provide a novel version of the Kantorovich OT duality where the infimum is taken over a set of probability measures satisfying a certain sequential coupling property, and where the supremum is taken over a set of functions which are of the form \eqref{eqn:assumption_c}. We also provide a new variational representation of the relative entropy, specifically for Markov probability measures. Third, we give a low-dimensional version of the bicausal Schrödinger equations which allows for efficient practical implementation, and show that these equations are necessary and sufficent optimalilty conditions for the above-mentioned dual of the entropy regularized BCOT problem. Our equations are aligned with the equations given in \cite{EcksteinPammer2024}, after imposing said assumptions on the cost function and on the given marginals. We also show that a solution to the entropy regularized BCOT problem can be obtained from a solution to these equations. These three contributions yield together \cref{thm:main_thm}, which is the main result of our work. Since technical developments are not the main focus of this work, but rather matters of a more practical nature, our aim is to keep the technical work to a minimum, and we therefore restrict ourselves to the case when for each $t \in \mathbb{T}$ the sets $\mathcal{X}_t$ and $\mathcal{Y}_t$ are compact subsets of $\mathbb{R}$.

\subsection*{Structure of the article}
In \cref{sec:preliminaries} we specify the notation and conventions used in this article, before recalling some important definitions. We then state the BCOT and the entropy regularized BCOT problems, respectively. In \cref{sec:problem_reformulation} we introduce the relaxed bicausal couplings, show that it is a convex and weakly compact set, and characterize its elements both in terms of properties of the regular conditional probabilities, and in terms of integration against a certain set of test functions. The remainder of \cref{sec:problem_reformulation} is devoted to showing that the (entropy regularized) RBCOT and BCOT problems are equivalent when the given marginal laws are Markov probability measures and the cost function is of the form \eqref{eqn:assumption_c}. \Cref{sec:duality} is devoted to giving the dual problems of the RBCOT problem and the entropy regularized RBCOT problem, respectively, and to show that strong duality holds in both cases. In \Cref{sec:optimality_conditions} we finally provide the low-dimensional bicausal Schrödinger equations and show that they are necessary and sufficient optimality conditions for the dual of the entropy regularized RBCOT problem --- the recursive properties of the problems come into play when doing so. In \cref{sec:summary_and_discussion} we provide the main result of this work, \cref{thm:main_thm}, which summarizes the results of the previous sections. We conclude by mentioning some possible directions for future work. \Cref{app:auxiliary results} contains some additional technical results, including the novel version of the Kantorovich OT duality (cf. \cref{prop:Markovian_Kantorovich_duality}) and the variational representation of relative entropy for Markov probability measures (cf. \cref{prop:var_repr}), and \cref{app:additional proofs} collects various proofs.

\section{Preliminaries} \label{sec:preliminaries}
In this section we introduce the notation used throughout this article, as well as the formal definitions needed; in particular, we define the bicausal probability measures, the Markov probability measures, and the separable functions. We also state the main problems of interest in this work, namely, the BCOT problem and its entropy regularized version.

\subsection{Notation and conventions} \label{sec:notation and conventions}
	We let $\mathbb{R}$ and $\mathbb{N}$ denote the sets of real numbers and positive integers, respectively. We let $T \in \mathbb{N}$ denote a fixed time horizon, and write $\mathbb{T} := \{ 1, 2, \dots , T \}$ and $\mathbb{T}_{\backslash 1} := \{2, 3, \dots , T \}$. For $t \in \mathbb{T}$ we let the compact sets $\mathcal{X}_t, \mathcal{Y}_t \subset \mathbb{R}$ each be equipped with the Euclidean subspace topology and the Borel $\sigma$-algebras $\mathcal{B}(\mathcal{X}_t)$ and $\mathcal{B}(\mathcal{Y}_t)$, respectively. For index sets $A,B \subseteq \mathbb{T}$, the product spaces $\mathcal{X}_A := \prod_{t \in A} \mathcal{X}_t$, $\mathcal{Y}_B := \prod_{t \in B} \mathcal{Y}_t$ and $\mathcal{X}_A \times \mathcal{Y}_B$ are defined as the Cartesian products endowed with their respective product topologies and the associated Borel $\sigma$-algebras, $\mathcal{B}(\mathcal{X}_A)$, $\mathcal{B}(\mathcal{Y}_B)$ and $\mathcal{B}(\mathcal{X}_A \times \mathcal{Y}_B)$.  Integrals that are written without explicitly stating the domain of integration are to be understood as integrals over the set $\mathcal{X} \times \mathcal{Y}$, that is, $\int = \int_{\mathcal{X} \times \mathcal{Y}}$. In all other cases, the domain of integration is specified.
	
	For two time points $t_1, t_2 \in \mathbb{T}$ such that $t_1 < t_2$, we use the notation $t_1:t_2 := \{t_1, t_1 + 1, \dots , t_2 - 1, t_2\}$; accordingly,  the product space $\mathcal{X}_{t_1} \times \dots \times \mathcal{X}_{t_2}$ is denoted by $\mathcal{X}_{t_1:t_2}$, and similarly for $\mathcal{Y}_{t_1:t_2}$. An element belonging to $\mathcal{X}_{t_1:t_2}$ is typically denoted by $x_{t_1:t_2}$, and similarly for the $\mathcal{Y}$-coordinates, and elements without subscripts belong to $\mathcal{X}$ or $\mathcal{Y}$. The index zero will be used as a dummy index; we let $0 := \emptyset$ be a distinguished symbol and identify for $A \subseteq \mathbb{T}$ the set $\mathcal{X}_A \times \mathcal{Y}_0 := \mathcal{X}_A$, and similarly $\mathcal{X}_0 \times \mathcal{Y}_A := \mathcal{Y}_A$.

	For index sets $A,B \subseteq \mathbb{T}$, we let $\mathcal{P}(\mathcal{X}_A)$, $\mathcal{P}(\mathcal{Y}_B)$ and $\mathcal{P}(\mathcal{X}_A \times \mathcal{Y}_B)$ denote the sets of probability measures on $\mathcal{X}_A$, $\mathcal{Y}_B$ and $\mathcal{X}_A \times \mathcal{Y}_B$, respectively, each equipped with the corresponding weak topology, and let $\pi_{A,B}$ denote the projection of a measure $\pi \in \mathcal{P}(\mathcal{X} \times \mathcal{Y})$ onto the space $\mathcal{X}_A \times \mathcal{Y}_B$ --- that is, $\pi_{A,B}(\mathrm{d} x_A, \mathrm{d} x_B) = \int_{\mathcal{X}_{A^\mathsf{c}} \times \mathcal{Y}_{B^\mathsf{c}}} \pi(\mathrm{d} x, \mathrm{d} y) $, where $A^\mathsf{c} = \mathbb{T} \backslash A$ and similarly for $B^\mathsf{c}$. Analogously, we let $\mu_A(\mathrm{d} x_A) := \int_{\mathcal{X}_{A^\mathsf{c}}} \mu(\mathrm{d} x)$ and similarly for $\nu_B$ and $\mathcal{Y}_B$. For any probability measure $\pi$ on the product space $\mathcal{X} \times \mathcal{Y}$ we denote by $\pi_{1:T,0}$ the marginal of $\pi$ on $\mathcal{X}$ and by $\pi_{0,1:T}$ the marginal of $\pi$ on $\mathcal{Y}$.

     Let $C \subseteq A^\mathsf{c}$. Since the set $\mathcal{X}_C$ is Borel, there exists a regular conditional probability $\mu_A^{\mathcal{X}_C}$ such that $\mu_{A \cup C} = \mu_C \otimes \mu_{A}^{\mathcal{X}_C}$, uniquely defined up to $\mu_C$-null events and  $\mu_C$-a.e. equal to a measurable kernel from $\mathcal{X}_C$ to $ \mathcal{P}(\mathcal{X}_A)$ (see, for example, \cite[Theorem 8.5]{Kallenberg2021}). By similar arguments, there exists for $D \subseteq B^\mathsf{c}$ and $\pi \in \mathcal{P}(\mathcal{X} \times \mathcal{Y})$ regular conditional probabilities $\nu_B^{\mathcal{Y}_D}$ and $\pi_{A,B}^{\mathcal{X}_C, \mathcal{Y}_D}$ such that $\nu_{B \cup D} = \nu_D \otimes \nu_B^{\mathcal{Y}_D}$ and $\pi_{A\cup C, B\cup D} = \pi_{C, D} \otimes \pi_{A,B}^{\mathcal{X}_C, \mathcal{Y}_D}$, uniquely defined up to $\nu_D$-null (resp. $\pi_{C,D}$-null) events and $\nu_D$-a.e. (resp. $\pi_{C,D}$-a.e.) equal to a measurable kernel from $\mathcal{Y}_D$ to $\mathcal{P}(\mathcal{Y}_B)$ (resp. from $\mathcal{X}_C \times \mathcal{Y}_D$ to $\mathcal{P}(\mathcal{X}_A \times \mathcal{Y}_B)$). Using the notational conventions given above gives that measures $\pi \in \mathcal{P}(\mathcal{X} \times \mathcal{Y})$, $\mu \in \mathcal{P}(\mathcal{X})$ and $\nu \in \mathcal{P}(\mathcal{Y})$ are disintegrated as 
     \begin{subequations}
     \begin{align}
          \pi
         &= \pi_{1,1} \otimes \pi_{2,2}^{\mathcal{X}_{1}, \mathcal{Y}_{1}} \otimes \dots \otimes \pi_{T,T}^{\mathcal{X}_{1:T-1}, \mathcal{Y}_{1:T-1}}, \label{eqn:standard_disintegration} \\
         \mu
         &= 
         \mu_1
         \otimes
         \mu_{2}^{\mathcal{X}_{1}}
         \otimes \dots \otimes 
         \mu_{T}^{\mathcal{X}_{1:T-1}}, \label{eqn:standard_disintegration_mu} \\
         \nu
         &= 
         \nu_1 
         \otimes \nu_{2}^{\mathcal{Y}_{1}} \otimes 
         \dots \otimes 
         \nu_{T}^{\mathcal{Y}_{1:T-1}}, \nonumber 
     \end{align}
      \end{subequations}
	 respectively, and that we may write
	 \begin{align*}
	 	\pi_{1:T,0} = \pi_{1,0} \otimes \pi_{2,0}^{\mathcal{X}_1, \mathcal{Y}_0} \otimes \dots \otimes \pi_{T,0}^{\mathcal{X}_{1:T-1}, \mathcal{Y}_0}, 
	 \end{align*}
	 and similarly for the other marginal, $\pi_{0,1:T}$. With slight abuse of notation, we will sometimes write 
     \begin{align*}
     	\mu_A^{x_C}(\cdot) := \mu_A^{\mathcal{X}_C}(x_C)(\cdot),   
     \end{align*}
     for a specific path $x_C \in \mathcal{X}_C$, and similarly for $\nu_B^{y_D}(\cdot)$ and $\pi_{A,B}^{x_C, y_D}(\cdot)$ with $ y_D \in \mathcal{Y}_D$.

    We let $C_b(\mathcal{X}_A \times \mathcal{Y}_B)$ denote the set of real-valued, bounded and continuous functions on the product space $\mathcal{X}_A \times \mathcal{Y}_B$, and let $L_b^1(\mathcal{X}_A \times \mathcal{Y}_B)$ denote the set of real-valued, bounded and $(\mu \otimes \nu )_{A,B}$-integrable functions on the same space. The analoguous notation is used for functions defined on the sets $\mathcal{X}_A$ and $\mathcal{Y}_B$, respectively.

\subsection{Definitions}  \label{sec:definitions}
We now recall some definitions that will be used extensively throughout this article.

Several equivalent definitions\footnote{We refer the reader to, for example, \cite{AcciaioBackhoffJia2021, BackhoffBeglbockYiqingZalashko2017, Lassalle2018} for alternative definitions of causal probability measures.} of causal and bicausal probability measures exist in the literature; the following definition\footnote{Repeated application of the chain rule of conditional independence (see, for example, \cite[Theorem 8.12]{Kallenberg2021}) shows that  \cref{def:bicausal} is equivalent to the definition given in \cref{sec:intro}.} (see, for example, \cite{EcksteinPammer2024}; also compare with the characterization given in \cref{prop:charcterization_bc_cplngs} below) is enough for our purposes. 
\begin{definition}[Bicausal probability measure] \label{def:bicausal}
	A probability measure $\pi \in \mathcal{P}(\mathcal{X} \times \mathcal{Y})$ is \emph{bicausal} if, for $t \in \mathbb{T}_{\backslash 1}$, it satisfies
	\begin{subequations} \label{eqn:def_bicausal}
		\begin{align}
			& \pi_{t,0}^{\mathcal{X}_{1:t-1}, \mathcal{Y}_{1:t-1}} = \pi_{t,0}^{\mathcal{X}_{1:t-1}, \mathcal{Y}_0}, \label{eqn:def_bicausal_causal} \\
			& \pi_{0,t}^{\mathcal{X}_{1:t-1}, \mathcal{Y}_{1:t-1}} = \pi_{0,t}^{\mathcal{X}_{0}, \mathcal{Y}_{1:t-1}}
			\label{eqn:def_bicausal_anticausal},
		\end{align}
	\end{subequations}
	$\pi_{1:t-1, 1:t-1}$-a.e.. We denote the set of bicausal couplings of $\mu \in \mathcal{P}(\mathcal{X})$ and $\nu \in \mathcal{P}(\mathcal{Y})$ by $\Pi_{\text{bc}}(\mu, \nu)$.
\end{definition}
We follow the convention in the literature of referring to \eqref{eqn:def_bicausal_causal} as encoding causality, while \eqref{eqn:def_bicausal_anticausal} gives anticausality. It is straightforward to check that the independent coupling $\mu \otimes \nu$ belongs to the set $\Pi_{\text{bc}}(\mu, \nu)$ for any laws $\mu \in \mathcal{P}(\mathcal{X})$ and $\nu \in \mathcal{P}(\mathcal{Y})$, and hence the set of bicausal couplings is nonempty. Moreover, it is characterized by the following result\footnote{The statement of \cref{prop:charcterization_bc_cplngs} has here been adapted to suit our setting and notation.}.

\begin{proposition}[\cite{BackhoffBeglbockYiqingZalashko2017}, Proposition 5.1] \label{prop:charcterization_bc_cplngs}
Let $\mu \in \mathcal{P}(\mathcal{X})$ and $\nu \in \mathcal{P}(\mathcal{Y})$. If $\pi \in \Pi_{\text{bc}}(\mu, \nu)$ is disintegrated as in \eqref{eqn:standard_disintegration}, then the following conditions on the initial law and on the regular conditional probabilities hold:
\begin{align}
    &\pi_{1,0} = \mu_1, \quad \pi_{0,1} = \nu_1, && 
    \nonumber \\
    & \pi_{t,0}^{\mathcal{X}_{1:t-1}, \mathcal{Y}_{1:t-1}} = \mu_t^{\mathcal{X}_{1:t-1}}, & \pi_{0,t}^{\mathcal{X}_{1:t-1}, \mathcal{Y}_{1:t-1}} = \nu_t^{\mathcal{Y}_{1:t-1}}, \quad \pi_{1:t-1, 1:t-1}\text{-a.e.}, && t \in \mathbb{T}_{\backslash 1}. \label{eqn:prop_charcterization_bc_cplngs_kernels}
\end{align}
 Conversely, given an initial law and regular conditional probabilities satisfying the above, the measure $\pi$ constructed as in   \eqref{eqn:standard_disintegration} belongs to the set $\pi \in \Pi_{\text{bc}}(\mu, \nu)$.
\end{proposition}

The Markov property of probability measures will also play an important role in this work; we therefore give their definition.
\begin{definition}[Markov probability measure] \label{def:markov_prob_measure}
    A measure $\pi \in \mathcal{P}(\mathcal{X} \times \mathcal{Y})$ is called a \emph{Markov probability measure} on $\mathcal{X} \times \mathcal{Y}$ if for every $t \in \mathbb{T}_{\backslash 1}$ its regular conditional probabilities satisfy 
    \begin{align*}
        \pi_{t,t}^{\mathcal{X}_{1:t-1}, \mathcal{Y}_{1:t-1}}
        =
        \pi_{t,t}^{\mathcal{X}_{t-1}, \mathcal{Y}_{t-1}}, 
        \quad \pi_{1:t-1, 1:t-1} \text{-a.e.}
    \end{align*}
    The Markov property of probability measures on $\mathcal{X}$ (resp. on $\mathcal{Y}$) is defined analogously.  
\end{definition}
With slight abuse of terminology, we will simply write that a probability measure ``is Markov'' if it satisfies the above definition. We recall that a measure $\pi \in \mathcal{P}(\mathcal{X} \times \mathcal{Y})$ is Markov if and only if the regular conditional probabilities $\pi_{t,t}^{\mathcal{X}_{1:t-1}, \mathcal{Y}_{1:t-1}}$, given by the standard disintegration \eqref{eqn:standard_disintegration}, for $t \in \{3, 4, \dots , T \}$ $\pi_{1:t-1, 1:t-1}$-a.e. are independent of the variables $(x_{1:t-2}, y_{1:t-2}) \in \mathcal{X}_{1:t-2} \times \mathcal{Y}_{1:t-2}$ representing the past --- see this by noting that for any $\pi \in \mathcal{P}(\mathcal{X} \times \mathcal{Y})$ we may write
\begin{align} \label{eqn:kernels}
	 \pi_{t,t}^{\mathcal{X}_{t-1}, \mathcal{Y}_{t-1}}
	=
	\int_{\mathcal{X}_{1:t-2} \times \mathcal{Y}_{1:t-2}}
	\pi_{t,t}^{\mathcal{X}_{1:t-1}, \mathcal{Y}_{1:t-1}}
	\mathrm{d}
	\pi_{1:t-2,1:t-2}^{\mathcal{X}_{t-1}, \mathcal{Y}_{t-1}}, 
	\quad \pi_{t-1, t-1} \text{-a.e.},
	\quad t \in  \{3, 4, \dots , T \},
\end{align}
where the right-hand side equals $\pi_{t,t}^{\mathcal{X}_{1:t-1}, \mathcal{Y}_{1:t-1}}$ $\pi_{1:t-1, 1:t-1}$-a.e. if and only if this probability is independent of the variables $(x_{1:t-2}, y_{1:t-2}) \in \mathcal{X}_{1:t-2} \times \mathcal{Y}_{1:t-2}$; then it may be taken out of the integral.

We highlight that the set of \emph{Markov bicausal couplings} of $\mu \in \mathcal{P}(\mathcal{X})$ and $\nu \in \mathcal{P}(\mathcal{Y})$ --- that is, the set $\Pi_{\text{bc}}(\mu, \nu) \cap \{ \pi \in \mathcal{P}(\mathcal{X} \times \mathcal{Y}) : \pi \text{ is Markov} \}$ --- is non-empty if and only if both $\mu$ and $\nu$ are Markov. Indeed, since $\mu \otimes \nu \in \Pi_{\text{bc}}(\mu, \nu)$ the ``if''-direction is immediate. The converse follows by noting that for any Markov $\pi \in \Pi_{\text{bc}}(\mu, \nu)$, \cref{eqn:prop_charcterization_bc_cplngs_kernels} may be written $\pi_{t,0}^{\mathcal{X}_{t-1}, \mathcal{Y}_{t-1}} = \mu_t^{\mathcal{X}_{1:t-1}}$, $\pi_{1:t-1, 1:t-1}$-a.e., and similarly for the other coordinate, for $t \in \mathbb{T}_{\backslash 1}$. Since the left-hand side is independent of the variables $x_{1:t-2} \in \mathcal{X}_{1:t-2}$, so is the right-hand side; this implies that the marginal $\mu$ is a Markov probability measure on $\mathcal{X}$. Analogous arguments shows that $\nu$ is a Markov probability measure on $\mathcal{Y}$. A natural question to ask is whether all bicausal couplings of Markov marginal laws are themselves Markov probability measures on the product space --- the following example demonstrates that the answer to this question is no. 

\begin{example}[A bicausal probability measure with Markov marginals which is not Markov] For $t \in \{1, 2, 3\}$, let $\mathcal{X}_t, \mathcal{Y}_t := \{-1, 1\}$, let $\mathcal{X} := \mathcal{X}_1 \times \mathcal{X}_2 \times \mathcal{X}_3$ and similarly for $\mathcal{Y}$. Let $X$ and $Y$ be the canonical process on $\mathcal{X}$ and $\mathcal{Y}$, respectively, and let $\pi \in \mathcal{P}(\mathcal{X} \times \mathcal{Y})$ be such that $X_1, X_2$ and $X_3$ are independent under $\pi$,
\begin{align*}
    \pi(X_t = 1) = \pi(X_t = -1) = \frac{1}{2}, \quad t \in \{1,2,3\},
\end{align*}
and
\begin{align*}
    &\pi(Y_t = X_t) = 1, && t \in \{1,2\}, \\
    &\pi(Y_3 = X_1 X_3) = 1, && t = 3.
\end{align*}
It is immediate that $\text{Law}_\pi(X)$ is a Markov probability measure on $\mathcal{X}$, and that $\pi$ is bicausal. Moreover, note that $Y_1$ and $Y_3$ are independent under $\pi$ --- in particular this implies that $\text{Law}_\pi(Y)$ is a Markov probability measure on $\mathcal{Y}$. Note, however, that the probability measure $\pi$ is not Markov; indeed, 
\begin{align*}
    \text{Law}_\pi(X_3, Y_3 | X_2, Y_2) = \frac{1}{4}(\delta_{(-1,-1)} + \delta_{(1,1)} + \delta_{(-1,1)} + \delta_{(1,-1)}),
\end{align*}
but
\begin{align*}
    \text{Law}_\pi(X_3, Y_3 | X_1, Y_1, X_2, Y_2) =
    \begin{cases}
        \frac{1}{2}( \delta_{(-1,-1)} + \delta_{(1,1)}), & \text{if } X_1 = 1, \\
        \frac{1}{2}( \delta_{(-1,1)} + \delta_{(1,-1)}), & \text{if } X_1 = -1.
    \end{cases}
\end{align*}
\end{example}

An important class of functions in this work are the separable functions, which are defined as follows. 
\begin{definition}[Separable function]
    We say that a function $c: \mathcal{X} \times \mathcal{Y} \rightarrow \mathbb{R}$ is \emph{separable} on $\mathcal{X} \times \mathcal{Y}$ if it is of the form 
    \begin{align*}
        c(x,y) = \sum_{t=2}^T c_t(x_{t-1:t}, y_{t-1:t}), \quad (x , y )\in \mathcal{X} \times \mathcal{Y},
    \end{align*}
    for some functions $c_t : \mathcal{X}_{t-1:t} \times \mathcal{Y}_{t-1:t} \rightarrow \mathbb{R}$, $t \in \mathbb{T}_{\backslash 1}$. Similarly, we say that a function $f : \mathcal{X} \rightarrow \mathbb{R}$ is separable on $\mathcal{X}$ if it is of the form 
    \begin{align*}
        f(x) = \sum_{t=2}^T f_t(x_{t-1:t}), \quad x \in \mathcal{X},
    \end{align*}
    for some functions $f_t : \mathcal{X}_{t-1:t} \rightarrow \mathbb{R}$, $t \in \mathbb{T}_{\backslash 1}$. Separable functions on $\mathcal{Y}$ are defined analogously. 
\end{definition}
In particular, we will be interested in the following subsets of the set of separable functions: 
    \begin{align*}
        SC_b(\mathcal{X} \times \mathcal{Y})
        &:=
        \bigg \{
        c \in C_b(\mathcal{X} \times \mathcal{Y}) :
        c = \sum_{t=2}^T c_t, \quad c_t \in L_b^1(\mathcal{X}_{t-1:t} \times \mathcal{Y}_{t-1:t}), \quad t \in \mathbb{T}_{\backslash 1}
        \bigg \}, \\
        SL_b^1(\mathcal{X} \times \mathcal{Y})
        &:=
        \bigg \{
        c \in L_b^1(\mathcal{X} \times \mathcal{Y}) :
        c = \sum_{t=2}^T c_t, \quad c_t \in L_b^1(\mathcal{X}_{t-1:t} \times \mathcal{Y}_{t-1:t}), \quad t \in \mathbb{T}_{\backslash 1}
        \bigg \},
    \end{align*}
    respectively, and
    \begin{align*}
        SC_b(\mathcal{X})
        &:=
        \bigg \{
        f \in C_b(\mathcal{X}) :
        f = \sum_{t=2}^T f_t, \quad f_t \in L_b^1(\mathcal{X}_{t-1:t} ), \quad t \in \mathbb{T}_{\backslash 1}
        \bigg \}, \\
        SL_b^1(\mathcal{X})
        &:=
        \bigg \{
        f \in L_b^1(\mathcal{X}) :
        f = \sum_{t=2}^T f_t, \quad f_t \in L_b^1(\mathcal{X}_{t-1:t} ), \quad t \in \mathbb{T}_{\backslash 1}
        \bigg \};
    \end{align*}
    the sets $SC_b(\mathcal{Y})$ and $ SL_b^1(\mathcal{Y})$ are defined analogously.

\begin{remark}
Note that the representation of a separable function is non-unique; indeed, let $f$ be a separable function on $\mathcal{X}$, given by a representation $f = \sum_{t=2}^T f_t$ for some functions $f_t : \mathcal{X}_{t-1:t} \rightarrow \mathbb{R}$, $t \in \mathbb{T}_{\backslash{1}}$. For some $j \in \{2, \dots , T-1\}$, let the function $\phi : \mathcal{X}_j \rightarrow \mathbb{R}$, and define a family of functions $\tilde{f}_2, \dots, \tilde{f}_T$ via
\begin{align*}
    \tilde{f}_t 
    :=
    \begin{cases}
        f_t,        & t \notin \{j, j+1 \}, \\
        f_t + \phi, &t = j, \\
        f_t - \phi, &t = j+1, 
    \end{cases}
    \quad t \in \mathbb{T}_{\backslash 1};
\end{align*}
it is clear that for each $t \in \mathbb{T}_{\backslash 1}$, $\tilde{f}_t$ is a function from $\mathcal{X}_{t-1:t}$ to $\mathbb{R}$, and that the function $f$ admits the alternative representation $f = \sum_{t=2}^T \tilde{f}_t$.
\end{remark}

We conclude this section with the following lemma, which links the separable functions to the Markov probability measures. Its proof is deferred to \cref{app:additional proofs}.
\begin{lemma} \label{lemma:new_reference_measure_is_markov}
    Let $P \in \mathcal{P}(\mathcal{X} \times \mathcal{Y})$ be Markov and suppose that the function $f \in SL_b^1(\mathcal{X} \times \mathcal{Y})$.
    Then the measure $R$ given by 
    \begin{align*}
        \mathrm{d} R := \alpha_f^{-1} e^{-f} \mathrm{d}P,
    \end{align*}
    with $\alpha_f := \int e^{-f} \mathrm{d} P$ is a Markov probability measure on $\mathcal{X} \times \mathcal{Y}$.
\end{lemma}

\begin{remark} \label{rem:markovian_assumptions}
    The separable functions are sometimes referred to as ``Markovian'' in the literature, to highlight their duality with Markov probability measures.
\end{remark}

\begin{remark}  \label{rem:markovian_measures_and_graph_structures}
    Since optimal solutions to entropy regularized OT problems are often of the form given in \cref{lemma:new_reference_measure_is_markov}, the lemma offers insight to how Markovian structures in such problems translates to their optimal solution; this can then be exploited computationally, which is the intuition behind this work. As an example of this, we mention that an analogue of \cref{lemma:new_reference_measure_is_markov} holds also for measures and functions which are defined on either of the two spaces $\mathcal{X}$ and $\mathcal{Y}$. The case when the given reference measure $P \in \mathcal{P}(\mathcal{X})$ is the independent coupling of individual laws $P_t \in \mathcal{P}(\mathcal{X}_t)$ for $t \in \mathbb{T}$ is a special case of this result, and appeared for an entropy regularized multimarginal martingale OT problem in \cite[Theorem 4.2]{EngstromKallbladKarlsson2025}. Entropy regularized multimarginal OT problems with general graph-structured cost functions was considered in \cite{ElvanderHaaslerJakobssonKarlsson2020, FanHaaslerKarlssonChen2022, HaaslerRinghChenKarlsson2021}; our class of separable functions are a special case of such graph-structured functions. 
\end{remark}

\subsection{Problem formulation} \label{sec:problem_formulation}
Given two marginal laws $\mu \in \mathcal{P}(\mathcal{X})$ and $\nu \in \mathcal{P}(\mathcal{Y})$ and a cost function $c : \mathcal{X} \times \mathcal{Y} \rightarrow \mathbb{R}$, the BCOT problem reads
\begin{align} \label{eqn:biCOT} \tag{OT$_{\text{bc}}$}
    \inf_{\pi \in \Pi_{\text{bc}}(\mu, \nu)} \int c \mathrm{d} \pi.
\end{align}
It is the main problem of interest in this work, along with its entropy regularized version
\begin{align} \label{eqn:E_biCOT} \tag{E-OT$_{\text{bc}}$}
    \inf_{\pi \in \Pi_{\text{bc}}(\mu, \nu)} \int c \mathrm{d} \pi+ \varepsilon D_{\text{KL}}(\pi | \mu \otimes \nu),
\end{align}
where we remind the reader that the Kullback-Leibler divergence is defined for $\pi, P \in \mathcal{P}(\mathcal{X} \times \mathcal{Y})$ as
\begin{align*}
    D_{\text{KL}}(\pi | P ) 
    :=
    \begin{cases}
        \int \log \frac{\mathrm{d}\pi}{\mathrm{d} P} \mathrm{d} \pi, & \text{if  } \pi \ll P , \\
        +\infty, & \text{else.}
    \end{cases}
\end{align*}

It is a well-known fact that the set of bicausal couplings $\Pi_{\text{bc}}(\mu, \nu)$ is convex and weakly compact (see, for example, \cite[Theorem 1 and Section 4.1]{Lassalle2018}), and hence the BCOT problem and its entropy regularized counterpart are well-posed under suitable assumptions on the cost function. Moreover, strict convexity of the relative entropy everywhere where it is finite gives that any optimal solution to the entropy regularized BCOT problem is unique.

It follows from \cite[Theorem 4.2]{EcksteinPammer2024} that the value of the entropy regularized BCOT problem converges to the value of the corresponding BCOT problem, and that accumulation points of optimizers of the former solve the latter, when the regularization parameter $\varepsilon$ vanishes. It is thus clear that the former approximates the latter well for values of $\varepsilon$ small enough, and that an approximation of a solution to the BCOT problem can be obtained by (iteratively) solving the bicausal Schrödinger equations (cf. \cite[Lemma 6.8]{EcksteinPammer2024}). As mentioned in the introduction, these equations are of very high dimension for BCOT problems formulated over many periods, something that hinders practical implementation. By imposing additional assumptions on the cost function and on the given marginal laws, we will derive a low-dimensional version of the bicausal Schrödinger equations that are tractable for practical computations. Specifically, we require that the given marginal laws $\mu$ and $\nu$ are Markov probability measures on $\mathcal{X}$ and $\mathcal{Y}$, respectively, and that the cost function is separable on $\mathcal{X} \times \mathcal{Y}$, according to the definitions given in \cref{sec:definitions}.

\begin{remark} 
	Related assumptions have appeared in the COT and BCOT literature before; see, for example, \cite{BackhoffBayraktarEkrenZitridis2026, BackhoffBeglbockYiqingZalashko2017, Moulos2020, PflugPichler2012}. To the best of our understanding, the purpose has often been to cut off the path dependence in order to derive or exploit a recursive problem formulation. Our purpose here is slightly different: we wish to reduce the path dependence on the primal side of the problem, since this is a starting point for performing the corresponding reduction also on the dual side. 
\end{remark}

\section{Equivalent problem formulations} \label{sec:problem_reformulation}
The purpose of the following section is to reformulate the BCOT problem and its entropy regularized version to sparser forms, which are equivalent to the original problems. To this end, we introduce a new set of probability measures on the product space, namely, the \emph{relaxed bicausal couplings}. We establish some of its properties, such as convexity and weak compactness, and show that the set of bicausal couplings is a subset of the set of relaxed bicausal couplings whenever the given marginal laws are Markov probability measures. By minimizing the total cost (and the relative entropy) over the set of relaxed bicausal couplings we may thus define two new problems, which are sparse for separable cost functions, and which are relaxations of the BCOT problem and the entropy regularized BCOT problem when the given marginals are Markov probability measures. The rest of the section is devoted to showing that the two pairs of problems are in fact equivalent.

\subsection{Relaxed bicausal couplings} \label{sec:relaxed_constraints}
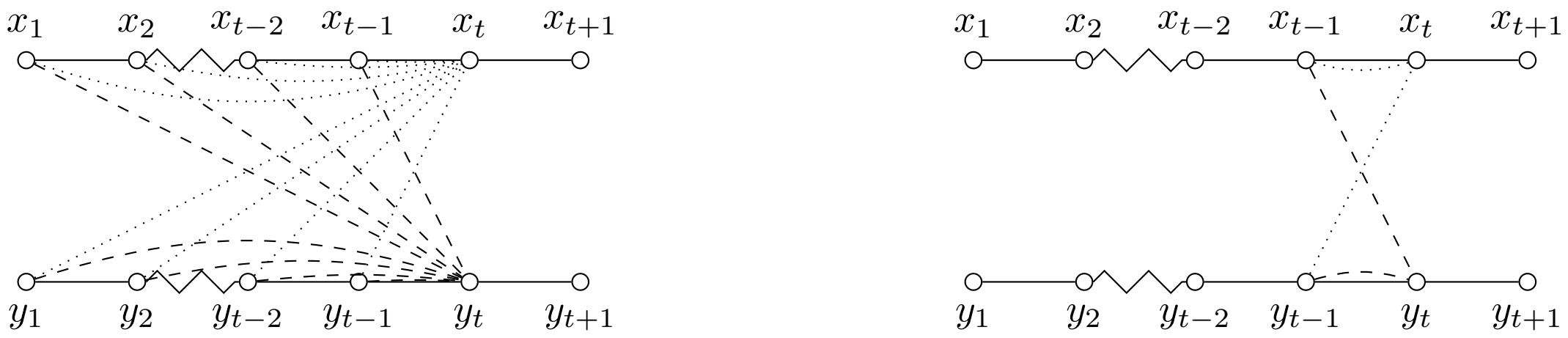
\begin{figure}
    \centering
    \begin{subfigure}[t]{0.45\textwidth}
        \centering
        \begin{tikzpicture}[
                        node/.style={circle,draw,fill=white,inner sep=1.5pt},
                        spring/.style={
                            decorate,
                            decoration={zigzag,segment length=4mm,amplitude=1mm}
                        }
                    ]
                    \node[node,label=above:$x_1$]   (x1)   at (0,2) {};
                    \node[node,label=above:$x_2$]   (x2)   at (2/2,2) {};
                    \node[node,label=above:$x_{t-2}$] (xtm2) at (4/2,2) {};
                    \node[node,label=above:$x_{t-1}$] (xtm1) at (6/2,2) {};
                    \node[node,label=above:$x_t$]     (xt)   at (8/2,2) {};
                    \node[node,label=above:$x_{t+1}$]    (xtp1)   at (10/2,2) {};
                    
                    \draw (x1) -- (x2);
                    
                    \draw[spring] (x2) -- (xtm2);
                    \draw (xtm2) -- (xtm1);
                    \draw (xtm1) -- (xt);
                    \draw (xt) -- (xtp1);
                    \node[node,label=below:$y_1$]   (y1)   at (0,0) {};
                    \node[node,label=below:$y_2$]   (y2)   at (2/2,0) {};
                    \node[node,label=below:$y_{t-2}$] (ytm2) at (4/2,0) {};
                    \node[node,label=below:$y_{t-1}$](ytm1) at (6/2,0) {};
                    \node[node,label=below:$y_t$]     (yt)   at (8/2,0) {};
                    \node[node,label=below:$y_{t+1}$]    (ytp1)   at (10/2,0) {};              
                    \draw (y1) -- (y2);                 
                    \draw[spring] (y2) -- (ytm2);
                    \draw (ytm2) --(ytm1);
                    \draw(ytm1) -- (yt);
                    \draw (yt) --(ytp1);                  
                    \foreach \p in {x1,x2,xtm2, xtm1}{
                        \draw[dashed] (\p) to(yt);
                    }                   
                    \draw[dashed] (y1) to[bend left=18] (yt);
                    \draw[dashed] (y2) to[bend left=12] (yt);
                    \draw[dashed] (ytm2) to[bend left=6] (yt);
                    \draw[dashed](ytm1) to[bend left=3] (yt);
                    \foreach \p in {y1,y2,ytm2,ytm1}{
                        \draw[dotted] (\p) to (xt);
                    }                  
                    \draw[dotted] (x1) to[bend right=18] (xt);
                    \draw[dotted] (x2) to[bend right=12]  (xt);
                    \draw[dotted] (xtm2) to[bend right=6] (xt);
                    \draw[dotted] (xtm1) to[bend right=3] (xt);
                    \end{tikzpicture}
                \caption{Path dependency of bicausal couplings.}
                \label{fig:bicausal_graph}
            \end{subfigure}\hspace{1cm}
            \begin{subfigure}[t]{0.45\textwidth}
                \centering
                \begin{tikzpicture}[
            node/.style={circle,draw,fill=white,inner sep=1.5pt},
            spring/.style={
                decorate,
                decoration={zigzag,segment length=4mm,amplitude=1mm}
            }
        ]
        
        \node[node,label=above:$x_1$]   (x1)   at (0,2) {};
        \node[node,label=above:$x_2$]   (x2)   at (2/2,2) {};
        \node[node,label=above:$x_{t-2}$] (xtm2) at (4/2,2) {};
        \node[node,label=above:$x_{t-1}$] (xtm1) at (6/2,2) {};
        \node[node,label=above:$x_t$]     (xt)   at (8/2,2) {};
        \node[node,label=above:$x_{t+1}$]    (xtp1)   at (10/2,2) {};       
        \draw (x1) -- (x2);      
        \draw[spring] (x2) -- (xtm2);
        \draw (xtm2) -- (xtm1);
        \draw (xtm1) -- (xt);
        \draw (xt) -- (xtp1);
                
        \node[node,label=below:$y_1$]   (y1)   at (0,0) {};
        \node[node,label=below:$y_2$]   (y2)   at (2/2,0) {};
        \node[node,label=below:$y_{t-2}$] (ytm2) at (4/2,0) {};
        \node[node,label=below:$y_{t-1}$](ytm1) at (6/2,0) {};
        \node[node,label=below:$y_t$]     (yt)   at (8/2,0) {};
        \node[node,label=below:$y_{t+1}$]    (ytp1)   at (10/2,0) {};        
        \draw (y1) -- (y2);       
        \draw[spring] (y2) -- (ytm2);
        \draw (ytm2) --(ytm1);
        \draw(ytm1) -- (yt);
        \draw (yt) --(ytp1);       
        \foreach \p in {xtm1}{
            \draw[dashed] (\p) to(yt);
        }     
        \draw[dashed](ytm1) to[bend left=16] (yt);    
        \foreach \p in {ytm1}{
            \draw[dotted] (\p) to (xt);
        }
        \draw[dotted] (xtm1) to[bend right=16] (xt);
        \end{tikzpicture}
        \caption{Path dependency of relaxed bicausal couplings.}
        \label{fig:relaxed_bicausal_graph}
    \end{subfigure}
    \caption{The path dependency induced 
    by the equations characterizing the bicausal couplings and the relaxed bicausal couplings, respectively,  for $t \in \mathbb{T}_{\backslash 1}$. \Cref{fig:bicausal_graph} displays the path dependency given by \cref{eqn:prop_charcterization_bc_cplngs_kernels} for the bicausal couplings (cf. \cref{prop:charcterization_bc_cplngs}), and \cref{fig:relaxed_bicausal_graph} shows the path dependency given by \cref{eqn:lemma_properties_relaxed_bicausal_cpls_general_marginals} (cf. \cref{prop:properties_relaxed_bicausal_cpls_general_marginals}).}
    \label{fig:graphs}
\end{figure}

When looking at \cref{eqn:prop_charcterization_bc_cplngs_kernels}, which characterizes the bicausal couplings, we note that the equality encoding causality and the first marginal constraint involves for $t \in \mathbb{T}_{\backslash 1}$ the variables $(x_{1:t}, y_{1:t-1}) \in \mathcal{X}_{1:t} \times \mathcal{Y}_{1:t-1}$; it is therefore to be tested against dual functions on the product space $\mathcal{X}_{1:t} \times \mathcal{Y}_{1:t-1}$, and similarly for anticausality and the second marginal constraint. This is aligned with the sets of dual functions used in \cite{AcciaioBackhoffJia2021, BackhoffBeglbockYiqingZalashko2017, EcksteinPammer2024, KrsekPammer2025}, and explains why the bicausal Schrödinger equations are of high dimension; \cref{eqn:prop_charcterization_bc_cplngs_kernels} introduces for each $t \in \mathbb{T}_{\backslash 1}$ dependencies between the given marginal laws at each earlier time point $1, \dots , t$. We realize that in order to obtain a low-dimensional version of the bicausal Schrödinger equations, the bicausality constraints \eqref{eqn:def_bicausal} and the marginal constraints would need to be somewhat relaxed.

In order to formalise this, we let $\Pi_{\text{r}}(\mu, \nu)$ denote the set of probability measures which satisfies a certain sequential coupling property, 
\begin{align*}
    \Pi_{\text{r}}(\mu, \nu)
    :=
    \big \{
        \pi \in \mathcal{P}(\mathcal{X} \times \mathcal{Y}) : \pi_{t-1:t, 0} = \mu_{t-1:t}, \quad  \pi_{0, t-1:t} = \nu_{t-1:t}, \quad t \in \mathbb{T}_{\backslash 1}
    \big \} .
\end{align*}
It is immediate that $\Pi(\mu, \nu) \subseteq \Pi_{\text{r}}(\mu, \nu)$, and hence we refer to elements of the above set as \emph{relaxed couplings}. Moreover, the set $\Pi_{\text{r}}(\mu, \nu)$ is convex and weakly compact (cf. \cref{lemma:relaxed_cpls_is_cvx_compact}).

\begin{definition}[Relaxed bicausal probability measure] \label{def:relaxed_bicausal}
    We say that a probability measure $\pi \in \mathcal{P}(\mathcal{X} \times \mathcal{Y})$ is \emph{relaxed bicausal} if, for $t \in \mathbb{T}_{\backslash 1}$, it satisfies
    \begin{subequations} \label{eqn:def_relaxed_bicausal}
        \begin{align}
            & \pi_{t,0}^{\mathcal{X}_{t-1}, \mathcal{Y}_{t-1}} = \pi_{t,0}^{\mathcal{X}_{t-1}, \mathcal{Y}_0}, \label{eqn:def_relaxed_bicausal_causal} \\
            & \pi_{0,t}^{\mathcal{X}_{t-1}, \mathcal{Y}_{t-1}} = \pi_{0,t}^{\mathcal{X}_{0}, \mathcal{Y}_{t-1}},
            \label{eqn:def_relaxed_bicausal_anticausal}
        \end{align}
    \end{subequations}
	$\pi_{t-1, t-1}$-a.e., and let $\Pi_{\text{rbc}}(\mu, \nu) := \{ \pi \in \Pi_{\text{r}}(\mu, \nu) : \pi \text{ is relaxed bicausal} \}$. 
\end{definition}
With slight abuse of terminology, we refer to elements of the set $\Pi_{\text{rbc}}(\mu, \nu)$ as \emph{relaxed bicausal couplings}; the reader should always bear in mind that an element of the set $\Pi_{\text{rbc}}(\mu, \nu)$ is not necessarily a coupling of $\mu$ and $\nu$, but merely a relaxed coupling. It is easily verified that the independent coupling $\mu \otimes \nu$ is relaxed bicausal --- hence $\Pi_{\text{rbc}}(\mu, \nu) \neq \emptyset$.

The observant reader might notice that a Markov probability measure is bicausal if and only if it is relaxed bicausal, since for Markov probability measures the two definitions are equivalent. Indeed, a similar argument to the one given for bicausal measures in \cref{sec:definitions} gives that the marginal laws of a Markov relaxed bicausal probability measure are themselves Markov, which, in turn, yields the claim. This fact is not a coincidence, and will be exploited later.

The following result gives some properties of the set of relaxed bicausal couplings, and characterizes the measures belonging to this set; the proof is deferred to \cref{app:additional proofs}.
\begin{proposition} \label{prop:properties_relaxed_bicausal_cpls_general_marginals}
	    For any probability measures $\mu \in \mathcal{P}(\mathcal{X})$ and $\nu \in \mathcal{P}(\mathcal{Y})$ the set $\Pi_{\text{rbc}}(\mu, \nu)$ of relaxed bicausal couplings is convex and weakly compact, and for a probability measure $\pi \in \mathcal{P}(\mathcal{X} \times \mathcal{Y})$ the following are equivalent:
    	 \begin{itemize}
            \item[(i)] $\pi \in \Pi_{\text{rbc}}(\mu, \nu)$; 
    	 	\item[(ii)] $\pi$ satisfies
    		 	 \begin{subequations} \label{eqn:lemma_properties_relaxed_bicausal_cpls_general_marginals}
    			 		\begin{align}
                            &\pi_{1,0} = \mu_1, && 	\label{eqn:lemma_properties_relaxed_bicausal_cpls_general_marginals_mu0}\\
                            &\pi_{0,1} = \nu_1, && 	\label{eqn:lemma_properties_relaxed_bicausal_cpls_general_marginals_nu0} \\
    			 			&\pi_{t,0}^{\mathcal{X}_{t-1}, \mathcal{Y}_{t-1}}
    			 			= 
    			 			\mu_{t}^{\mathcal{X}_{t-1}}, \quad \pi_{t-1, t-1} \text{-a.e.}, && t \in \mathbb{T}_{\backslash 1}, 	\label{eqn:lemma_properties_relaxed_bicausal_cpls_general_marginals_mut}\\
    			 			&\pi_{0,t}^{\mathcal{X}_{t-1}, \mathcal{Y}_{t-1}}
    			 			= 
    			 			\nu_{t}^{\mathcal{Y}_{t-1}}, \quad \pi_{t-1, t-1} \text{-a.e.}, && t \in \mathbb{T}_{\backslash 1}; 	\label{eqn:lemma_properties_relaxed_bicausal_cpls_general_marginals_nut}
    			 		\end{align}
    		 	\end{subequations} 
    	 	\item[(iii)] $\pi$ satisfies \eqref{eqn:lemma_properties_relaxed_bicausal_cpls_general_marginals_mu0}, \eqref{eqn:lemma_properties_relaxed_bicausal_cpls_general_marginals_nu0}, and
    	 	\begin{subequations} \label{eqn:lemma_properties_relaxed_bicausal_cpls_general_marginals2}
    	 		\begin{align}
    	 			 \int_{\mathcal{X}_{t-1:t} \times \mathcal{Y}_{t-1}}
    	 			 \bigg[
    	 			a_t 
    	 			-
    	 			\int_{\mathcal{X}_{t}} 
    	 				a_t
    	 				\mathrm{d} \mu_t^{\mathcal{X}_{t-1}} 
    	 				\bigg]
    	 				\mathrm{d} \pi_{t-1:t, t-1}
    	 				&=
    	 				0,
    	 				&& a_t \in C_b(\mathcal{X}_{t-1:t} \times \mathcal{Y}_{t-1}),
    	 				\quad t \in \mathbb{T}_{\backslash 1}, \label{eqn:lemma_properties_relaxed_bicausal_cpls_general_marginals2a} \\
    	 			\int_{\mathcal{X}_{t-1} \times \mathcal{Y}_{t-1:t}}
    	 			\bigg[ 
    	 			b_t 
    	 			-
    	 			\int_{\mathcal{Y}_{t}} 
    	 			b_t
    	 			\mathrm{d} \nu_t^{\mathcal{Y}_{t-1}} 
    	 			\bigg]
     				\mathrm{d} \pi_{t-1, t-1:t} 
     				&=
     				0,
     				&& 
     				b_t \in C_b(\mathcal{X}_{t-1} \times \mathcal{Y}_{t-1:t}), 
     				\quad t \in \mathbb{T}_{\backslash 1}. \label{eqn:lemma_properties_relaxed_bicausal_cpls_general_marginals2b}
    	 		\end{align}
    	 	\end{subequations}
    	 \end{itemize}
\end{proposition}
\Cref{prop:properties_relaxed_bicausal_cpls_general_marginals} shows that the set of relaxed bicausal couplings of two marginal laws $\mu \in \mathcal{P}(\mathcal{X})$ and $\nu \in \mathcal{P}(\mathcal{Y})$ is characterized by \cref{eqn:lemma_properties_relaxed_bicausal_cpls_general_marginals}; \cref{fig:graphs} displays the interconnections between the time points implied by this equation, and puts them in comparison with the corresponding path dependencies for the set of bicausal couplings (as given by \cref{prop:charcterization_bc_cplngs}). It is clear from the figure that the set of relaxed bicausal couplings is sparse, while in general, the set of bicausal couplings is not. The following lemma relates the two sets to each other for the special case when the given marginal laws are Markov probability measures.

\begin{lemma} \label{lemma:rbc_cplings_of_markov_marginals}
    Let $\mu$ and $\nu$ be Markov probability measures on $\mathcal{X}$ and $\mathcal{Y}$, respectively. Then $\Pi_{\text{bc}}(\mu, \nu) \subseteq \Pi_{\text{rbc}}(\mu, \nu)$. Moreover, if $\pi \in \Pi_{\text{rbc}}(\mu, \nu)$ is a Markov probability measure, then $\pi \in \Pi_{\text{bc}}(\mu, \nu)$.
\end{lemma}

\begin{proof}
    We start by showing the first assertion. To this end, let $\pi \in \Pi_{\text{bc}}(\mu, \nu)$ and note that then the property $\pi_{2,0}^{\mathcal{X}_1, \mathcal{Y}_1} = \pi_{2,0}^{\mathcal{X}_1, \mathcal{Y}_0}$ $\pi_{1,1}$-a.e. is immediate, while, for $t \in \{ 3, 4, \dots , T\}$,
    	\begin{align*}
    		\pi_{t,0}^{\mathcal{X}_{t-1}, \mathcal{Y}_{t-1}}
    		=
    		\int_{\mathcal{X}_{1:t-2} \times \mathcal{Y}_{1:t-2}} \hspace{-0.3cm}
    		\mu_{t}^{\mathcal{X}_{1:t-1}}
    		\mathrm{d} \pi_{1:t-2, 1:t-2}^{\mathcal{X}_{t-1}, \mathcal{Y}_{t-1}} 
    		=
    		\mu_{t}^{\mathcal{X}_{t-1}}, \; \pi_{t-1, t-1} \text{-a.e.},
    	\end{align*}
    	where the first equality follows from \eqref{eqn:kernels} and \eqref{eqn:prop_charcterization_bc_cplngs_kernels}, and the second equality is due to the Markov property of $\mu$. Similarly, we show that $\pi$ satisfies \eqref{eqn:lemma_properties_relaxed_bicausal_cpls_general_marginals_nut}. Since trivially $\pi$ satisfies \eqref{eqn:lemma_properties_relaxed_bicausal_cpls_general_marginals_mu0} and \eqref{eqn:lemma_properties_relaxed_bicausal_cpls_general_marginals_nu0}, it follows from \cref{prop:properties_relaxed_bicausal_cpls_general_marginals} (cf. item (ii) implies item (i)) that $\pi$ belongs to the set $\Pi_{\text{rbc}}(\mu, \nu)$; hence the set $\Pi_{\text{bc}}(\mu, \nu)$ is a subset of the set $\Pi_{\text{rbc}}(\mu, \nu)$.

        We now show the second claim. Let $\pi \in \Pi_{\text{rbc}}(\mu, \nu)$; by \cref{prop:properties_relaxed_bicausal_cpls_general_marginals} $\pi$ satisfies \eqref{eqn:lemma_properties_relaxed_bicausal_cpls_general_marginals}. Then suppose that $\pi$ is Markov. We then get that $\pi_{t,0}^{\mathcal{X}_{1:t-1}, \mathcal{Y}_{1:t-1}} = \mu_t^{\mathcal{X}_{1:t-1}}$, $\pi_{1:t-1, 1:t-1}$-a.e. for $t \in \mathbb{T}_{\backslash 1}$, after application of the Markov property of $\mu$. Similarly we may show that $\pi_{0,t}^{\mathcal{X}_{1:t-1}, \mathcal{Y}_{1:t-1}} = \nu_t^{\mathcal{Y}_{1:t-1}}$, $\pi_{1:t-1, 1:t-1}$-a.e. for $t \in \mathbb{T}_{\backslash 1}$. It then follows from \cref{prop:charcterization_bc_cplngs} that $\pi \in \Pi_{\text{bc}}(\mu, \nu)$.
\end{proof}

\subsection{Sparse problems}
Since the set $\Pi_{\text{rbc}}(\mu, \nu)$ is convex and weakly compact (cf. \cref{prop:properties_relaxed_bicausal_cpls_general_marginals}), it makes sense to minimize convex and weakly lower semi-continuous functionals over this set. To this end, consider the problems
\begin{align} \label{eqn:relaxed_biCOT} \tag{OT$_{\text{rbc}}$}
    \inf_{\pi \in \Pi_{\text{rbc}}(\mu, \nu)} \int c  \mathrm{d} \pi
\end{align}
and 
\begin{align} \label{eqn:E_relaxed_biCOT} \tag{E-OT$_{\text{rbc}}$}
    \inf_{\pi \in \Pi_{\text{rbc}}(\mu, \nu)} \int c \mathrm{d} \pi + \varepsilon D_{\text{KL}}(\pi | \mu \otimes \nu),
\end{align}
where $\varepsilon > 0$ is some small scaling parameter --- it is immediate that the infima are attained whenever the cost function $c$ is lower semi-continuous, and that any minimizer of the latter problem is unique due to strict convexity of the relative entropy everywhere where it is finite. We will refer to problem \eqref{eqn:relaxed_biCOT} as the ``relaxed BCOT (RBCOT) problem'' and to problem \eqref{eqn:E_relaxed_biCOT} as the ``entropy regularized RBCOT problem''. Indeed, it follows from \cref{lemma:rbc_cplings_of_markov_marginals} that the RBCOT problem is a relaxation of the BCOT problem when the given marginals $\mu$ and $\nu$ are Markov probability measures, since then $\Pi_{\text{bc}}(\mu, \nu) \subseteq \Pi_{\text{rbc}}(\mu, \nu)$, and that the entropy regularized RBCOT problem is its entropy regularized counterpart and a relaxation of the entropy regularized BCOT problem when the given marginals are Markov.

Next, we show that the relaxed versions of the problems are in fact equivalent to the original ones, when the cost function is separable and the given marginals are Markov. When doing so, we will frequently construct Markov probability measures out of general probability measures; we refer to this process as applying the \emph{Markovian projection} to the original measure. 
\begin{definition}(Markovian projection) \label{def:markovian_projection}
    We define the \emph{Markovian projection} $M : \mathcal{P} (\mathcal{X} \times \mathcal{Y} ) \rightarrow \mathcal{P} (\mathcal{X} \times \mathcal{Y} )$ by 
    \begin{align*}
        M(\pi)
        :=
        \pi_{1,1} \otimes \pi_{2,2}^{\mathcal{X}_1, \mathcal{Y}_1} \otimes  \dots \otimes  \pi_{T,T}^{\mathcal{X}_{T-1}, \mathcal{Y}_{T-1}}, 
        \quad \pi \in \mathcal{P}(\mathcal{X} \times \mathcal{Y}).
    \end{align*}
\end{definition}
We remark that the Markovian projection $M(\pi)$ of any probability measure $\pi \in \mathcal{P}(\mathcal{X} \times \mathcal{Y})$ is a Markov probability measure, and that the Markovian projection of a Markov probability measure is the identity mapping. With slight abuse of terminology, we will sometimes write ``the Markovian projection'' when we refer to the image of the operator $M$, that is $M(\pi)$, for a given input measure $\pi$.

The following theorem is the main result of this section.
\begin{theorem}[Primal problem equivalence] \label{thm:equiv_primal_problems}
    Suppose that the given marginals $\mu \in \mathcal{P}(\mathcal{X})$ and $\nu \in \mathcal{P}(\mathcal{Y})$ are Markov probability measures and that the cost function $c \in L^1(\mathcal{X} \times \mathcal{Y})$ is separable and admits a representation where each $c_t$ belongs to $L^1(\mathcal{X}_{t-1:t} \times \mathcal{Y}_{t-1:t})$. Then the following hold:
    \begin{itemize}
        \item[(i)] Any optimal solution of problem \eqref{eqn:biCOT} is an optimal solution of problem \eqref{eqn:relaxed_biCOT}, while any optimal solution of problem \eqref{eqn:relaxed_biCOT} induces an optimal solution of problem \eqref{eqn:biCOT} via Markovian projection. The problem values coincide. Moreover, if the infima are attained, then there exists at least one optimal solution which is a Markov probability measure.
        \item[(ii)] An optimal solution of problem \eqref{eqn:E_biCOT} is an optimal solution of problem \eqref{eqn:E_relaxed_biCOT}, and vice versa. The problem values coincide. Moreover, if the infima are attained, then the unique optimal solution is a Markov probability measure. 
    \end{itemize}
    The value of either of the above four problems remains the same if we replace the measure $\pi$ in the objective functional by its Markovian projection $M(\pi)$.
\end{theorem} 
Thanks to the above result, when the cost function is separable and the given marginals are Markov, we may solve the (entropy regularized) RBCOT problem, which is sparse (cf. \cref{fig:relaxed_bicausal_graph}), rather than solving the (entropy regularized) BCOT problem, which is not (cf. \cref{fig:bicausal_graph}).

\subsection{Properties of the Markovian projection}
We will now establish some properties of the Markovian projection, needed for proving \cref{thm:equiv_primal_problems}.

A key property of the Markovian projection is that it preserves the law over two subsequent time points. We will make extensive use of the following result, for what reason it is stated below.
\begin{lemma} \label{lemma:markovian_projection_equal_laws}
    Let $\pi \in \mathcal{P}(\mathcal{X} \times \mathcal{Y})$. Then 
    \begin{align*}
        M(\pi)_{t-1:t, t-1:t} 
        =
        \pi_{t-1:t, t-1:t} , \quad t \in \mathbb{T}_{\backslash 1}.
    \end{align*}
\end{lemma}

\begin{proof}
    For $t =2$ the result is immediate from the definition of the Markovian projection $M(\pi)$, and it then follows that $M(\pi)_{2, 2} = \pi_{2, 2}$. The result for $t= 3$ then follows from this in combination with the fact that $M(\pi)_{3,3}^{\mathcal{X}_2, \mathcal{Y}_2} =\pi_{3,3}^{\mathcal{X}_2, \mathcal{Y}_2}$ $\pi_{2,2}$-a.e. Proceeding inductively in this way for $t \in \{ 4, 5, \dots T \}$ proves the assertion.
\end{proof}
An immediate consequence of \cref{lemma:markovian_projection_equal_laws} is that $\int c \mathrm{d} M(\pi)  = \int c \mathrm{d} \pi$ for any measure $\pi \in \mathcal{P}(\mathcal{X} \times \mathcal{Y})$ and any separable and integrable function $c$ on $\mathcal{X} \times \mathcal{Y}$. We will be interested in the Markovian projection of relaxed bicausal couplings. The following lemma states that the resulting measures are also relaxed bicausal couplings --- in fact, they are even bicausal couplings.
\begin{lemma} \label{lemma:markovian_projection_of_rbc_is_bc}
    Suppose that $\mu$ and $\nu$ are Markov probability measures on $\mathcal{X}$ and $\mathcal{Y}$, respectively, and let $\pi \in \Pi_{\text{rbc}}(\mu, \nu)$. Then the Markovian projection $M(\pi) \in \Pi_{\text{bc}}(\mu, \nu)$.
\end{lemma}

\begin{proof}
Let $\pi \in \Pi_{\text{rbc}}(\mu, \nu)$, and consider its Markovian projection $M(\pi)$; by \cref{lemma:markovian_projection_equal_laws} $M(\pi) \in \Pi_{\text{rbc}}(\mu, \nu)$ (cf. \cref{def:relaxed_bicausal}). The claim thus follows from the second part of \cref{lemma:rbc_cplings_of_markov_marginals}, since $M(\pi)$ is by definition a Markov probability measure.
\end{proof}

It turns out that any probability measure on $\mathcal{X} \times \mathcal{Y}$ is absolutely continuous with respect to its Markovian projection; this will be important when considering the relative entropy of Markovian projections of probability measures. The converse does not hold, that is, the Markovian projection is in general not dominated by the underlying probability measure. We can, however, give the following result, which will be enough for our purposes.

\begin{lemma} \label{lemma:markovian_projection_dominates}
   We have $\pi \ll M(\pi)$ for any probability measure $\pi$ on $\mathcal{X} \times \mathcal{Y}$. Moreover, if $\pi \ll P$ for some Markov probability measure $P$ on $\mathcal{X} \times \mathcal{Y}$, then $M(\pi) \ll P$.
\end{lemma}

\begin{proof} 
    To prove the first assertion, let $\pi \in \mathcal{P}(\mathcal{X} \times \mathcal{Y})$ and note that \cref{eqn:kernels} implies that
    \begin{align*}
        \pi_{t,t}^{\mathcal{X}_{1:t-1}, \mathcal{Y}_{1:t-1}}
        \ll 
        \pi_{t,t}^{\mathcal{X}_{t-1}, \mathcal{Y}_{t-1}}, \quad \pi_{1:t-1, 1:t-1}\text{-a.e.}, \quad t \in \mathbb{T}_{\backslash 1};
    \end{align*}
    combining this with the definition of the Markovian projection and  \cref{lemma:disintegration_and_projection_of_dom_measures} (cf. the second part) yields the result.  

    To prove the second assertion, let $\pi, P \in \mathcal{P}(\mathcal{X} \times \mathcal{Y})$ be such that $\pi \ll P$; by \cref{lemma:disintegration_and_projection_of_dom_measures} (cf. the first part) we have  
    \begin{align*}
        &\pi_{1,1} \ll P_{1,1}, \\
        &\pi_{t,t}^{\mathcal{X}_{t-1}, \mathcal{Y}_{t-1}} \ll P_{t,t}^{\mathcal{X}_{t-1}, \mathcal{Y}_{t-1}}, \quad 
         \pi_{t-1,t-1} \text{-a.e.}, \quad t \in \mathbb{T}_{\backslash 1}. 
    \end{align*}
	Suppose that the measure $P$ is Markov. The above combined with the definition of the Markovian projection and \cref{lemma:disintegration_and_projection_of_dom_measures} (cf. the second part) then gives that $M(\pi) \ll P$. 
\end{proof}

We now use the previous lemma to show that the relative entropy with respect to a Markov probability measure is bounded from below by the relative entropy of the Markovian projection with respect to the same reference measure.
\begin{proposition} \label{prop:rel_entropy_of_markovian_projection_bdd_from_above}
    Let $P \in \mathcal{P}(\mathcal{X} \times \mathcal{Y})$ be Markov. Then 
    \begin{align*}
        D_{\text{KL}}(\pi | P) 
         \ge 
          D_{\text{KL}}(M(\pi) | P), \quad \pi \in \mathcal{P}(\mathcal{X} \times \mathcal{Y}),
    \end{align*}
    where equality holds if the measure $\pi$ is Markov. Moreover, if in addition $\pi \ll P$, then equality holds only if the measure $\pi$ is Markov.
\end{proposition}

\begin{proof}
    Let $\pi \in \mathcal{P}(\mathcal{X} \times \mathcal{Y})$, and $\tilde{\pi} := M(\pi)$. Consider first the case when $\pi \not \ll P$; by definition of the relative entropy the left-hand side is then equal to $+ \infty$, and the assertion follows.

     Suppose that $\pi \ll P$. By \cref{lemma:markovian_projection_dominates} we have $ \pi \ll \tilde{\pi} \ll P$, and the chain rule of the Radon-Nikodym derivative (see, for example, \cite[Proposition 3.9]{Folland1999}) then yields that 
    \begin{align*}
        D_{\text{KL}}(\pi | P)
        =
        D_{\text{KL}}(\pi | \tilde{\pi})
        +
        \int \log \frac{\mathrm{d} \tilde{\pi}}{\mathrm{d} P} \mathrm{d} \pi,
    \end{align*}
    where, using that $P$ is Markov, the last term can be rewritten
    \begin{align*}
        \int \log \frac{\mathrm{d} \tilde{\pi}}{\mathrm{d} P} \mathrm{d} \pi 
        &=
        \int_{\mathcal{X}_1 \times \mathcal{Y}_1} \log \frac{ \mathrm{d} \tilde{\pi}_{1,1}}{\mathrm{d} P_{1,1}} \mathrm{d} \pi_{1,1}
        + \sum_{t=2}^T 
        \int_{\mathcal{X}_{t-1:t} \times \mathcal{Y}_{t-1:t}} 
        \log \frac{\mathrm{d} \tilde{\pi}_{t,t}^{\mathcal{X}_{t-1}, \mathcal{Y}_{t-1}}}{ \mathrm{d} P_{t,t}^{\mathcal{X}_{t-1}, \mathcal{Y}_{t-1}}} \mathrm{d}\pi_{t-1:t,t-1:t} \\
        &=
        \int_{\mathcal{X}_1 \times \mathcal{Y}_1} \log \frac{ \mathrm{d} \tilde{\pi}_{1,1}}{\mathrm{d} P_{1,1}} \mathrm{d} \tilde{\pi}_{1,1}
        + \sum_{t=2}^T 
        \int_{\mathcal{X}_{t-1:t} \times \mathcal{Y}_{t-1:t}}
        \log \frac{\mathrm{d} \tilde{\pi}_{t,t}^{\mathcal{X}_{t-1}, \mathcal{Y}_{t-1}}}{ \mathrm{d} P_{t,t}^{\mathcal{X}_{t-1}, \mathcal{Y}_{t-1}}} \mathrm{d} \tilde{\pi}_{t-1:t,t-1:t} \\
        &=
        \int \log \frac{\mathrm{d} \tilde{\pi}}{\mathrm{d} P} \mathrm{d}\tilde{\pi} = D_{\text{KL}}(\tilde{\pi} | P).
    \end{align*}
    Here the first and third equalities follow from \cref{lemma:disintegration_and_projection_of_dom_measures} (cf. \cref{eqn:RN_derivative_disintegration}), and the second equality follows from \cref{lemma:markovian_projection_equal_laws} and \cref{lemma:disintegration_and_projection_of_dom_measures} (cf. the first part). Complete the proof by noting that $D_{\text{KL}}(\pi | \tilde{\pi}) \ge 0$, where equality holds if and only if the measures $\pi$ and $\tilde{\pi}$ are equal; that is, if and only if $\pi$ is Markov.
\end{proof}

\subsection{Proof of \texorpdfstring{\cref{thm:equiv_primal_problems}}{Theorem 3.5}} 
We are now ready to give the proof of \cref{thm:equiv_primal_problems}. While the proof of item (i) is straightforward, the argument must be slightly modified to show item (ii), due to the non-linear structure of the objective functional in this case. 

\begin{proof}[Proof of \cref{thm:equiv_primal_problems}.]
   Recall from \cref{lemma:rbc_cplings_of_markov_marginals} that $\Pi_{\text{bc}}(\mu, \nu) \subseteq \Pi_{\text{rbc}}(\mu, \nu)$ since $\mu$ and $\nu$ are Markov, and note that we can for a measure $\pi \in \Pi_{\text{rbc}}(\mu, \nu)$ define another measure $\tilde{\pi} := M(\pi)$ via Markovian projection, which, by \cref{lemma:markovian_projection_of_rbc_is_bc} satisfies $\tilde{\pi} \in \Pi_{\text{bc}}(\mu, \nu)$. Moreover, it follows from \cref{lemma:markovian_projection_equal_laws} that $\int c \mathrm{d} \pi = \int c \mathrm{d} \tilde{\pi}$, since the cost function $c$ is separable.
   Putting these facts together proves item (i).

     Next, note that by \cref{lemma:markovian_projection_equal_laws} and \cref{prop:rel_entropy_of_markovian_projection_bdd_from_above} we have
     \begin{align*}
         \int c \mathrm{d} \pi + \varepsilon D_{\text{KL}}(\pi | \mu \otimes \nu)
         \ge 
         \int c \mathrm{d} M(\pi) + \varepsilon D_{\text{KL}}(M(\pi) | \mu \otimes \nu), \quad \pi \in \Pi_{\text{rbc}}(\mu, \nu),
     \end{align*}
     where equality holds if the measure $\pi$ is Markov, and when $\pi \ll \mu \otimes \nu$ equality holds only if the measure $\pi$ is Markov. Combining this with the facts used to show item (i) yields also item (ii).
\end{proof}

\begin{remark}(The modified objective functionals are also convex and lower semi-continuous.)
    
    It is immediate from \cref{lemma:markovian_projection_equal_laws} that the map $\mathcal{P}(\mathcal{X} \times \mathcal{Y}) \ni \pi \mapsto \int c \mathrm{d}M(\pi)$ for $c \in SC_b(\mathcal{X} \times \mathcal{Y})$ is linear and weakly continuous. Moreover, note that it follows from \cref{prop:var_repr} combined with \cref{lemma:markovian_projection_equal_laws} that the relative entropy of the Markovian projection $M(\pi)$ of $\pi \in \mathcal{P}(\mathcal{X} \times \mathcal{Y})$ has the variational representation 
    \begin{align*}
        D_{\text{KL}}(M(\pi) | \mu \otimes \nu) =
        \sup_{f \in SC_b(\mathcal{X} \times \mathcal{Y})}
        \int f \mathrm{d} \pi - \int e^f \mathrm{d} (\mu \otimes \nu) + 1,
    \end{align*}
    whenever the reference measure $\mu \otimes \nu$ is Markov, where we note that the map $\mathcal{P}(\mathcal{X} \times \mathcal{Y}) \ni \pi \mapsto \int f \mathrm{d} \pi - \int e^f \mathrm{d}(\mu \otimes \nu) + 1$ is for $f \in SC_b(\mathcal{X} \times \mathcal{Y})$ linear and weakly continuous. Since the supremum taken over a set of continuous maps is lower semi-continuous, and since the supremum taken over a set of affine maps is a convex map, it follows that the functional $\mathcal{P}(\mathcal{X} \times \mathcal{Y}) \ni \pi \mapsto D_{\text{KL}}(M(\pi)| \mu \otimes \nu)$ is weakly lower semi-continuous and convex whenever $\mu$ and $\nu$ are Markov probability measures. This shows that both the cost functional and the entropy regularized cost functional retain their convexity and continuity properties after replacing the measure $\pi$ with its Markovian projection $M(\pi)$, as suggested by \cref{thm:equiv_primal_problems}, when $\mu$ and $\nu$ are Markov probability measures and when  $c \in SC_b(\mathcal{X} \times \mathcal{Y})$.
\end{remark}

We conclude this section by commenting on the inclusion $\Pi_{\text{bc}}(\mu, \nu) \subseteq \Pi_{\text{rbc}}(\mu, \nu)$, which by \cref{lemma:rbc_cplings_of_markov_marginals} holds when $\mu \in \mathcal{P}(\mathcal{X})$ and $\nu \in \mathcal{P}(\mathcal{Y})$ are Markov. The following example shows that this inclusion is in general strict.

\begin{example}[The inclusion given in \cref{lemma:rbc_cplings_of_markov_marginals} is in general strict]
Suppose for $T > 2$ that $\mathcal{X} \equiv \mathcal{Y}$, let $\mu \in \mathcal{P}(\mathcal{X})$ be non-Markov and let its Markovian projection $\tilde{\mu} \in \mathcal{P}(\mathcal{X})$ be defined analogously to \cref{def:markovian_projection}. Similar arguments as in the proof of \cref{lemma:markovian_projection_equal_laws} then yields that $\mu \otimes \mu \in \Pi_{\text{r}}(\tilde{\mu}, \tilde{\mu})$, and in particular we get $\mu \otimes \mu \in \Pi_{\text{rbc}}(\tilde{\mu}, \tilde{\mu})$, since any product measure on $\mathcal{X} \times \mathcal{Y}$ satisfies \eqref{eqn:def_relaxed_bicausal}. Note, however, that $\mu \otimes \mu \notin \Pi_{\text{bc}}(\tilde{\mu}, \tilde{\mu})$, since $\mu \otimes \mu$ is not a proper coupling of $\tilde{\mu}$ and $\tilde{\mu}$.
\end{example}

\section{Duality} \label{sec:duality}
In this section we introduce dual problems of the RBCOT problem and its entropy regularized counterpart, where the supremum is taken over a certain set of separable functions. We establish that strong duality holds for both pairs of problems, by modifying techniques from constrained OT to suit our sparse setting. In particular, we make use of a ``separable version'' of the Kantorovich OT duality and a new version of the variational representation of the relative entropy, specific for Markov probability measures.

\subsection{Dual problems } \label{sec:dual_functions}
Consider the problems
\begin{align} \label{eqn:relaxed_biCOT_dual} \tag{D-OT$_{\text{rbc}}$}
    \sup_{\substack{h \in \mathcal{H} : \\ h \le c}} \int h \mathrm{d}(\mu \otimes \nu),
\end{align}
and 
\begin{align} \label{eqn:E_relaxed_biCOT_dual} \tag{D-E-OT$_{\text{rbc}}$}
    \sup_{\substack{h \in \mathcal{H}}} \int h
    - \varepsilon e^{(h- c)/\varepsilon}
    \mathrm{d}(\mu \otimes \nu) + \varepsilon,
\end{align}
where the set $\mathcal{H}$ is defined as follows: Fix for $t \in \mathbb{T}_{\backslash 1}$ arbitrary kernels\footnote{We will continue to use the notation that was introduced for the regular conditional probabilities $\mu_t^{\mathcal{X}_{t-1}}$ in \cref{sec:notation and conventions}, that is, to let $\tilde{\mu}_t^{x_{t-1}}( \cdot ) =  \tilde{\mu}_t^{\mathcal{X}_{t-1}}(x_{t-1})(\cdot)$ for $x_{t-1} \in \mathcal{X}_{t-1}$, and similarly for the kernel $\tilde{\nu}_t^{\mathcal{Y}_{t-1}}$. }  $\tilde{\mu}_t^{\mathcal{X}_{t-1}} : \mathcal{X}_{t-1} \rightarrow \mathcal{P}(\mathcal{X}_t)$ and $\tilde{\nu}_t^{\mathcal{Y}_{t-1}} : \mathcal{Y}_{t-1} \rightarrow \mathcal{P}(\mathcal{Y}_t)$ such that $\tilde{\mu}_t^{\mathcal{X}_{t-1}} = \mu_t^{\mathcal{X}_{t-1}}$ $\mu_{t-1}$-a.e. and $\tilde{\nu}_t^{\mathcal{Y}_{t-1}} = \nu_t^{\mathcal{Y}_{t-1}}$ $\nu_{t-1}$-a.e., respectively --- the kernel $\tilde{\mu}_t^{\mathcal{X}_{t-1}}$ is then a version of the regular conditional probability $\mu_t^{\mathcal{X}_{t-1}}$, and similarly for $\tilde{\nu}_t^{\mathcal{Y}_{t-1}}$ and $\nu_t^{\mathcal{Y}_{t-1}}$. We let 
\begin{align*}
    \mathcal{F}_{\mu, t}
    &:=
    \bigg \{  f_t : \mathcal{X}_{t-1:t} \times \mathcal{Y}_{t-1} \rightarrow \mathbb{R} \; : \;
        &&f_t(x_{t-1:t},y_{t-1}) = a_t(x_{t-1:t},y_{t-1}) - \int_{\mathcal{X}_t} a_t(x_{t-1},\tilde{x}_t, y_{t-1}) \tilde{\mu}_t^{x_{t-1}}(\mathrm{d} \tilde{x}_t), \\
        & && a_t \in L^1_b(\mathcal{X}_{t-1:t} \times \mathcal{Y}_{t-1})
    \bigg \}, \\
    \mathcal{G}_{\nu, t}
    &:=
    \bigg \{  
        g_t : \mathcal{X}_{t-1} \times \mathcal{Y}_{t-1:t} \rightarrow \mathbb{R} \; : \;
        &&g_t(x_{t-1}, y_{t-1:t}) = b_t(x_{t-1},y_{t-1:t}) - \int_{\mathcal{Y}_t} b_t(x_{t-1},y_{t-1}, \tilde{y}_t) \tilde{\nu}_t^{y_{t-1}} ( \mathrm{d} \tilde{y}_t) , \\ 
        & && b_t \in L_b^1(\mathcal{X}_{t-1} \times \mathcal{Y}_{t-1:t})
    \bigg \},
\end{align*}
and let $\mathcal{F}_{\mu, 1} := L_b^1(\mathcal{X}_{1})$ and $\mathcal{G}_{\nu, 1} := L_b^1(\mathcal{Y}_{1})$, respectively --- each $\mathcal{F}_{\mu, t}$ and each $\mathcal{G}_{\nu, t}$ is the feasible set of a dual variable. Set
\begin{align*}
    \mathcal{F}
    &:=
    \bigg \{  
        f(x,y) = f_1(x_1) + \sum_{t=2}^T f_t(x_{t-1:t}, y_{t-1}), 
        \quad (x,y) \in \mathcal{X} \times \mathcal{Y}, 
        \quad f_t \in \mathcal{F}_{\mu, t}, \quad t \in \mathbb{T}
    \bigg \}, \\
    \mathcal{G}
    &:=
    \bigg \{  
        g(x,y) = g_1(y_1) + \sum_{t=2}^T g_t(x_{t-1}, y_{t-1:t}), 
        \quad (x,y) \in \mathcal{X} \times \mathcal{Y}, 
        \quad g_t \in \mathcal{G}_{\nu, t}, \quad t \in \mathbb{T}
    \bigg \}, 
\end{align*}
and define 
\begin{align*}
    \mathcal{H} := 
    \mathcal{F} \oplus \mathcal{G}
    =
    \big \{ 
    h(x,y) = f(x,y) + g(x,y), \quad 
    (x,y) \in \mathcal{X} \times \mathcal{Y}, \quad 
    f \in \mathcal{F}, \; g \in \mathcal{G}
    \big \}.
\end{align*}

The set $\mathcal{H}$ might look somewhat peculiar; the following lemma shows how it can be related to the sets of separable, integrable and bounded functions on $\mathcal{X}$, on $\mathcal{Y}$, and on the product space, respectively. The proof is deferred to \cref{app:additional proofs}.
\begin{lemma} \label{lemma:dualspaces_subsets}
	The following inclusions hold,
	\begin{align*}
		SL_b^1(\mathcal{X})  \oplus SL_b^1(\mathcal{Y}) 
		\subseteq
		\mathcal{H} 
		\subseteq 
		SL_b^1(\mathcal{X} \times \mathcal{Y}).
	\end{align*}
\end{lemma}

The goal of this section is to show that problem \eqref{eqn:relaxed_biCOT_dual} is a dual to the RBCOT problem, that \eqref{eqn:E_relaxed_biCOT_dual} is a dual to the entropy regularized RBCOT problem, and that strong duality holds --- that is, the duality gap is zero --- for both pairs of problems. This is summarized in the following theorem. 
\begin{theorem}[Strong duality] \label{thm:strong_duality}
    Suppose that the given marginals $\mu$ and $\nu$ are Markov probability measures on $\mathcal{X}$ and $\mathcal{Y}$, respectively, and that the cost function $c \in SC_b(\mathcal{X} \times \mathcal{Y})$. Then
    \begin{subequations} \label{eqn:strong_duality} 
    \begin{align}
         \textup{\ref{eqn:relaxed_biCOT}} &= \textup{\ref{eqn:relaxed_biCOT_dual}}, \label{eqn:strong_duality_unreg} \\ 
         \textup{\ref{eqn:E_relaxed_biCOT}} &= \textup{\ref{eqn:E_relaxed_biCOT_dual}}. \label{eqn:strong_duality_reg}
    \end{align}
    \end{subequations}
\end{theorem}

\begin{remark}
We remark that the set $\mathcal{H}$ of functions is defined using general (that is, not necessarily Markov) marginal measures $\mu$ and $\nu$. It follows from \cref{thm:strong_duality} that the sets $\mathcal{F}$ and $\mathcal{G}$ represents the sequential marginal constraints (encoded by the set $\Pi_{\text{r}}(\mu, \nu)$) and the relaxed bicausal constraints \eqref{eqn:def_relaxed_bicausal}; compare this with the fact that the sequential marginal constraint on the $\mathcal{X}$-coordinates may be represented by the set of functions $SL^1_b(\mathcal{X})$, and similarly for the $\mathcal{Y}$-coordinates, which can be seen in \cref{prop:Markovian_Kantorovich_duality}. 
\end{remark}

 \subsection{Weak duality} \label{sec:weak_duality} We start by showing weak duality, that is, that the inequalities $\ge$ of \cref{eqn:strong_duality} hold. To this end, we need the following lemma, which shows that integrals of functions belonging to the set $\mathcal{H}$ taken with respect to a relaxed bicausal coupling simplifies; this is due to the characterization
\begin{align} \label{eqn:characterization_F_mu_t}
    \mathcal{F}_{\mu, t}
    \equiv
    \bigg \{
        f \in L_b^1(\mathcal{X}_{t-1:t} \times \mathcal{Y}_{t-1}) : 
        \int_{\mathcal{X}_{t}} f
        \mathrm{d} \tilde{\mu}_{t}^{\mathcal{X}_{t-1}}= 0
    \bigg \},
    \quad t \in \mathbb{T}_{\backslash 1},
\end{align}
and similarly for $\mathcal{G}_{\nu, t}$, $t \in \mathbb{T}_{\backslash 1}$.

\begin{lemma} \label{lemma:characterization_dual_fcnspace}
    For any $\pi \in \Pi_{\text{rbc}}(\mu, \nu)$ we have
    \begin{align} \label{eqn:strong_duality_pf1}
        \int h \mathrm{d} \pi
        =
        \int_{\mathcal{X}_1} f_1 \mathrm{d} \mu_1
        + 
        \int_{\mathcal{Y}_1} g_1 \mathrm{d} \nu_1
         = 
        \int h \mathrm{d} (\mu \otimes \nu),
        \quad h \in \mathcal{H},
    \end{align}
    where the functions $f_1$ and $g_1$ are such that $h = \sum_{t=1}^T f_t + g_t$ for some functions $f_t$ and $g_t$ belonging to the sets $\mathcal{F}_{\mu, t}$ and $\mathcal{G}_{\nu, t}$, respectively, for $t \in \mathbb{T}_{\backslash 1}$.
\end{lemma}

\begin{proof}
   Note that the integral of the function $h \in \mathcal{H}$ taken with respect to a measure $\pi \in \Pi_{\text{r}}(\mu, \nu)$ may be written
    \begin{align} \label{eqn:lemma_characterization_dual_fcnspace_pf1}
        \int h \mathrm{d}\pi
        =
        \int_{\mathcal{X}_1} f_1 \mathrm{d} \mu_1
        +  
        \int_{\mathcal{Y}_1} g_1 \mathrm{d} \nu_1
        + \sum_{t=2}^T 
        \int_{\mathcal{X}_{t-1:t} \times \mathcal{Y}_{t-1}} 
        f_t 
        \mathrm{d} \pi_{t-1:t, t-1}
        +
        \int_{\mathcal{X}_{t-1} \times \mathcal{Y}_{t-1:t}} 
        g_t 
        \mathrm{d} \pi_{t-1, t-1:t},
    \end{align} 
    where 
    \begin{align*}
         \int_{\mathcal{X}_{t-1:t} \times \mathcal{Y}_{t-1}} 
        f_t 
        \mathrm{d} \pi_{t-1:t, t-1}
        =
         \int_{\mathcal{X}_{t-1} \times \mathcal{Y}_{t-1}} \bigg(
         \int_{\mathcal{X}_t}
        f_t 
        \mathrm{d} \mu_{t}^{\mathcal{X}_{t-1}}
        \bigg)
        \mathrm{d} \pi_{t-1, t-1}
        =
        0, \quad t \in \mathbb{T}_{\backslash 1},
    \end{align*}
    if $\pi$ is relaxed bicausal; in the above, the first equality follows by \cref{prop:properties_relaxed_bicausal_cpls_general_marginals} (cf. item (i) implies item (ii)), and the second equality is due to \eqref{eqn:characterization_F_mu_t}. Similarly, one may show that the integrals of the functions $g_t$ cancel when $t \in \mathbb{T}_{\backslash 1}$.
\end{proof}

 We remind the reader that for $\phi : \mathcal{X} \times \mathcal{Y} \rightarrow \mathbb{R}$ bounded and integrable and $\varepsilon > 0$ we may define $R \in \mathcal{P}( \mathcal{X} \times \mathcal{Y} )$ via 
\begin{align*}
    \frac{\mathrm{d} R}{\mathrm{d} (\mu \otimes \nu)}
    =
    \frac{1}{\alpha_{\phi}} e^{-\phi/ \varepsilon }, 
    \quad \alpha_\phi := \int e^{-\phi/\varepsilon} \mathrm{d}(\mu \otimes \nu),
\end{align*}
such that the objective functional of the entropy regularized problem may be rewritten 
\begin{align*}
    \int \phi \mathrm{d} \pi + \varepsilon D_{\text{KL}}(\pi | \mu \otimes \nu)
    =
    \varepsilon D_{\text{KL}}(\pi | R) - \varepsilon \log \alpha_\phi, \quad \pi \in \mathcal{P}(\mathcal{X} \times \mathcal{Y});
\end{align*}
indeed, boundedness of the function $\phi$ gives that $R \sim \mu\otimes \nu$, and hence 
\begin{align*}
    \frac{\mathrm{d} \pi}{\mathrm{d} (\mu \otimes \nu)}
    =
    \frac{\mathrm{d} \pi }{\mathrm{d} R}
    \frac{\mathrm{d} R}{\mathrm{d} (\mu \otimes \nu)}, \quad \mu \otimes \nu \text{-a.e.}, \quad \pi \ll \mu \otimes \nu,
\end{align*}
by the chain-rule of the Radon-Nikodym derivative (see, for example, \cite[Proposition 3.9]{Folland1999}). This proves the claim for the case when $\pi \ll \mu \otimes \nu$; the other case is immediate, since then $D_{\text{KL}}(\pi | \mu \otimes \nu) = + \infty = D_{\text{KL}}(\pi | R)$. The following lemma shows that problems \eqref{eqn:relaxed_biCOT_dual} and \eqref{eqn:E_relaxed_biCOT_dual} are dual problems to the RBCOT problem and its entropy regularized counterpart.

\begin{lemma}[Weak duality] \label{lemma:weak_duality}
    Let $\mu \in \mathcal{P}(\mathcal{X})$, $\nu \in \mathcal{P}(\mathcal{Y})$, and $c \in L_b^1(\mathcal{X} \times \mathcal{Y})$. Then 
    \begin{align*}
         \textup{\ref{eqn:relaxed_biCOT}} &\ge \textup{\ref{eqn:relaxed_biCOT_dual}}, \\ 
         \textup{\ref{eqn:E_relaxed_biCOT}} &\ge \textup{\ref{eqn:E_relaxed_biCOT_dual}}.
    \end{align*}
\end{lemma}

\begin{proof}
\Cref{eqn:strong_duality_pf1} in \cref{lemma:characterization_dual_fcnspace} gives 
 \begin{align*}
        \int c \mathrm{d} \pi
        \ge 
        \int h \mathrm{d} \pi
        =
        \int h \mathrm{d} (\mu \otimes \nu), 
        \quad h \in \mathcal{H} : h \le c, 
        \quad \pi \in \Pi_{\text{rbc}}(\mu, \nu),
\end{align*}
from where we get $ \textup{\ref{eqn:relaxed_biCOT}} \ge  \textup{\ref{eqn:relaxed_biCOT_dual}}$. Similarly, using again \cref{eqn:strong_duality_pf1} in \cref{lemma:characterization_dual_fcnspace}, we get
\begin{align*}
    \int c \mathrm{d} \pi = \int c - h \mathrm{d} \pi + \int h \mathrm{d}(\mu \otimes \nu), \quad h \in \mathcal{H}, \quad \pi \in \Pi_{\text{rbc}}(\mu, \nu),
\end{align*}
where for $c$ bounded
\begin{align*}
    \int c - h \mathrm{d} \pi + \varepsilon D_{\text{KL}}(\pi | \mu \otimes \nu)
    =
    \varepsilon D_{\text{KL}}(\pi | R ) - \varepsilon \log \alpha_{c-h},
\end{align*}
with $\mathrm{d} R := \alpha_{c-h}^{-1} e^{(h-c)/ \varepsilon} \mathrm{d}(\mu \otimes \nu)$ and $\alpha_{c-h} := \int e^{(h-c)/ \varepsilon} \mathrm{d}(\mu \otimes \nu)$. Therefore, 
\begin{align*}
    \int &c \mathrm{d} \pi + \varepsilon D_{\text{KL}}(\pi | \mu \otimes \nu)
    =
     \int h \mathrm{d}(\mu \otimes \nu) + \varepsilon D_{\text{KL}}(\pi | R ) - \varepsilon \log \alpha_{c-h}  \\
     &\ge
    \int h \mathrm{d}(\mu \otimes \nu) - \varepsilon \alpha_{c-h} + \varepsilon
    =
    \int h 
    - \varepsilon e^{(h-c)/\varepsilon}
    \mathrm{d}(\mu \otimes \nu)  + \varepsilon,
    \quad h \in \mathcal{H}, \quad \pi \in \Pi_{\text{rbc}}(\mu, \nu),
\end{align*}
where the inequality is due to non-negativity of the relative entropy and to the inequality $\log z \le z  - 1$, $z \ge 0$. We thus get $\textup{\ref{eqn:E_relaxed_biCOT}} \ge  \textup{\ref{eqn:E_relaxed_biCOT_dual}}$.
\end{proof}

\subsection{Proof of \texorpdfstring{\cref{thm:strong_duality}}{Theorem 4.2}} 
We now turn to showing that the duality gap is zero for both pairs of problems. The standard method for doing so for (unregularized) OT problems with additional constraints\footnote{See the proof of \cite[Theorem 3.1]{BeiglböckHenry-LaborderePenkner2013} for an example from martingale OT, the proof of \cite[Theorem 2.1]{Zaev2015} for an example regarding OT problems equipped with certain additional linear constraints, and the proofs of \cite[Theorem 2]{Lassalle2018}, \cite[Theorem 4.3]{AcciaioBackhoffJia2021}, and \cite[Proposition 5.2]{EcksteinPammer2024} for examples from COT.} is to start by penalizing the additional constraints, thereby getting a nested infimum and supremum. Application of a minimax theorem then yields a problem where the inner infimum may be interpreted as an OT problem without any additional constraints, and one then proceeds by application of the Kantorivich OT duality (see, for example, \cite[Theorem 1.3]{Villani2003}), which identifies the OT problem with a dual problem defined over a subset of $L_b^1( \mathcal{X}) \oplus  L_b^1( \mathcal{Y})$. By rearranging the terms one arrives at a dual problem of the constrained OT problem.

In our case, we cannot rely on the classical Kantorovich OT duality, for our framework requires identification with a set of dual functions which is a subset of $SL_b^1(\mathcal{X}) \oplus SL_b^1(\mathcal{Y})$ rather than $L_b^1(\mathcal{X}) \oplus L_b^1(\mathcal{Y})$. As a remedy we give a version of the duality specifically for problems where the cost function is separable, and where the infimum is taken over the set of relaxed couplings $\Pi_{\text{r}}(\mu, \nu)$ (see \cref{prop:Markovian_Kantorovich_duality}). With slight abuse of terminology, we refer to this result as the \emph{separable Kantorovich duality}\footnote{Note that the word ``separable'' has nothing to do with the properties of the space $\mathcal{X} \times \mathcal{Y}$, but refers to the sparse structures inherent in the problem. Also note that the problems involved in the ``separable Kantorovich duality'' are not fully separable in the sense given by the optimization literature, even though they exhibit sparse structures.}. We will also make use of a --- to the best of our knowledge --- new variational representation of the relative entropy, specific for Markov probability measures (see \cref{prop:var_repr}). It is a version of the classical formula due to Donsker and Varadhan, where the supremum is taken over a set of separable functions --- this is due to the Markov property of the measures at hand. Both results are deferred to \cref{app:auxiliary results}.

We will also need a ``continuous version''\footnote{Note that in general, $\mathcal{H}^C \not \subseteq C_b(\mathcal{X} \times \mathcal{Y})$.} of the set of functions $\mathcal{H}$. To this end, for $t \in \mathbb{T}_{\backslash 1}$, we let the sets $\mathcal{F}_{\mu, t}^C$ and $\mathcal{G}_{\nu, t}^C$ be defined as the sets $\mathcal{F}_{\mu, t}$ and $\mathcal{G}_{\nu, t}$, but using bounded continuous (rather than bounded measurable) functions $a_t$ and $b_t$, and let $\mathcal{F}_{\mu, 1}^C := C_b(\mathcal{X}_1)$ and  $\mathcal{G}_{\nu, 1}^C := C_b(\mathcal{Y}_1)$. We define the set $\mathcal{F}^C$ using the sets $\mathcal{F}_{\mu, t}^C$ for $t \in \mathbb{T}$ in the same way as the set $\mathcal{F}$ was defined using the sets $\mathcal{F}_{\mu, t}$ for $t \in \mathbb{T}$, and similarly for the set $\mathcal{G}^C$. We then set $\mathcal{H}^C := \mathcal{F}^C \oplus \mathcal{G}^C$. Using the set $\mathcal{H}^C$, we may reformulate one of the claims given in \cref{prop:properties_relaxed_bicausal_cpls_general_marginals}; the following result characterizes the set of relaxed bicausal couplings in terms of integration of functions belonging to the set $\mathcal{H}^C$.
 
 \begin{corollary} \label{cor:characterization_of_rbc_couplings_in_terms_of_HC}
     Let $\mu$ and $\nu$ be probability measures on $\mathcal{X}$ and $\mathcal{Y}$, respectively, and let $\pi \in \Pi_{\text{r}}(\mu, \nu)$. Then $\pi \in \Pi_{\text{rbc}}(\mu, \nu)$ if and only if 
     it satisfies \cref{eqn:strong_duality_pf1} for all $h \in \mathcal{H}^C$.
 \end{corollary}

\begin{proof}
    For any $h \in \mathcal{H}^C$, given functions $f_t \in \mathcal{F}_{\mu, t}^C$ and $g_t \in \mathcal{G}_{\nu, t}^C$, $t \in \mathbb{T}$, such that $h = \sum_{t=1}^T f_t + g_t$, note that for $\pi \in \Pi_{\text{r}}(\mu, \nu)$ the integral on the left-hand side of \cref{eqn:strong_duality_pf1} may be written as in \eqref{eqn:lemma_characterization_dual_fcnspace_pf1}.
    Moreover, recall that $\pi \in \Pi_{\text{r}}(\mu, \nu)$ satisfies equations \eqref{eqn:lemma_properties_relaxed_bicausal_cpls_general_marginals_mu0} and \eqref{eqn:lemma_properties_relaxed_bicausal_cpls_general_marginals_nu0}. Hence, by \cref{prop:properties_relaxed_bicausal_cpls_general_marginals} (cf. the equivalence between item (i) and item (iii)), together with the definition of the functions $f_t$ and $g_t$, we get that that $\pi \in \Pi_{\text{rbc}}(\mu, \nu)$ if and only if the integrals corresponding to $t \in \mathbb{T}_{\backslash 1 }$ in \eqref{eqn:lemma_characterization_dual_fcnspace_pf1} are all equal to zero for arbitrary choices of $f_t \in \mathcal{F}_{\mu, t}^C$ and $g_t \in \mathcal{G}_{\nu, t}^C$, $t \in \mathbb{T}$. This, together with the fact that $\mu \otimes \nu \in \Pi_{\text{rbc}}(\mu, \nu)$, gives the result.
\end{proof}

We now give the proof of \cref{thm:strong_duality}.
\begin{proof}[Proof of \cref{thm:strong_duality}]	
	Consider the unregularized case \eqref{eqn:strong_duality_unreg}. It follows from \cref{cor:characterization_of_rbc_couplings_in_terms_of_HC} that
    \begin{align*} 
        \textup{\ref{eqn:relaxed_biCOT}} 
        =
        \inf_{\pi \in \Pi_{\text{r}}(\mu, \nu)} 
        \sup_{h \in \mathcal{H}^C}     
        \int c + h \mathrm{d} \pi
        - \int h \mathrm{d}(\mu \otimes \nu) ,
    \end{align*}
    where the order of the infimum and the supremum on the right-hand side may be interchanged. Indeed, by similar arguments as in the proof of \cref{prop:properties_relaxed_bicausal_cpls_general_marginals} there exist stronger Polish topologies $\tau_{\mathcal{X}}$ and $\tau_{\mathcal{Y}}$ on $\mathcal{X}$ and $\mathcal{Y}$, respectively, such that their Borel sets coincide with the Borel sets of the corresponding Euclidean topology and such that $\mathcal{H}^C \subseteq C_b(\mathcal{X} \times \mathcal{Y}, \tau_{\mathcal{X}} \times \tau_{\mathcal{Y}})$.
    Moreover, the set of relaxed couplings $\Pi_{\text{r}}(\mu, \nu)$ is a convex and weakly compact subset of $\mathcal{P}(\mathcal{X} \times \mathcal{Y}, \tau_{\mathcal{X}} \times \tau_{\mathcal{Y}})$ (cf. \cref{lemma:relaxed_cpls_is_cvx_compact}), and the map $\pi \mapsto \int c + h \mathrm{d} \pi$ is linear and weakly continuous on $\Pi_{\text{r}}(\mu, \nu)$ for any $h \in \mathcal{H}^C$ when $\mathcal{X} \times \mathcal{Y}$ is equipped with $\tau_{\mathcal{X}} \times \tau_{\mathcal{Y}}$. Therefore, the assertions of the minimax theorem \cite[Theorem 45.8]{strasser1985} hold, and hence
    \begin{align*} 
     \textup{\ref{eqn:relaxed_biCOT}} 
        =
        \sup_{h \in \mathcal{H}^C}  
        \inf_{\pi \in \Pi_{\text{r}}(\mu, \nu)}
        \int c + h \mathrm{d} \pi
        &- \int h \mathrm{d} (\mu \otimes \nu).
    \end{align*}
    Application of the separable Kantorovich duality (cf. \cref{prop:Markovian_Kantorovich_duality}) to the inner infimum then yields 
    \begin{align*}  
     \textup{\ref{eqn:relaxed_biCOT}} =
        &\sup_{
        \substack{
        h \in \mathcal{H}^C, \\
        \varphi \in SL_b^1(\mathcal{X}), \\
        \psi \in SL_b^1(\mathcal{Y}): \\
        \varphi + \psi \le c + h 
        }
        }
        \int_{\mathcal{X}} \varphi \mathrm{d} \mu
        +
        \int_{\mathcal{Y}} \psi \mathrm{d} \nu
        - \int h \mathrm{d} (\mu \otimes \nu)
        \le
        \sup_{
        \substack{
        \tilde{h} \in \mathcal{H}: \\
        \tilde{h} \le c
        }
        }
        \int \tilde{h} \mathrm{d}(\mu \otimes \nu)
        \equiv
        \textup{\ref{eqn:relaxed_biCOT_dual}},
    \end{align*}
    using the first inclusion given in \cref{lemma:dualspaces_subsets} and that $\mathcal{H}$ is a linear space. This, together with the already established weak duality (cf. \cref{lemma:weak_duality}), shows \eqref{eqn:strong_duality_unreg}.

    For the regularized case \eqref{eqn:strong_duality_reg}, we note that it follows from \cref{thm:equiv_primal_problems} that 
    \begin{align*}
        \textup{\ref{eqn:E_relaxed_biCOT}}
        &=
        \inf_{ \pi \in \Pi_{\text{rbc}}(\mu, \nu)}
        \int c \mathrm{d} \pi + \varepsilon D_{\text{KL}}(M(\pi) | \mu \otimes \nu) \\
        &=
        \inf_{ \pi \in \Pi_{\text{rbc}}(\mu, \nu)}
        \sup_{u \in SC_b(\mathcal{X} \times \mathcal{Y})}
        \int c + \varepsilon u \mathrm{d} \pi - \varepsilon \int e^{u} \mathrm{d} (\mu \otimes \nu) + \varepsilon, \\
        &=
        \inf_{ \pi \in \Pi_{\text{rbc}}(\mu, \nu)}
        \sup_{v \in SC_b(\mathcal{X} \times \mathcal{Y})}
        \int v \mathrm{d} \pi - \varepsilon \int e^{(v - c) / \varepsilon} \mathrm{d} (\mu \otimes \nu) + \varepsilon,
    \end{align*}
    where the second equality is due to the variational representation of the relative entropy given in  \cref{prop:var_repr}, combined with \cref{lemma:markovian_projection_equal_laws}. Then note that the set of relaxed bicausal couplings $\Pi_{\text{rbc}}(\mu, \nu)$ is a convex and weakly compact subset of $\mathcal{P}(\mathcal{X} \times \mathcal{Y})$ (cf. \cref{prop:properties_relaxed_bicausal_cpls_general_marginals}), and that the set $SC_b(\mathcal{X} \times \mathcal{Y})$ is a convex subset of the vector space $C_b(\mathcal{X} \times \mathcal{Y})$. Also note that the map $\pi \mapsto \int  v \mathrm{d} \pi$ is linear, hence convex, and weakly continuous on $\Pi_{\text{rbc}}(\mu, \nu)$ for every $v \in SC_b(\mathcal{X} \times \mathcal{Y})$, and that the map $v \mapsto \int v \mathrm{d} \pi - \varepsilon \int e^{(v - c)/ \varepsilon} \mathrm{d} (\mu \otimes \nu)$ is concave on $SC_b(\mathcal{X} \times \mathcal{Y})$ for every $\pi \in \Pi_{\text{rbc}}(\mu, \nu)$. Therefore, the minimax theorem \cite[Theorem 45.8]{strasser1985} holds, and we may interchange the order of the infimum and the supremum on the right-hand side of the above, to get
     \begin{align*}
     	\textup{\ref{eqn:E_relaxed_biCOT}} 
     	&=
        \sup_{v \in SC_b(\mathcal{X} \times \mathcal{Y})}
     	\inf_{ \pi \in \Pi_{\text{rbc}}(\mu, \nu)}
        \int v \mathrm{d} \pi - \varepsilon \int e^{(v - c) / \varepsilon} \mathrm{d} (\mu \otimes \nu) + \varepsilon \\
        &=
        \sup_{v \in SC_b(\mathcal{X} \times \mathcal{Y})}
     	\sup_{ \substack{h \in \mathcal{H} :\\  h \le v} }
        \int h \mathrm{d} (\mu \otimes \nu ) - \varepsilon \int e^{(v - c) / \varepsilon} \mathrm{d} (\mu \otimes \nu) + \varepsilon \\
        &\le 
        \sup_{h \in \mathcal{H} }
        \int h  - \varepsilon e^{(h - c) / \varepsilon} \mathrm{d} (\mu \otimes \nu) + \varepsilon
        \equiv
        \textup{\ref{eqn:E_relaxed_biCOT_dual}},
     \end{align*}
    where the second equality follows from application of \eqref{eqn:strong_duality_unreg} to the inner infimum. Combining the above with the previously established weak duality (cf. \cref{lemma:weak_duality}), shows \eqref{eqn:strong_duality_reg} and completes the proof.
\end{proof}

\begin{remark}
    The observant reader might notice that the assumption that the given marginals $\mu \in \mathcal{P}(\mathcal{X})$ and $\nu \in \mathcal{P}(\mathcal{Y})$ are Markov probability measures is in fact only used to show \eqref{eqn:strong_duality_reg}, while \eqref{eqn:strong_duality_unreg} holds also for non-Markovian marginals. We have chosen to formulate \cref{thm:strong_duality} under the same assumptions for both pairs of problems though, to keep the presentation as streamlined as possible. 
\end{remark}

\section{Optimality conditions} \label{sec:optimality_conditions}
In this section we derive the \emph{low-dimensional bicausal Schrödinger equations} and prove that they are necessary and sufficient optimality conditions for the dual of the entropy regularized RBCOT problem. We also establish that any minimizer to the entropy regularized RBCOT problem may be parameterized in terms of a solution to our low-dimensional bicausal Schrödinger equations; this recovers the Markov property of such a minimizer, previously given in \cref{thm:equiv_primal_problems}.

\subsection{The low-dimensional bicausal Schrödinger equations}
The low-dimensional bicausal Schrödinger equations are, for $(x, y) \in \mathcal{X} \times \mathcal{Y}$, 
\begin{subequations} \label{eqn:lemma_dual_optsol_def_fg}
	\begin{align}
		f_t(x_{t-1:t}, y_{t-1}) 
		&= 
		a_t(x_{t-1:t}, y_{t-1}) 
		- \int_{\mathcal{X}_t}
		a_t(x_{t-1}, \tilde{x}_t, y_{t-1}) 
		\tilde{\mu}_t^{x_{t-1}}(\mathrm{d} \tilde{x}_t), && t \in \mathbb{T}_{\backslash 1}, \label{eqn:lemma_dual_optsol_def_ft} \\
		f_1(x_1) 
		&=
		a_1(x_1), \label{eqn:lemma_dual_optsol_def_f1} \\
		g_t(x_{t-1}, y_{t-1:t}) 
		&= 
		b_t(x_{t-1}, y_{t-1:t}) 
		- \int_{\mathcal{Y}_t}
		b_t(x_{t-1}, y_{t-1}, \tilde{y}_t) 
		\tilde{\nu}_t^{y_{t-1}}( \mathrm{d} \tilde{y}_t), && t \in \mathbb{T}_{\backslash 1}, \label{eqn:lemma_dual_optsol_def_gt} \\
		g_1(y_1) 
		&=
		b_1(y_1), \label{eqn:lemma_dual_optsol_def_g1}
	\end{align}
\end{subequations}
where the auxiliary functions $a_1, \dots , a_T$ and $b_1, \dots , b_T$ are defined as
\begin{subequations} \label{eqn:lemma_dual_optsol_optconds}
	\begin{align}
		e^{-a_T(x_{T-1:T}, y_{T-1})/\varepsilon}
		&:=
		\int_{\mathcal{Y}_T} e^{(g_T(x_{T-1}, y_{T-1:T}) - c_T(x_{T-1:T}, y_{T-1:T})/ \varepsilon)} \tilde{\nu}_T^{y_{T-1}}( \mathrm{d} y_T),  \label{eqn:lemma_dual_optsol_optconds_aT}\\
		e^{-a_t(x_{t-1:t}, y_{t-1})/\varepsilon} 
		&:=
		\int_{\mathcal{Y}_t} 
		e^{(g_t(x_{t-1}, y_{t-1:t}) - c_t(x_{t-1:t}, y_{t-1:t})
			- \int_{\mathcal{X}_{t+1}} \hspace{-0.5cm} a_{t+1}(x_{t:t+1}, y_t) \tilde{\mu}_{t+1}^{x_{t}}(\mathrm{d} x_{t+1})
			)/ \varepsilon }\label{eqn:lemma_dual_optsol_optconds_at}
		\tilde{\nu}_t^{y_{t-1}}( \mathrm{d} y_t), \\
		e^{-a_1(x_1)/\varepsilon}
		&:=
		\int_{\mathcal{Y}_1}
		e^{(g_1(y_1) - \int_{\mathcal{X}_2} a_2(x_{1:2}, y_1) \tilde{\mu}_2^{x_1}( \mathrm{d} x_2) )/ \varepsilon} \nu_1(\mathrm{d} y_1), \label{eqn:lemma_dual_optsol_optconds_a1} \\
		e^{-b_T(x_{T-1}, y_{T-1:T})/\varepsilon}
		&:=
		\int_{\mathcal{X}_T} e^{(f_T(x_{T-1:T}, y_{T-1}) - c_T(x_{T-1:T},  y_{T-1:T})/ \varepsilon)} \tilde{\mu}_T^{x_{T-1}}( \mathrm{d} x_T),  \label{eqn:lemma_dual_optsol_optconds_bT} \\
		e^{-b_t(x_{t-1}, y_{t-1:t})/\varepsilon} 
		&:=
		\int_{\mathcal{X}_t} 
		e^{(f_t(x_{t-1:t}, y_{t-1}) - c_t(x_{t-1:t}, y_{t-1:t})
			- \int_{\mathcal{Y}_{t+1}} \hspace{-0.5cm} b_{t+1}(x_t, y_{t:t+1}) \tilde{\nu}_{t+1}^{y_t}( \mathrm{d} y_{t+1})
			)/ \varepsilon } \tilde{\mu}_t^{x_{t-1}}(\mathrm{d} x_t), \label{eqn:lemma_dual_optsol_optconds_bt} \\
		e^{-b_1(y_1)/\varepsilon}
		&:=
		\int_{\mathcal{X}_1}
		e^{(f_1(x_1) - \int_{\mathcal{Y}_2} b_2(x_{1}, y_{1:2}) \tilde{\nu}_2^{y_1}( \mathrm{d} y_2)
			)/ \varepsilon} \mu_1( \mathrm{d} x_1),
		\label{eqn:lemma_dual_optsol_optconds_b1}
	\end{align}
\end{subequations}
for $t \in \{2, \dots , T-1\}$.

\begin{remark}[Comparison with the general bicausal Schrödinger equations]
\label{rem:comparison_general_case} 
Our low-dimensional version \eqref{eqn:lemma_dual_optsol_def_fg} of the bicausal Schrödinger equations look similar to the general version thereof, previously discussed in \cref{sec:problem_formulation}, but is crucially different in the sense that each equation involves at most two subsequent time points --- hence they are low-dimensional. This allows for a memory-efficient practical implementation for finite-dimensional problems, using matrices and vectors rather than high-dimensional tensors. When the given marginal laws are Markov probability measures on $\mathcal{X}$ and $\mathcal{Y}$, respectively, and the cost function belongs to the set  $SL_b^1(\mathcal{X} \times \mathcal{Y})$, it can be shown that a solution our low-dimensional bicausal Schrödinger equations \eqref{eqn:lemma_dual_optsol_def_fg} induces a solution to the general bicausal Schrödinger equations, and that if a solution $f, g$ of the latter is such that either the function $f$ or the function $g$ is separable, then both functions are separable, and solve the low-dimensional bicausal Schrödinger equations \eqref{eqn:lemma_dual_optsol_def_fg}.
\end{remark}

\subsection{Necessity and sufficiency}
We now show that the low-dimensional Schrödinger equations are necessary and sufficient optimality conditions for the entropic dual; when doing so, we will see that arguments from general entropic BCOT (we refer the reader to  \cite[Section 5 and 6]{EcksteinPammer2024}) may be modified to suit our sparse setting.

First, we show that in case a primal feasible measure can be parameterized in terms of a function belonging to the dual space $\mathcal{H}$, then this measure is the unique optimal solution to the entropy regularized RBCOT problem.
\begin{lemma} \label{lemma:primalsol_by_dualsol}
	Suppose that the cost function $c$ is bounded and measurable, and that there exists a relaxed bicausal coupling $\pi \in \Pi_{\text{rbc}}(\mu, \nu)$ of the form
	\begin{align} \label{eqn:primalsol_by_dualsol}
		\mathrm{d} \pi
		=
		\frac{1}{\alpha_{c-h}} e^{(h-c)/ \varepsilon} \mathrm{d} (\mu \otimes \nu), 
        \quad \alpha_{c-h} := \int e^{(h-c)/ \varepsilon} \mathrm{d} (\mu \otimes \nu),
	\end{align}
    for some function $h \in \mathcal{H}$. Then $\pi$ is an optimal solution of the entropy regularized RBCOT problem \eqref{eqn:E_relaxed_biCOT}, and the value of the problem is $\int h \mathrm{d} (\mu \otimes \nu) - \varepsilon \log \alpha_{c-h}$. 
\end{lemma}

\begin{proof}
	Recall from \cref{sec:weak_duality} that the objective functional of problem \eqref{eqn:E_relaxed_biCOT} equals $\varepsilon D_{\text{KL}}(\pi | R) - \varepsilon \log \alpha_c$ for $\mathrm{d} R:= \alpha_c^{-1} e^{-c/ \varepsilon} \mathrm{d} (\mu \otimes \nu)$ and $\alpha_c := \int e^{-c/ \varepsilon} \mathrm{d} (\mu \otimes \nu)$, and note that $\pi \sim R \sim (\mu \otimes \nu)$, due to boundedness of the functions $h$ and $c$. To show optimality of the measure $\pi$, it is enough to show that 
    \begin{align} \label{eqn:lemma_primalsol_by_dualsol}
        D_{\text{KL}}(\pi | R) 
        \le 
         D_{\text{KL}}(\tilde{\pi} | R), \quad \tilde{\pi} \in \Pi_{\text{rbc}}(\mu, \nu).
    \end{align}
    Therefore, let $\tilde{\pi} \in \Pi_{\text{rbc}}(\mu, \nu)$ be such that $ D_{\text{KL}}(\tilde{\pi} | R) < +\infty$, and note that
    \begin{align*}
         \varepsilon D_{\text{KL}}(\tilde{\pi} | R)
         &=
         \varepsilon D_{\text{KL}}(\tilde{\pi} | \pi ) 
         + \varepsilon \log \frac{\alpha_c}{\alpha_{c-h}}
         +
         \int h \mathrm{d} \tilde{\pi}  
         =
         \varepsilon D_{\text{KL}}(\tilde{\pi} | \pi ) 
         + \varepsilon \log \frac{\alpha_c}{\alpha_{c-h}}
         +
         \int h \mathrm{d} \pi \\
         &=
         \varepsilon D_{\text{KL}}(\tilde{\pi} | \pi )
         + 
         \varepsilon D_{\text{KL}}(\pi | R).
    \end{align*}
    In the above, the first and third equalities follow from the chain rule of the Radon-Nikodym derivative and from 
    \begin{align}  \label{eqn:lemma_primalsol_by_dualsol_pf1}
        \mathrm{d} \pi
        =
        \frac{\alpha_c}{\alpha_{c-h}} e^{h/ \varepsilon} \mathrm{d} R, 
    \end{align}
    and the second equality follows from the fact that both $\tilde{\pi}$ and $\pi$ satisfy \cref{eqn:strong_duality_pf1}. Since $\varepsilon D_{\text{KL}}(\tilde{\pi} | \pi )\ge 0$, the inequality \eqref{eqn:lemma_primalsol_by_dualsol} follows, which shows optimality of the measure $\pi$. Combining this with 
    \begin{align*}
        \varepsilon D_{\text{KL}}(\pi | R) - \varepsilon \log \alpha_c
        =
        \int h \mathrm{d} \pi + \varepsilon \log \frac{\alpha_c}{\alpha_{c-h}} - \varepsilon \log \alpha_c
        =
         \int h \mathrm{d} (\mu \otimes \nu) -  \varepsilon \log \alpha_{c-h},
    \end{align*}
    where the first equality is due to \eqref{eqn:lemma_primalsol_by_dualsol_pf1} and the second equality follows from \eqref{eqn:strong_duality_pf1}, yields the last assertion.
\end{proof}

\begin{remark}
\Cref{lemma:primalsol_by_dualsol} is stated without any assumptions regarding the structure of the cost function $c$ or regarding the Markov property of the given marginals $\mu$ and $\nu$. Note, however, that it follows from \cref{lemma:new_reference_measure_is_markov} that the probability measure given in \eqref{eqn:primalsol_by_dualsol} is a Markov measure whenever the given marginals are Markov probability measures and the cost function is separable, since then the function $c-h$ is also separable for $h \in \mathcal{H}$ (cf. the second inclusion given in \cref{lemma:dualspaces_subsets}). This is in line with \cref{thm:equiv_primal_problems}, which states that any optimal solution of problem \eqref{eqn:E_relaxed_biCOT} is a Markov probability measure when the cost function is separable and the given marginals are Markov. 
\end{remark}

The following lemma states that the low-dimensional bicausal Schrödinger equations are sufficient conditions for optimality in the entropic dual problem; necessity will be given in \cref{lemma:necessity}.

\begin{lemma} \label{lemma:sufficiency}
	Suppose that $\mu$ and $\nu$ are Markov probability measures on $\mathcal{X}$ and $\mathcal{Y}$, respectively, that the cost function $c \in SC_b(\mathcal{X} \times \mathcal{Y})$, and let the integrable and bounded functions $f_1, f_2, \dots, f_T$ and $g_1, g_2, \dots , g_T$ be a solution to the low-dimensional bicausal Schrödinger equations \eqref{eqn:lemma_dual_optsol_def_fg}. Then the function $\sum_{t=1}^T f_t + g_t =: h \in \mathcal{H}$ is an optimal solution to problem \eqref{eqn:E_relaxed_biCOT_dual}, and it induces a relaxed bicausal coupling $\pi$ of $\mu$ and $\nu$ via \eqref{eqn:primalsol_by_dualsol} with $\alpha_{c-h} = 1$, which is a Markov probability measure.
\end{lemma}

\begin{proof}
	It is immediate from the construction that the function $h$ belongs to the set $\mathcal{H}$, and thus it is feasible to problem \eqref{eqn:E_relaxed_biCOT_dual}. Moreover, strong duality holds (cf. \cref{thm:strong_duality}), and to show optimality of $h$ it is therefore enough to show that the function $h$ satisfies 
    \begin{align} \label{eqn:prop_alt_optconds_sufficient_necessary_pf0}
        \int h - \varepsilon e^{(h - c)/\varepsilon} \mathrm{d} (\mu \otimes \nu) + \varepsilon
        =
        \textup{\ref{eqn:E_relaxed_biCOT}}.
    \end{align}

    Let the measure $\pi \in \mathcal{P}(\mathcal{X} \times \mathcal{Y})$ be defined as in \eqref{eqn:primalsol_by_dualsol}, using the given function $h$ and the cost function $c$. We now show that $\pi \in \Pi_{\text{rbc}}(\mu, \nu)$; to do so, note that it satisfies 
    \begin{align} \label{eqn:prop_alt_optconds_sufficient_necessary_pf1}
          \pi_{1:t-1,1:t-1}
        \otimes  \pi_{t,t}^{\mathcal{X}_{1:t-1}, \mathcal{Y}_{1:t-1}}
        =
        \pi_{1:t,1:t}, \quad t \in \mathbb{T}_{\backslash 1}.
    \end{align}
    Moreover, note that \eqref{eqn:lemma_dual_optsol_def_ft} yields
    \begin{equation} \label{eqn:lemma_dual_optsol_pf2}
    \begin{aligned}
        e^{ \int_{\mathcal{X}_{t+1}} a_{t+1} \mathrm{d} \tilde{\mu}_{t+1}^{\mathcal{X}_t} /\varepsilon} 
        \int_{\mathcal{X}_{t+1:T} \times \mathcal{Y}_{t+1:T}} 
        \prod_{j=t+1}^{T}
         e^{( f_j + g_j - c_j )/ \varepsilon } 
        \mathrm{d} (\mu \otimes \nu)_{t+1:T, t+1:T}^{\mathcal{X}_t, \mathcal{Y}_t} 
        = 1, \quad (\mu \otimes \nu)_{t,t} \text{-a.e.},
    \end{aligned}
    \end{equation}
    for $t \in \{1, 2, \dots , T-1\}$ --- this follows since $\mu_{t+1}^{\mathcal{X}_{t}} = \tilde{\mu}_{t+1}^{\mathcal{X}_{t}}$ $\mu_t$-a.e. and $\nu_{t+1}^{\mathcal{Y}_{t}} = \tilde{\nu}_{t+1}^{\mathcal{Y}_{t}}$ $\nu_t$-a.e., respectively, by noting that by using \eqref{eqn:lemma_dual_optsol_def_ft} for $t=T$ and \eqref{eqn:lemma_dual_optsol_optconds_aT},
    \begin{equation} \label{eqn:lemma_dual_optsol_pf3}
    \begin{aligned}
        e^{\int_{\mathcal{X}_T} a_T \mathrm{d} \tilde{\mu}_T^{\mathcal{X}_{T-1}} / \varepsilon} \int_{\mathcal{X}_T} &e^{f_T
        / \varepsilon}
        \int_{\mathcal{Y}_T} e^{(g_T - c_T)/ \varepsilon}
        \mathrm{d} \tilde{\nu}_T^{\mathcal{Y}_{T-1}} \mathrm{d} \tilde{\mu}_T^{\mathcal{X}_{T-1}} = 1,
    \end{aligned}
    \end{equation}
    and then continuing by backward recursion. Indeed, the next step becomes
    \begin{align*}
        & e^{\int_{\mathcal{X}_{T-1}} \hspace{-0.5cm}a_{T-1} \mathrm{d} \tilde{\mu}_{T-1}^{\mathcal{X}_{T-2}}/\varepsilon}
        \int_{\mathcal{X}_{T-1}} 
        e^{f_{T-1} / \varepsilon}
        \int_{\mathcal{Y}_{T-1}}
        e^{(g_{T-1} - c_{T-1})/\varepsilon}
        \int_{\mathcal{X}_T}
        e^{f_T/\varepsilon}
        \int_{\mathcal{Y}_T}
        e^{(g_T - c_T)/\varepsilon} 
        \mathrm{d} \tilde{\nu}_T^{\mathcal{Y}_{T-1}}
        \mathrm{d} \tilde{\mu}_T^{\mathcal{X}_{T-1}}
        \mathrm{d} \tilde{\nu}_{T-1}^{\mathcal{Y}_{T-2}}
        \mathrm{d} \tilde{\mu}_{T-1}^{\mathcal{X}_{T-2}} \\
        &=
        e^{\int_{\mathcal{X}_{T-1}} \hspace{-0.5cm}a_{T-1} \mathrm{d} \tilde{\mu}_{T-1}^{\mathcal{X}_{T-2}}/\varepsilon}
        \int_{\mathcal{X}_{T-1}} 
        e^{f_{T-1}/ \varepsilon}
        \int_{\mathcal{Y}_{T-1}}
        e^{(g_{T-1} - c_{T-1} - \int_{\mathcal{X}_{T}} a_T \mathrm{d} \tilde{\mu}_T^{\mathcal{X}_{T-1}})/\varepsilon}
        \mathrm{d} \tilde{\nu}_{T-1}^{\mathcal{Y}_{T-2}}
        \mathrm{d} \tilde{\mu}_{T-1}^{\mathcal{X}_{T-2}} 
        = 1,
    \end{align*}
    where the first equality is due to \eqref{eqn:lemma_dual_optsol_pf3} and the second equality follows by using \eqref{eqn:lemma_dual_optsol_def_ft} and \eqref{eqn:lemma_dual_optsol_optconds_at} for $t=T-1$. In particular, we get from \eqref{eqn:lemma_dual_optsol_pf2} that the normalizing constant $\alpha_{c-h}$ used in the definition of the measure $\pi$ satisfies
    \begin{align}  \label{eqn:lemma_dual_optsol_pf3.5}
        \alpha_{c-h} = \int_{\mathcal{X}_1 \times \mathcal{Y}_1} e^{(f_1 + g_1 - \int_{\mathcal{X}_2} a_2 \mathrm{d} \tilde{\mu}_2^{\mathcal{X}_1})/ \varepsilon} \mathrm{d} (\mu \otimes \nu)_{1,1} = 1,
    \end{align}
    where the second equality follows from \eqref{eqn:lemma_dual_optsol_def_f1} and \eqref{eqn:lemma_dual_optsol_optconds_a1}. Application of \eqref{eqn:lemma_dual_optsol_pf2} and \eqref{eqn:lemma_dual_optsol_pf3.5} yields 
    \begin{align}
        \mathrm{d} \pi_{1:t, 1:t}
        &=
        e^{(f_1 + g_1)/ \varepsilon }
        \bigg( 
        \prod_{j=2}^t
        e^{(f_j + g_j - c_j)/\varepsilon }
        \bigg) 
        e^{-\int_{\mathcal{X}_{t+1}}  a_{t+1} \mathrm{d} \tilde{\mu}_{t+1}^{\mathcal{X}_{t}}/ \varepsilon}
        \mathrm{d} (\mu \otimes \nu)_{1:t, 1:t}, \quad t \in \{2, \dots , T-1\}, \nonumber \\
       \mathrm{d} \pi_{1,1}
        &=
         e^{ (f_1 + g_1 
         - \int_{\mathcal{X}_2} a_2 \mathrm{d} \tilde{\mu}_2^{\mathcal{X}_1}) / \varepsilon}
         \mathrm{d} (\mu \otimes \nu)_{1,1}, \label{eqn:lemma_dual_optsol_pf4}
    \end{align}
    from where we use \eqref{eqn:prop_alt_optconds_sufficient_necessary_pf1} to identify
    $ \mathrm{d} \pi_{T,T}^{\mathcal{X}_{1:T-1}, \mathcal{Y}_{1:T-1}} = e^{ (a_T + g_T - c_T) / \varepsilon}
        \mathrm{d}(\mu \otimes \nu)_{T,T}^{\mathcal{X}_{T-1}, \mathcal{Y}_{T-1}}$ $\pi_{1:T-1, 1:T-1}$-a.e., and $\mathrm{d} \pi_{t,t}^{\mathcal{X}_{1:t-1}, \mathcal{Y}_{1:t-1}} =
         e^{ (a_t + g_t - c_t
        - \int_{\mathcal{X}_{t+1}} a_{t+1} \mathrm{d}  \tilde{\mu}_{t+1}^{\mathcal{X}_t} )
        /\varepsilon}
        \mathrm{d}(\mu \otimes \nu)_{t,t}^{\mathcal{X}_{t-1}, \mathcal{Y}_{t-1}}$ $\pi_{1:t-1, 1:t-1}$-a.e. for $t \in \{2, \dots, T-1 \}$.
    We note that the right-hand side for $t \in \{3, \dots , T\}$ is independent of the variables $(x_{1:t-2}, y_{1:t-2}) \in \mathcal{X}_{1:t-2} \times \mathcal{Y}_{1:t-2}$, and therefore, so is the left-hand side --- hence the probability measure $\pi$ is Markov, and we may write
    \begin{equation} \label{eqn:lemma_dual_optsol_pf5}
    \begin{aligned}
        \mathrm{d} \pi_{T,T}^{\mathcal{X}_{T-1}, \mathcal{Y}_{T-1}}
        =&
         e^{ (a_T + g_T - c_T) / \varepsilon}
        \mathrm{d}(\mu \otimes \nu)_{T,T}^{\mathcal{X}_{T-1}, \mathcal{Y}_{T-1}}, 
        && \pi_{T-1, T-1} \text{-a.e.}, \\
        \mathrm{d} \pi_{t,t}^{\mathcal{X}_{t-1}, \mathcal{Y}_{t-1}}
        =&
         e^{ (a_t + g_t - c_t
        - \int_{\mathcal{X}_{t+1}} a_{t+1} \mathrm{d}  \tilde{\mu}_{t+1}^{\mathcal{X}_t} )
        /\varepsilon}
        \mathrm{d}(\mu \otimes \nu)_{t,t}^{\mathcal{X}_{t-1}, \mathcal{Y}_{t-1}}, 
        && \pi_{t-1, t-1} \text{-a.e.},
        \quad t \in \{2, \dots, T-1 \}.
    \end{aligned}
    \end{equation} 
    Moreover, it follows from \eqref{eqn:lemma_dual_optsol_pf4}, \eqref{eqn:lemma_dual_optsol_def_f1} and \eqref{eqn:lemma_dual_optsol_optconds_a1} that
    \begin{align*}
        \mathrm{d} \pi_{1,0}
        =
        e^{f_1/ \varepsilon } 
        \mathrm{d} \mu_1
        \int_{\mathcal{Y}_1} 
        e^{ (g_1
         - \int_{\mathcal{X}_2} a_2 \mathrm{d} \tilde{\mu}_2^{\mathcal{X}_1}
         ) / \varepsilon}
        \mathrm{d} \nu_{1}
        = \mathrm{d} \mu_1,
    \end{align*}
     and similarly it follows from \eqref{eqn:lemma_dual_optsol_pf5}, \eqref{eqn:lemma_dual_optsol_optconds_aT} and \eqref{eqn:lemma_dual_optsol_optconds_at} that $\pi_{t,0}^{\mathcal{X}_{t-1}, \mathcal{Y}_{t-1}} = \mu_t^{\mathcal{X}_{t-1}}$ $\pi_{t-1, t-1}$-a.e. for $t \in \mathbb{T}_{\backslash 1}$. A symmetric argument yields that  $\pi_{0,1} = \nu_1$ and that $\pi_{0,t}^{\mathcal{X}_{t-1}, \mathcal{Y}_{t-1}} = \nu_t^{\mathcal{Y}_{t-1}}$ $\pi_{t-1, t-1}$-a.e. for $t \in \mathbb{T}_{\backslash 1}$. This shows (cf. \cref{prop:properties_relaxed_bicausal_cpls_general_marginals}; item (ii) implies item (i)) that $\pi \in \Pi_{\text{rbc}}(\mu, \nu)$ --- that is, $\pi$ is feasible to problem \eqref{eqn:E_relaxed_biCOT}. The assumptions of \cref{lemma:primalsol_by_dualsol} are then satisfied, which shows that the measure $\pi$ is an optimal solution to problem \eqref{eqn:E_relaxed_biCOT} and that the problem value is given by
    \begin{align*}
        \textup{\ref{eqn:E_relaxed_biCOT}} 
        =
        \int h \mathrm{d} (\mu \otimes \nu),
    \end{align*}
    where we have used \eqref{eqn:lemma_dual_optsol_pf3.5}. As for the value of the dual objective functional evaluated in $h$, using again \eqref{eqn:lemma_dual_optsol_pf3.5}, we get
    \begin{align*}
        \int h - \varepsilon e^{(h - c)/\varepsilon} \mathrm{d} (\mu \otimes \nu) + \varepsilon
        =
         \int h \mathrm{d} (\mu \otimes \nu) 
         - \varepsilon \alpha_{c-h}
         + \varepsilon
         =
         \int h \mathrm{d} (\mu \otimes \nu).
    \end{align*}
    This shows \eqref{eqn:prop_alt_optconds_sufficient_necessary_pf0}, and we conclude that the function $h$ is indeed an optimal solution to problem \eqref{eqn:E_relaxed_biCOT_dual}.
\end{proof}

\begin{lemma} \label{lemma:necessity}
    Suppose that $c \in SL_b^1(\mathcal{X} \times \mathcal{Y})$ and that $\mu$ and $\nu$ are Markov probability measures on $\mathcal{X}$ and $\mathcal{Y}$, respectively. Then any maximizer $\sum_{t=1}^T f_t + g_t =: h \in \mathcal{H}$ of problem \eqref{eqn:E_relaxed_biCOT_dual} satisfies the low-dimensional bicausal Schrödinger equations \eqref{eqn:lemma_dual_optsol_def_fg}.
\end{lemma}

\begin{proof}
    We show that equations \eqref{eqn:lemma_dual_optsol_def_ft} and \eqref{eqn:lemma_dual_optsol_def_f1} hold; the proof for showing that equations \eqref{eqn:lemma_dual_optsol_def_gt} and \eqref{eqn:lemma_dual_optsol_def_g1} hold is analogous and therefore omitted. 

    Let $h \in \mathcal{H}$ be optimal to problem \eqref{eqn:E_relaxed_biCOT_dual}. Let  $t \in \mathbb{T}_{\backslash 1}$ and consider the continuous map $F_t: \mathbb{R} \rightarrow \mathbb{R}$ given by $F_t(\alpha) := \int h + \alpha \hat{f}_t - \varepsilon
    e^{(h + \alpha \hat{f}_t -c)/\varepsilon} \mathrm{d}(\mu \otimes \nu)$, for the test function $\hat{f}_t \in \mathcal{F}_{\mu, t}$ given by $\hat{f}_t(x_{t-1:t}, y_{t-1}) := z_t(x_{t-1}, y_{t-1})U_t(x_{t-1:t})$ for $(x_{t-1:t}, y_{t-1}) \in \mathcal{X}_{t-1:t} \times \mathcal{Y}_{t-1}$, where $z_t \in C_b(\mathcal{X}_{t-1} \times \mathcal{Y}_{t-1})$ and $U_t(x_{t-1:t}) := u_t(x_t) - \int_{\mathcal{X}_t} u_t(\tilde{x}_t) \tilde{\mu}_t^{x_{t-1}}(\mathrm{d} \tilde{x}_t)$ for $x_{t-1:t} \in \mathcal{X}_{t-1:t}$ and $u_t \in C_b(\mathcal{X}_{t})$ --- note that $z_t$ and $u_t$ are arbitrary. Thanks to the optimality of the function $h$, the maximum of the concave function $F_t$ is attained at the origin; since the function $F_t$ is differentiable at the origin and the corresponding derivative is $F_t'(0) = \int \hat{f}_t - \hat{f}_t e^{(h - c)/\varepsilon}\mathrm{d} (\mu \otimes \nu)$ (see, for example, \cite[Theorem 2.27]{Folland1999}), the first order necessary optimality conditions for unconstrained, convex optimization problems (see, for example, \cite[p. 140]{BoydVandenberghe2004}) yields, after noting that $\int \hat{f}_t \mathrm{d}(\mu \otimes \nu) = 0$ (cf. \cref{eqn:characterization_F_mu_t}),
    \begin{align*}
            \int z_t U_t e^{(h- c)/\varepsilon}\mathrm{d}(\mu \otimes \nu) = 0.
    \end{align*}
    Since the function $z_t$ was arbitrary and the factor $e^{(f_1 + g_1)/\varepsilon} \prod_{j=2}^{t-1} e^{(f_j + g_j - c_j)/ \varepsilon} > 0$, the above implies that 
    \begin{align}  \label{lemma:necessity_pf1}
        \int_{\mathcal{X}_{t} }
        U_t K_t
        \mathrm{d} \tilde{\mu}_{t}^{\mathcal{X}_{t-1}} = 0,
    \end{align}
    with the function $K_t : \mathcal{X}_{t-1:t} \times \mathcal{Y}_{t-1} \rightarrow \mathbb{R}$ being given by 
    \begin{align*}
        K_t :=
        \begin{cases}
            \int_{\mathcal{Y}_T} e^{(f_T + g_T - c_T)/\varepsilon} \mathrm{d} \tilde{\nu}_T^{\mathcal{Y}_{T-1}}, & t = T, \\
            \int_{\mathcal{X}_{t+1:T} \times \mathcal{Y}_{t:T}}
            \prod_{j = t}^T e^{(f_j + g_j - c_j)/\varepsilon }
            \mathrm{d} (\tilde{\mu} \otimes \tilde{\nu})_{t+1:T, t:T}^{\mathcal{X}_t, \mathcal{Y}_{t-1}}
            , & t \in \{2, \dots, T-1\},
        \end{cases}
    \end{align*}
	with $(\tilde{\mu} \otimes \tilde{\nu})_{t+1:T, t:T}^{\mathcal{X}_t, \mathcal{Y}_{t-1}} := ( \tilde{\mu}_{t+1}^{\mathcal{X}_t} \otimes \dots \otimes \tilde{\mu}_{T}^{\mathcal{X}_{T-1}} ) \otimes ( \tilde{\nu}_{t}^{\mathcal{Y}_{t-1}} \otimes \dots \otimes \tilde{\nu}_{T}^{\mathcal{Y}_{T-1}} )$;
    note that it is strictly positive, due to boundedness of the functions $f_j$, $g_j$ and $c_j$ for $j \in \mathbb{T}_{\backslash 1}$. It follows from \eqref{lemma:necessity_pf1} that
    \begin{align*}  
        \int_{\mathcal{X}_{t} }
        u_t K_t
        \mathrm{d} \tilde{\mu}_{t}^{\mathcal{X}_{t-1}}
        =
        \bigg( \int_{\mathcal{X}_{t}} u_t  \mathrm{d} \tilde{\mu}_{t}^{\mathcal{X}_{t-1}}
        \bigg) 
        \bigg( \int_{\mathcal{X}_{t}} K_t  \mathrm{d} \tilde{\mu}_{t}^{\mathcal{X}_{t-1}}
        \bigg),
    \end{align*}
    and since the function $u_t$ was arbitrary, this yields that the function $K_t$ is in fact independent of the variable $x_t \in \mathcal{X}_t$. We will now make use of this in a recursive manner.

    To this end, let the help functions $a_1, \dots , a_T$ be recursively defined by \eqref{eqn:lemma_dual_optsol_optconds_aT}--\eqref{eqn:lemma_dual_optsol_optconds_a1} and note that \eqref{eqn:lemma_dual_optsol_pf2} holds whenever the functions $f_{t+1}, \dots, f_T$ satisfy \eqref{eqn:lemma_dual_optsol_def_ft} for $t \in \{1, \dots , T-1\}$. Starting with the case $t=T$, the definition of $a_T$ (cf.  \eqref{eqn:lemma_dual_optsol_optconds_aT}) yields that $K_T =  e^{(f_T - a_T)/ \varepsilon}$, or, equivalently, $f_T = \varepsilon \log K_T + a_T$. Since $f_T \in \mathcal{F}_{\mu, T}$ we may write (cf. \cref{eqn:characterization_F_mu_t})
    \begin{align} \label{lemma:necessity_pf2}
        f_T
        &=
        f_T - \int_{\mathcal{X}_T} f_T \mathrm{d} \tilde{\mu}_T^{\mathcal{X}_{T-1}}
        = a_T - \int_{\mathcal{X}_T} a_T \mathrm{d} \tilde{\mu}_T^{\mathcal{X}_{T-1}},
    \end{align}
    where the last equality follows since the function $K_T$ is independent of the variable $x_T \in \mathcal{X}_T$. This shows that the function $f_T$ satisfies \cref{eqn:lemma_dual_optsol_def_ft}. Then let $t \in \{2, \dots , T-1 \}$ and suppose that the functions $f_{t+1}, \dots , f_T$ satisfy \cref{eqn:lemma_dual_optsol_def_ft}; then \eqref{eqn:lemma_dual_optsol_pf2} holds, and the function $K_t$ may be rewritten as
    \begin{align*}
         K_t 
         \int_{\mathcal{Y}_t} e^{(f_t + g_t - c_t - \int_{\mathcal{X}_{t+1}} a_{t+1} \mathrm{d} \tilde{\mu}_{t+1}^{\mathcal{X}_t} ) / \varepsilon } \mathrm{d} \tilde{\nu}_t^{\mathcal{Y}_{t-1}}
         =
          e^{(f_t - a_t)/ \varepsilon},
    \end{align*}
   where the second equality follows from the definition of the function $a_t$ (cf. \eqref{eqn:lemma_dual_optsol_optconds_at}). A computation analogous to  \eqref{lemma:necessity_pf2} yields that the function $f_t$ satisfies  \cref{eqn:lemma_dual_optsol_def_ft}. As for the case when $t=1$, supposing that $f_2, \dots , f_T$ satisfy \eqref{eqn:lemma_dual_optsol_def_ft}, \eqref{eqn:lemma_dual_optsol_pf2} holds for $t = 1$, since $h \in \mathcal{H}$ it then follows from \eqref{eqn:strong_duality_pf1} that the objective functional can be rewritten 
    \begin{align*}
        \int h - \varepsilon e^{(h - c)/\varepsilon} \mathrm{d}(\mu \otimes \nu)
        =
        \int_{\mathcal{X}_1 \times \mathcal{Y}_1}
        f_1 + g_1 - \varepsilon e^{(f_1 + g_1 - \int_{\mathcal{X}_2} a_2 \tilde{\mu}_2^{\mathcal{X}_1})/ \varepsilon }
        \mathrm{d} (\mu \otimes \nu)_{1,1},
    \end{align*}
    where the right-hand side is the dual functional of an entropy regularized OT problem on $\mathcal{X}_1 \times \mathcal{Y}_1$ with given marginals $\mu_1 \in \mathcal{P}(\mathcal{X}_1)$ and $\nu_1 \in \mathcal{P}(\mathcal{Y}_1)$, and the cost function given by $\mathcal{X}_1 \times \mathcal{Y}_1 \ni (x_1, y_1) \mapsto \int_{\mathcal{X}_2}a_2(x_{1:2}, y_1) \tilde{\mu}_2^{x_1}(\mathrm{d} x_2)$. \Cref{eqn:lemma_dual_optsol_def_f1} thus follows from, for example, \cite[Theorem 2.1, Corollary 2.5 and Theorem 3.2]{Nutz2022}. This completes the proof.
\end{proof}

\begin{remark}[Alternative low-dimensional bicausal Schrödinger equations] \label{rem:alternative_lowdim_SEs}
 It follows from the symmetric arguments used in the proof of \cref{lemma:sufficiency} that the auxiliary functions $a_2, \dots, a_T$ and $b_2, \dots, b_T$ given in \eqref{eqn:lemma_dual_optsol_optconds} satisfy 
    \begin{align} \label{eqn:remark_alternative_lowdim_SEs1}
        \int_{\mathcal{X}_t} a_t \mathrm{d} \tilde{\mu}_t^{\mathcal{X}_{t-1}} 
        =
        \int_{\mathcal{Y}_t} b_t \mathrm{d} \tilde{\nu}_t^{\mathcal{Y}_{t-1}},  \quad t \in \mathbb{T}_{\backslash 1 },
    \end{align}
    when \eqref{eqn:lemma_dual_optsol_def_fg} hold. Indeed, by comparing the expression for the regular conditional probabilities  \eqref{eqn:lemma_dual_optsol_pf5} with its symmetric counterpart,
    \begin{align*}
        \mathrm{d} \pi_{T,T}^{\mathcal{X}_{1:T-1}, \mathcal{Y}_{1:T-1}}
        &=
        e^{(b_T + f_T - c_T)/\varepsilon}
        \mathrm{d} (\mu \otimes \nu)_{T,T}^{\mathcal{X}_{T-1}, \mathcal{Y}_{T-1}}, 
        &&
        \pi_{1:T-1, 1:T-1} \text{-a.e.}, \\
         \mathrm{d} \pi_{t,t}^{\mathcal{X}_{1:t-1}, \mathcal{Y}_{1:t-1}}
        &=
        e^{(b_t + f_t - c_t - \int_{\mathcal{Y}_{t+1}} b_{t+1} \mathrm{d} \tilde{\nu}_{t+1}^{\mathcal{Y}_t} )/\varepsilon}
        \mathrm{d} (\mu \otimes \nu)_{t,t}^{\mathcal{X}_{t-1}, \mathcal{Y}_{t-1}},
         &&
        \pi_{1:t-1, 1:t-1} \text{-a.e.}, \quad t \in \{2, \dots , T-1\},
    \end{align*}
    we get $a_T + g_T = b_T + f_T$ $\pi_{T-1:T, T-1:T}$-a.e., which may be rewritten as \cref{eqn:remark_alternative_lowdim_SEs1} for $t = T$, using \eqref{eqn:lemma_dual_optsol_def_ft} and \eqref{eqn:lemma_dual_optsol_def_gt}. Similarly, comparing for $t=T-1$ the regular conditional probability of \eqref{eqn:lemma_dual_optsol_pf5} with the one given above yields $a_{T-1} + g_{T-1} - \int_{\mathcal{X}_T} a_T \mathrm{d} \tilde{\mu}_T^{\mathcal{X}_{T-1}} = b_{T-1} + f_{T-1} - \int_{\mathcal{Y}_T} b_T \mathrm{d} \tilde{\nu}_T^{\mathcal{Y}_{T-1}}$ $\pi_{T-2:T-1, T-2:T-1}$-a.e., which may be rewritten as \cref{eqn:remark_alternative_lowdim_SEs1} for $t = T-1$, using again \eqref{eqn:lemma_dual_optsol_def_ft} and \eqref{eqn:lemma_dual_optsol_def_gt} and also \cref{eqn:remark_alternative_lowdim_SEs1} for $t = T$. Continuing backwards in this way thus proves the claim. Combining \eqref{eqn:remark_alternative_lowdim_SEs1} with \eqref{eqn:characterization_F_mu_t} yields that the low-dimensional bicausal Schrödinger equations \eqref{eqn:lemma_dual_optsol_def_fg} may be reformulated to
    \begin{equation} \label{eqn:symmetric_SEs}
    \begin{aligned}
        e^{-\tilde{a}_T/\varepsilon}
        &=
        \int_{\mathcal{Y}_T} 
        e^{(b_T - c_T)/ \varepsilon} 
        \mathrm{d} \tilde{\nu}_T^{\mathcal{Y}_{T-1}}, && \\
       e^{-\tilde{a}_t/\varepsilon} 
       &=
       \int_{\mathcal{Y}_t} 
       e^{(b_t - c_t
        -\int_{\mathcal{X}_{t+1}}  \tilde{a}_{t+1} \mathrm{d} \tilde{\mu}_{t+1}^{\mathcal{X}_t} 
        - \int_{\mathcal{Y}_{t+1}} b_{t+1} \mathrm{d} \tilde{\nu}_{t+1}^{\mathcal{Y}_t} )
        / \varepsilon} \mathrm{d} \tilde{\nu}_t^{\mathcal{Y}_{t-1}},  && t \in \{2, \dots , T-1\}, \\
        e^{-\tilde{a}_1/\varepsilon}
        &=
        \int_{\mathcal{Y}_1}
        e^{(b_1 - \int_{\mathcal{X}_2} \tilde{a}_2 \mathrm{d} \tilde{\mu}_2^{\mathcal{X}_1}
        - \int_{\mathcal{Y}_2} b_2 \mathrm{d} \tilde{\nu}_2^{\mathcal{Y}_1})/ \varepsilon} 
        \mathrm{d}  \nu_1, && \\
        e^{-b_T/\varepsilon}
        &=
        \int_{\mathcal{X}_T} e^{(\tilde{a}_T - c_T) / \varepsilon} \mathrm{d} \tilde{\mu}_T^{\mathcal{X}_{T-1}}, && \\
        e^{-b_t/\varepsilon} 
       &=
       \int_{\mathcal{X}_t} 
       e^{(\tilde{a}_t - c_t -\int_{\mathcal{X}_{t+1}}  \tilde{a}_{t+1} \mathrm{d} \tilde{\mu}_{t+1}^{\mathcal{X}_t}
        - \int_{\mathcal{Y}_{t+1}} b_{t+1}
        \mathrm{d} \tilde{\nu}_{t+1}^{\mathcal{Y}_t})/ \varepsilon} 
        \mathrm{d} \tilde{\mu}_t^{\mathcal{X}_{t-1}}, && t \in \{2, \dots , T-1\}, \\
        e^{-b_1/\varepsilon}
        &=
        \int_{\mathcal{X}_1}
        e^{(\tilde{a}_1 - \int_{\mathcal{X}_2} \tilde{a}_2 \mathrm{d} \tilde{\mu}_2^{\mathcal{X}_1}
        - \int_{\mathcal{Y}_2} b_2 \mathrm{d} \tilde{\nu}_2^{\mathcal{Y}_1})/ \varepsilon} 
        \mathrm{d} \mu_1, &&
    \end{aligned}
	\end{equation}
    where $\tilde{a}_t = f_t$ for $t \in \mathbb{T}$; indeed, combining \eqref{eqn:lemma_dual_optsol_def_ft} for $t =T$ with \eqref{eqn:lemma_dual_optsol_optconds_aT} yields 
    \begin{align*}
        e^{-f_T/\varepsilon} 
        = e^{\int_{\mathcal{X}_T} a_T \mathrm{d} \tilde{\mu}_T^{\mathcal{X}_{T-1}}/ \varepsilon } 
        \int_{\mathcal{Y}_T} e^{(g_T - c_T)/ \varepsilon } \mathrm{d} \tilde{\nu}_T^{\mathcal{Y}_{T-1}}
        =
        \int_{\mathcal{Y}_T} 
        e^{(b_T - c_T)/ \varepsilon} 
        \mathrm{d} \tilde{\nu}_T^{\mathcal{Y}_{T-1}}, 
    \end{align*}
    where the second equality follows by using \eqref{eqn:remark_alternative_lowdim_SEs1} and \eqref{eqn:lemma_dual_optsol_def_gt} for $t = T$. For $t \in \{2, \dots , T-1\}$, the corresponding calculation goes
    \begin{align*}
        e^{-f_t/\varepsilon }
        &=
        e^{\int_{\mathcal{X}_t} a_t \mathrm{d} \tilde{\mu}_t^{\mathcal{X}_{t-1}}/ \varepsilon}
        \int_{\mathcal{Y}_t}
        e^{(g_t - c_t - \int_{\mathcal{X}_{t+1}} a_{t+1} \mathrm{d} \tilde{\mu}_{t+1}^{\mathcal{X}_t})/\varepsilon} \mathrm{d} \tilde{\nu}_t^{\mathcal{Y}_{t-1}}
        =
         \int_{\mathcal{Y}_t}
        e^{(b_t - c_t - \int_{\mathcal{X}_{t+1}} a_{t+1} \mathrm{d} \tilde{\mu}_{t+1}^{\mathcal{X}_t})/\varepsilon} \mathrm{d} \tilde{\nu}_t^{\mathcal{Y}_{t-1}} \\
        &=
         \int_{\mathcal{Y}_t}
        e^{(b_t - c_t - \int_{\mathcal{Y}_{t+1}} b_{t+1} \mathrm{d} \tilde{\nu}_{t+1}^{\mathcal{Y}_t})/\varepsilon} \mathrm{d} \tilde{\nu}_t^{\mathcal{Y}_{t-1}}
        =
         \int_{\mathcal{Y}_t}
        e^{(b_t - c_t  
        -\int_{\mathcal{X}_{t+1}} f_{t+1} \mathrm{d} \tilde{\mu}_{t+1}^{\mathcal{X}_t}
        -\int_{\mathcal{Y}_{t+1}} b_{t+1} \mathrm{d} \tilde{\nu}_{t+1}^{\mathcal{Y}_t})/\varepsilon} \mathrm{d} \tilde{\nu}_t^{\mathcal{Y}_{t-1}},
    \end{align*}
    where the first equality is due to \eqref{eqn:lemma_dual_optsol_def_ft} and \eqref{eqn:lemma_dual_optsol_optconds_at}, and the second and third equalities to using \eqref{eqn:lemma_dual_optsol_def_gt} once and \eqref{eqn:remark_alternative_lowdim_SEs1} twice. The last equality follows from \cref{eqn:characterization_F_mu_t}. The equation involving $e^{-\tilde{a}_1/ \varepsilon}$ follows by an analogous argument, and the equations with $e^{-b_t/ \varepsilon}$ for $t \in \{1, \dots , T\}$ on the left-hand sides follow directly from \eqref{eqn:lemma_dual_optsol_optconds} and the same lemma. 
    
    The system of equations \eqref{eqn:symmetric_SEs} equals the necessary and sufficient optimality conditions that one would obtain by naïvely applying a dynamic programming approach (similar to \cite[Proposition 5.2.]{BackhoffBeglbockYiqingZalashko2017}) to the entropy regularized BCOT problem when the given marginals are Markov and the cost function is separable. Indeed, it was established in \cref{thm:equiv_primal_problems} (cf. item (ii)) that $\pi$ may be replaced by $M(\pi)$ in the objective functional of problem \eqref{eqn:E_relaxed_biCOT}, which may 
    then be written (cf. \cref{eqn:RN_derivative_disintegration} in \cref{lemma:disintegration_and_projection_of_dom_measures}),
    \begin{align*}
        \int_{\mathcal{X}_1 \times \mathcal{Y}_1} \varepsilon \log \frac{\mathrm{d} \pi_{1,1}}{\mathrm{d} (\mu \otimes \nu)_{1,1}} \mathrm{d} \pi_{1,1}
        +
        \sum_{t=2}^T
        \int_{\mathcal{X}_{t-1} \times \mathcal{Y}_{t-1}}
        \int_{\mathcal{X}_{t} \times \mathcal{Y}_{t}}
        c_t 
        + \varepsilon \log 
        \frac{\mathrm{d} \pi_{t,t}^{\mathcal{X}_{t-1}, \mathcal{Y}_{t-1}}}{\mathrm{d}(\mu \otimes \nu)_{t,t}^{\mathcal{X}_{t-1}, \mathcal{Y}_{t-1}}}
        \mathrm{d}\pi_{t,t}^{\mathcal{X}_{t-1}, \mathcal{Y}_{t-1}} \mathrm{d}\pi_{t-1, t-1}.
    \end{align*}
    This, together with the characterization \eqref{eqn:lemma_properties_relaxed_bicausal_cpls_general_marginals} of the set $\Pi_{\text{rbc}}(\mu, \nu)$, suggests a recursive problem formulation where the value of the problem is given by $V_0$ and where the values $V_t : \mathcal{X}_{t} \times \mathcal{Y}_{t} \rightarrow \mathbb{R}$ for $t \in \mathbb{T}$ at each instance are given by 
    \begin{align*}
        V_T &:= 0, \\
        V_{t} &:=
        \inf_{\substack{\pi_{t+1,t+1}^{\mathcal{X}_{t}, \mathcal{Y}_{t}} : \\ \eqref{eqn:lemma_properties_relaxed_bicausal_cpls_general_marginals_mut} \text{ and } \eqref{eqn:lemma_properties_relaxed_bicausal_cpls_general_marginals_nut} \text{hold}}}
        \int_{\mathcal{X}_{t+1} \times \mathcal{Y}_{t+1}} c_{t+1} + V_{t+1} \mathrm{d} \pi_{t+1,t+1}^{\mathcal{X}_{t}, \mathcal{Y}_t}
        + \varepsilon D_{\text{KL}}(\pi_{t+1,t+1}^{\mathcal{X}_{t}, \mathcal{Y}_{t}} |(\mu \otimes \nu )_{t+1,t+1}^{\mathcal{X}_{t}, \mathcal{Y}_{t}} ), \quad t \in \{1, \dots , T-1\}, \\
        V_0 &:=
        \inf_{\substack{\pi_{1,1}: \\ \eqref{eqn:lemma_properties_relaxed_bicausal_cpls_general_marginals_mu0} \text{ and } \eqref{eqn:lemma_properties_relaxed_bicausal_cpls_general_marginals_nu0} \text{hold}}}
        \int_{\mathcal{X}_{1} \times \mathcal{Y}_{1}} V_1 + \varepsilon D_{\text{KL}}(\pi_{1,1} |(\mu \otimes \nu )_{1,1} ),
    \end{align*}
    similarly to \cite[Equation (5.1)]{BackhoffBeglbockYiqingZalashko2017}. One thus obtains a recursion of entropy regularized, unconstrained, one-period OT problems. Application of classical duality results for entropy regularized OT (see, for example, \cite{Nutz2022}) gives that $V_t =  \int_{\mathcal{X}_{t+1}} \tilde{a}_{t+1} \mathrm{d} \tilde{\mu}_{t+1}^{\mathcal{X}_{t}}
        + \int_{\mathcal{Y}_{t+1}} b_{t+1} \mathrm{d} \tilde{\nu}_{t+1}^{\mathcal{Y}_{t}}$ for $t \in \{0, \dots , T-1\}$, where the functions $\tilde{a}_{t+1}$ and $b_{t+1}$ are the dual maximizers of the previous problem instance, and are governed by the corresponding classical Schrödinger equations,
    \begin{align*}
        &e^{-\tilde{a}_t/ \varepsilon }
        =
        \int_{\mathcal{Y}_t}
        e^{(b_t - c_t - V_t )/\varepsilon } \mathrm{d} \tilde{\nu}_t^{\mathcal{Y}_{t-1}}, 
        &&e^{-b_t/ \varepsilon }
        =
        \int_{\mathcal{X}_t}
        e^{(\tilde{a}_t - c_t - V_t )/\varepsilon } \mathrm{d} \tilde{\mu}_t^{\mathcal{X}_{t-1}}, \quad t \in \mathbb{T}_{\backslash 1}, \\
         &e^{-\tilde{a}_1/ \varepsilon }
        =
        \int_{\mathcal{Y}_1}
        e^{(b_1 - V_1 )/\varepsilon } \mathrm{d} \tilde{\nu}_1, 
        &&e^{-b_1/ \varepsilon }
        =
        \int_{\mathcal{X}_1}
        e^{(\tilde{a}_1 - V_1 )/\varepsilon } \mathrm{d} \tilde{\mu}_1.
    \end{align*}
    We note that together they form precisely the system of equations \eqref{eqn:symmetric_SEs}.
\end{remark}

\section{Summary and discussion} \label{sec:summary_and_discussion}

We have now completed the main part of this work, and below follows a theorem encapsulating our key results. We conclude by also mentioning some possible directions for future work.

\subsection{Main result}
The following theorem summarizes some of our previous results and is the main result of this article; its proof is now straightforward. 

\begin{theorem} \label{thm:main_thm}
	Let $\mu$ and $\nu$ be Markov probability measures on $\mathcal{X}$ and $\mathcal{Y}$, respectively, and let the cost function $c \in SC_b(\mathcal{X} \times \mathcal{Y})$. Then a dual to the entropy regularized BCOT problem \eqref{eqn:E_biCOT} is given by problem \eqref{eqn:E_relaxed_biCOT_dual}, and the values of the two problems are equal --- that is, strong duality holds.

    Moreover, the function $\sum_{t=1}^T f_t + g_t =: h \in \mathcal{H}$ is a maximizer of problem \eqref{eqn:E_relaxed_biCOT_dual} if and only if the representation $f_1, f_2, \dots , f_T, g_1, g_2, \dots, g_T $ is a solution to the low-dimensional bicausal Schrödinger equations \eqref{eqn:lemma_dual_optsol_def_fg}, and then the unique optimal solution to the entropy regularized BCOT problem \eqref{eqn:E_biCOT} is given by
	\begin{align*}
		\mathrm{d} \pi
		:=
		e^{(h - c)/\varepsilon }\mathrm{d} (\mu \otimes \nu). 
	\end{align*}
	It is a Markov probability measure on $\mathcal{X} \times \mathcal{Y}$.
\end{theorem}

\begin{proof}
    The result follows by combining Theorems \ref{thm:equiv_primal_problems} and \ref{thm:strong_duality} with Lemmas \ref{lemma:primalsol_by_dualsol}, \ref{lemma:sufficiency} and \ref{lemma:necessity}, and using that by \cref{lemma:rbc_cplings_of_markov_marginals} the optimal $\pi$ predicted by Lemmas \ref{lemma:primalsol_by_dualsol} and \ref{lemma:sufficiency} is in fact a bicausal coupling of $\mu$ and $\nu$.
\end{proof}
\Cref{thm:main_thm} shows how Markovian structures in the input (that is, in the cost function and in the given marignal laws) to the entropy regularized BCOT problem translate to its dual problem, to the optimality conditions of the dual, and back to the optimal solution of the primal problem. We have thus come full circle with our undertaking.

\subsection{Future work}
The focus of this work has been to establish the low-dimensional bicausal Schrödinger equations as necessary and sufficient dual optimality conditions for the entropic dual of the BCOT problem; implementing and numerically testing a version of Sinkhorn's algorithm, derived from these equations, still remains to be done. Obtaining theoretical convergence results for this algorithm also remains as future work. Moreover, we have showed (cf. \cref{lemma:sufficiency} and \cref{lemma:necessity}) that a function maximizes the dual of the entropy regularized RBCOT problem if and only if it solves the low-dimensional bicausal Schrödinger equations \eqref{eqn:lemma_dual_optsol_def_fg}; an important matter that remains unaddressed in this work is whether such a maximizer exists. It is a well-known fact that showing dual attainment for OT problems with additional constraints is in general challenging, and the complexity typically increases when the dual problem is formulated using complicated sets of functions. Existence of a maximizer to the dual of the BCOT problem was established in \cite[Theorem 4.8]{KrsekPammer2025}, while existence of a maximizer to the dual of the entropy regularized BCOT problem was given in \cite[Lemma 6.7]{EcksteinPammer2024}, using a Komlós-type of argument. It is our belief that their lines of argument could be adapted to work also for our set of separable dual functions, but the matter still remains to be thoroughly investigated.

 A limitation of the framework provided in this article is that it requires the given marginal laws to be Markov probability measures --- this is fundamental, and not an assumption that we can get rid of. An interesting question is therefore how the problem values and the set of optimal solutions of the (entropy regularized) BCOT problem are affected by replacing given (non-Markov) marginals by their corresponding Markovian projections, since such a substitution would allow for addressing a wider class of BCOT problems. We also mention the possibility of extending the current framework to marginal laws which are ``$d$-step Markov'', that is, which for $t \in \{d+1, \dots , T\}$ satisfies $\mu_t^{\mathcal{X}_{1:t-1}} = \mu_t^{\mathcal{X}_{t-d:t-1}}$ $\mu_{1:t-1}$-a.e., and to cost functions and dual functions which are ``$d$-separable'', that is, which are of the form $c(x,y) = \sum_{t=1+d}^T c_t(x_{t-d:t}, y_{t-d:t})$ for some family of functions $c_t$ on $\mathcal{X}_{t-d:t} \times \mathcal{Y}_{t-d:t}$. We believe that such an extension would be straightforward to pursue. One last matter that would be very interesting to investigate, is whether it is possible to extend the ideas of the current work to OT problems where causality is defined using general DAGs. Indeed, we recall from \cref{sec:intro} that such (unregularized) (B)COT problems were considered by \cite{ChereditoEckstein2025, OblojTuchilus2026}, and that the computation of entropy regularized multimarginal (non-causal) OT problems with graph-structured costs were considered by \cite{ElvanderHaaslerJakobssonKarlsson2020, FanHaaslerKarlssonChen2022, HaaslerRinghChenKarlsson2021} (cf. also \cref{rem:markovian_measures_and_graph_structures}); it is therefore natural to ask whether their perspectives could be combined with the one presented here.

\appendix

    \section{Auxiliary results} \label{app:auxiliary results}
    Below follow some auxiliary results that were omitted earlier. 

    \subsection{Technical lemmas}
    The following lemma shows in particular that the set of relaxed couplings $\Pi_{\text{r}}(\mu, \nu)$ is convex and weakly compact. It will also be used to show weak compactness of the set of relaxed bicausal couplings $\Pi_{\text{rbc}}(\mu, \nu)$ (cf. the proof of \cref{prop:properties_relaxed_bicausal_cpls_general_marginals}).

    \begin{lemma} \label{lemma:relaxed_cpls_is_cvx_compact}
        Let $\tilde{\mathcal{X}}_1, \dots , \tilde{\mathcal{X}}_T$ and $\tilde{\mathcal{Y}}_1, \dots , \tilde{\mathcal{Y}}_T$ be Polish spaces and equip the product spaces $\tilde{\mathcal{X}} := \tilde{\mathcal{X}}_1 \times \dots \times \tilde{\mathcal{X}}_T$, $\tilde{\mathcal{Y}} := \tilde{\mathcal{Y}}_1 \times \dots \times \tilde{\mathcal{Y}}_T$ and $\tilde{\mathcal{X}} \times \tilde{\mathcal{Y}}$ with the corresponding product topologies. Let $\tilde{\mu}$ and  $\tilde{\nu}$ be probability measures on $\tilde{\mathcal{X}}$ and $\tilde{\mathcal{Y}}$, respectively, and let the set $\Pi_{\text{r}}(\tilde{\mu}, \tilde{\nu})$ of relaxed couplings of $\tilde{\mu}$ and $\tilde{\nu}$ be defined as in \cref{sec:relaxed_constraints}. Then the set $\Pi_{\text{r}}(\tilde{\mu}, \tilde{\nu})$ is convex and weakly compact.
    \end{lemma}

\begin{proof}
    To show weak compactness, we show that the collection $\Pi_{\text{r}}(\tilde{\mu}, \tilde{\nu}) \subset \mathcal{P}(\tilde{\mathcal{X}} \times \tilde{\mathcal{Y}})$ is tight. To this end, note that any relaxed cupling $\pi \in \Pi_{\text{r}}(\tilde{\mu}, \tilde{\nu})$ satisfies in particular
    \begin{align*}
        \pi_{t,0} = \tilde{\mu}_t, \quad \pi_{0,t} = \tilde{\nu}_t, \quad t \in \mathbb{T},
    \end{align*}
    where for $t \in \mathbb{T}$ the probability measures $\tilde{\mu}_t \in \mathcal{P}(\tilde{\mathcal{X}}_t)$ and $\tilde{\nu}_t \in \mathcal{P}(\tilde{\mathcal{Y}}_t)$ are tight (cf. Ulam's lemma). Therefore, we have that for any $\eta > 0$ there exists for each $t \in \mathbb{T}$ compact subsets $K_{t} \subset \tilde{\mathcal{X}}_{t}$ and $L_{t} \subset \tilde{\mathcal{Y}}_{t}$ such that 
    \begin{align*}
        \tilde{\mu}_{t}(\tilde{\mathcal{X}}_t \backslash K_{t}) < \frac{\eta}{2T}, 
        \quad 
        \tilde{\nu}_{t}(\tilde{\mathcal{Y}}_t \backslash  L_{t}) < \frac{\eta}{2T}.
    \end{align*}
    Note that the product set $J := (\bigtimes_{t=1}^T K_{t}) \times (\bigtimes_{t=1}^T L_{t})$ is a compact subset of $\tilde{\mathcal{X}} \times \tilde{\mathcal{Y}}$ with respect to the product topology (cf. Tychonoff's compactness theorem), satisfying
    \begin{align*}
        \pi(( \tilde{\mathcal{X}} \times \tilde{\mathcal{Y}}) \backslash J) 
        \le
        \sum_{t=1}^T \tilde{\mu}_{t}( \tilde{\mathcal{X}}_t \backslash K_{t} ) +   \tilde{\nu}_{t}( \tilde{\mathcal{Y}}_t \backslash L_{t} ) < \eta, \quad \pi \in \Pi_{\text{r}}(\tilde{\mu}, \tilde{\nu});
    \end{align*}
    this shows that the collection $\Pi_{\text{r}}(\tilde{\mu}, \tilde{\nu}) \subset \mathcal{P}(\tilde{\mathcal{X}} \times \tilde{\mathcal{Y}})$ is tight, so by Prokhorov's theorem it is weakly compact.  Convexity is immediate from linearity of the marginal projections of measures on $\tilde{\mathcal{X}} \times \tilde{\mathcal{Y}}$ onto the sets $\tilde{\mathcal{X}}_{t-1:t}$ and $\tilde{\mathcal{Y}}_{t-1:t}$, respectively, for $t\in \mathbb{T}_{\backslash 1}$.
\end{proof}

 The next lemma can be considered folklore, but since we had some troubles finding a good reference\footnote{We also refer the reader to, for example, \cite[Example 10.4.21]{Bogachev2007}.} we include it for the sake of completeness.

\begin{lemma} \label{lemma:disintegration_and_projection_of_dom_measures}
    Let $P,Q \in \mathcal{P}(\mathcal{X} \times \mathcal{Y})$ be such that $Q \ll P$. Then the following hold:
        \begin{itemize}
            \item[(i)] $Q_{A,A} \ll P_{A,A}$ for index sets $A \subseteq \mathbb{T}$; 
            \item[(ii)] $Q_{t,t}^{\mathcal{X}_{t-1}, \mathcal{Y}_{t-1}} \ll P_{t,t}^{\mathcal{X}_{t-1}, \mathcal{Y}_{t-1}}$ $Q_{t-1, t-1}$-a.e. for $t \in \mathbb{T}_{\backslash 1}$, and there exists a non-negative and Borel-measurable function $\chi$ on  $\mathcal{X}_{t-1:t} \times \mathcal{Y}_{t-1:t}$, which is a representative of the corresponding Radon-Nikodym derivative $Q_{t-1, t-1}$-a.e., and which satisfies 
            \begin{align*}
                \int_{\mathcal{X}_{t} \times \mathcal{Y}_{t}}
                \chi \mathrm{d} P_{t,t}^{\mathcal{X}_{t-1}, \mathcal{Y}_{t-1}} = 1, \quad P_{t-1, t-1}\text{-a.e.}
            \end{align*}
        \end{itemize}
        Moreover, if $P$ and $Q$ are Markov, then 
        \begin{align} \label{eqn:RN_derivative_disintegration}
            \frac{\mathrm{d} Q_{1:t, 1:t}}{\mathrm{d} P_{1:t, 1:t}}
            =
            \frac{\mathrm{d} Q_{1:t-1, 1:t-1}}{\mathrm{d} P_{1:t-1, 1:t-1}}
            \frac{\mathrm{d} Q_{t, t}^{\mathcal{X}_{t-1}, \mathcal{Y}_{t-1}}}{\mathrm{d} P_{t,t}^{\mathcal{X}_{t-1}, \mathcal{Y}_{t-1}}}
            =
            \frac{\mathrm{d} Q_{1,1}}{\mathrm{d} P_{1,1}}
            \prod_{j=2}^t 
            \frac{\mathrm{d} Q_{j,j}^{\mathcal{X}_{j-1}, \mathcal{Y}_{j-1}}}{\mathrm{d} P_{j,j}^{\mathcal{X}_{j-1}, \mathcal{Y}_{j-1}}}
            , \quad P_{1:t, 1:t} \text{-a.e.}, \quad t \in \mathbb{T}_{\backslash 1}.
        \end{align}

    Conversely, let $P,Q \in \mathcal{P}(\mathcal{X} \times \mathcal{Y})$ be such that
    \begin{equation} \label{eqn:lemma_disintegration_and_projection_of_dom_measures1}
    \begin{aligned}
        &Q_{1,1} \ll P_{1,1}, &&\\
        &Q_{t,t}^{\mathcal{X}_{1:t-1}, \mathcal{Y}_{1:t-1}} \ll P_{t,t}^{\mathcal{X}_{1:t-1}, \mathcal{Y}_{1:t-1}}, \quad Q_{1:t-1, 1:t-1} \text{-a.e.}, && t \in \mathbb{T}_{\backslash 1}.
    \end{aligned}
    \end{equation}
    Then $Q \ll P$.
\end{lemma}

\begin{proof}
    We start by showing the first part of the result. To this end, let $P,Q \in \mathcal{P}(\mathcal{X} \times \mathcal{Y})$ be such that $Q \ll P$, let $D \in \mathcal{B}(\mathcal{X} \times \mathcal{Y})$, and note that it follows that $Q(D) = 0$ whenever $P(D) = 0$. Item (i) thus follows by considering $D := D_{A} \times (\times_{t \in \mathbb{T} \backslash A} \mathcal{X}_t \times \mathcal{Y}_t)$ for every $D_{A} \in \mathcal{B}(\mathcal{X}_A \times \mathcal{Y}_A)$.
  
    To show item (ii), let $t \in \mathbb{T}_{\backslash 1}$ and apply item (i) for $A = \{t-1\}$ and $A = \{t-1,t\}$ to get  $Q_{t-1, t-1} \ll P_{t-1, t-1}$ and $Q_{t-1:t, t-1:t} \ll P_{t-1:t, t-1:t}$, respectively. Then, by the Radon-Nikodym theorem there exists Borel-measurable functions $\mathrm{d} Q_{t-1,t-1}/ \mathrm{d} P_{t-1,t-1}: \mathcal{X}_{t-1} \times \mathcal{Y}_{t-1} \rightarrow [0, + \infty)$ and $\mathrm{d} Q_{t-1:t,t-1:t}/ \mathrm{d} P_{t-1:t,t-1:t}: \mathcal{X}_{t-1:t} \times \mathcal{Y}_{t-1:t} \rightarrow [0, + \infty)$ such that 
    \begin{align*} Q_{t-1, t-1} 
         = 
         \frac{\mathrm{d} Q_{t-1, t-1}}{\mathrm{d} P_{t-1, t-1}}
         P_{t-1, t-1}, \quad 
        Q_{t-1:t, t-1:t}
        = 
        \frac{\mathrm{d} Q_{t-1:t, t-1:t}}{\mathrm{d} P_{t-1:t, t-1:t}}
        P_{t-1:t, t-1:t};
    \end{align*}
    combining this with the disintegrations
    \begin{align*}
        Q_{t-1:t, t-1:t} 
        = Q_{t-1, t-1}
        \otimes  
        Q_{t,t}^{\mathcal{X}_{t-1}, \mathcal{Y}_{t-1}}, \quad 
        P_{t-1:t, t-1:t}
        = P_{t-1, t-1} \otimes P_{t,t}^{\mathcal{X}_{t-1}, \mathcal{Y}_{t-1}}, 
    \end{align*}
	 yields 
    \begin{align*}
         \frac{\mathrm{d} Q_{t-1:t, t-1:t}}{\mathrm{d} P_{t-1:t, t-1:t}}   
            \bigg( P_{t-1, t-1}
            \otimes P_{t,t}^{\mathcal{X}_{t-1}, \mathcal{Y}_{t-1}}  \bigg) 
        =
          \bigg(\frac{\mathrm{d} Q_{t-1, t-1}}{\mathrm{d} P_{t-1, t-1}}   
         P_{t-1, t-1} \bigg)  \otimes Q_{t,t}^{\mathcal{X}_{t-1}, \mathcal{Y}_{t-1}},
    \end{align*}
	and hence
	 \begin{align*}
		\frac{\mathrm{d} Q_{t-1:t, t-1:t}}{\mathrm{d} P_{t-1:t, t-1:t}}   
	 P_{t,t}^{\mathcal{X}_{t-1}, \mathcal{Y}_{t-1}} 
		=
		\frac{\mathrm{d} Q_{t-1, t-1}}{\mathrm{d} P_{t-1, t-1}}   
	 Q_{t,t}^{\mathcal{X}_{t-1}, \mathcal{Y}_{t-1}}, \quad P_{t-1,t-1} \text{-a.e.}
	\end{align*}
	It follows that
	\begin{align*}
		Q_{t,t}^{\mathcal{X}_{t-1}, \mathcal{Y}_{t-1}} 
		= 
		\bigg( \frac{\mathrm{d} Q_{t-1, t-1}}{\mathrm{d} P_{t-1, t-1}} \bigg)^{-1} 
		\frac{\mathrm{d} Q_{t-1:t, t-1:t}}{\mathrm{d} P_{t-1:t, t-1:t}} 
		P_{t,t}^{\mathcal{X}_{t-1}, \mathcal{Y}_{t-1}} \quad Q_{t-1, t-1} \text{-a.e.},
	\end{align*}
	and hence the function $\chi : \mathcal{X}_{t-1:t} \times \mathcal{Y}_{t-1:t} \rightarrow [0, + \infty )$ defined as 
	\begin{align*}
		\chi := 
        \begin{cases}
			\big( 
			\frac{\mathrm{d} Q_{t-1, t-1}}{\mathrm{d} P_{t-1, t-1}}
			\big)^{-1} 
			\frac{\mathrm{d} Q_{t-1:t, t-1:t}}{\mathrm{d} P_{t-1:t, t-1:t}}, & \frac{\mathrm{d} Q_{t-1, t-1}}{\mathrm{d} P_{t-1, t-1}} > 0, \\
            1, & \text{else},
        \end{cases}
	\end{align*}
	is for $Q_{t-1, t-1}$-almost every $(x_{t-1}, y_{t-1}) \in \mathcal{X}_{t-1} \times \mathcal{Y}_{t-1}$ a representative of the Radon-Nikodym derivative of the measure $Q_{t,t}^{x_{t-1}, y_{t-1}}$ with respect to $P_{t,t}^{x_{t-1}, y_{t-1}}$. It is clearly $\mathcal{B}(\mathcal{X}_{t-1:t} \times \mathcal{Y}_{t-1:t})$-measurable and non-negative, and satisfies the given equality. This proves item (ii).

    Suppose that $P$ and $Q$ are Markov probability measures; then they satisfy
    \begin{align} \label{eqn:lemma_disintegration_RNderivative_pf0}
         Q_{1:t, 1:t} = Q_{1:t-1, 1:t-1} \otimes Q_{t,t}^{\mathcal{X}_{t-1}, \mathcal{Y}_{t-1}} , \quad t \in \mathbb{T}_{\backslash 1},
    \end{align}
    and similarly for $P$. By items (i) and (ii) and the Radon-Nikodym theorem, there exists Radon-Nikodym derivatives $\mathrm{d} Q_{1:t,1:t} / \mathrm{d} P_{1:t,1:t}$ of $Q_{1:t, 1:t}$ with respect to $P_{1:t, 1:t}$, $t \in \mathbb{T}$, and $\mathrm{d}Q_{t,t}^{\mathcal{X}_{t-1}, \mathcal{Y}_{t-1}} / \mathrm{d} P_{t,t}^{\mathcal{X}_{t-1}, \mathcal{Y}_{t-1}}$ of $Q_{t,t}^{\mathcal{X}_{t-1}, \mathcal{Y}_{t-1}}$ with respect to $P_{t,t}^{\mathcal{X}_{t-1}, \mathcal{Y}_{t-1}}$, $t \in \mathbb{T}_{\backslash 1}$. Combining this with \eqref{eqn:lemma_disintegration_RNderivative_pf0} (and the analogue to \eqref{eqn:lemma_disintegration_RNderivative_pf0} for $P$) yields
    \begin{align*}
        Q_{1:t,1:t} &= \bigg(  \frac{\mathrm{d} Q_{1:t-1, 1:t-1}}{ \mathrm{d} P_{1:t-1, 1:t-1}} P_{1:t-1, 1:t-1} \bigg) \otimes \bigg( \frac{\mathrm{d} Q_{t,t}^{\mathcal{X}_{t-1}, \mathcal{Y}_{t-1}}}{ \mathrm{d} P_{t,t}^{\mathcal{X}_{t-1}, \mathcal{Y}_{t-1}}}  P_{t,t}^{\mathcal{X}_{t-1}, \mathcal{Y}_{t-1}}  \bigg) , && P_{1:t, 1:t} \text{-a.e.}, \\
        &=
         \bigg(  \frac{\mathrm{d} Q_{1:t-1, 1:t-1}}{ \mathrm{d} P_{1:t-1, 1:t-1}} \frac{\mathrm{d} Q_{t,t}^{\mathcal{X}_{t-1}, \mathcal{Y}_{t-1}}}{ \mathrm{d} P_{t,t}^{\mathcal{X}_{t-1}, \mathcal{Y}_{t-1}}} \bigg) P_{1:t, 1:t}, && P_{1:t, 1:t} \text{-a.e.},
    \end{align*}
    and the first equality in \eqref{eqn:RN_derivative_disintegration} thus follows, by uniqueness of the Radon-Nikodym derivative $\mathrm{d} Q_{1:t,1:t} / \mathrm{d} P_{1:t,1:t}$ up to $P_{1:t, 1:t}$-null sets. The second equality follows by using the first equality inductively.

    To show the last assertion, let $P, Q \in \mathcal{P}(\mathcal{X} \times \mathcal{Y})$ be such that \cref{eqn:lemma_disintegration_and_projection_of_dom_measures1} holds. Let $t \in \mathbb{T}_{\backslash 1}$, suppose that $Q_{1:t-1, 1:t-1} \ll P_{1:t-1, 1:t-1}$, and let $A \in \mathcal{B}(\mathcal{X}_{1:t} \times \mathcal{Y}_{1:t})$ such that $P_{1:t, 1:t}(A) = 0$. Then 
    \begin{align*}
        P_{t,t}^{\mathcal{X}_{1:t-1}, \mathcal{Y}_{1:t-1}}
        \big( \{ (\tilde{x}, \tilde{y}) \in \mathcal{X}_t \times \mathcal{Y}_t : (x_{1:t-1}, \tilde{x}, y_{1:t-1}, \tilde{y}) \in A \} \big) 
        =
        0, 
    \end{align*}
    for $P_{1:t-1, 1:t-1}$-almost every $(x_{1:t-1}, y_{1:t-1}) \in \mathcal{X}_{1:t-1} \times \mathcal{Y}_{1:t-1}$, and hence
    \begin{align*}
        Q_{t,t}^{\mathcal{X}_{1:t-1}, \mathcal{Y}_{1:t-1}}
        \big( \{ (\tilde{x}, \tilde{y}) \in \mathcal{X}_t \times \mathcal{Y}_t : (x_{1:t-1}, \tilde{x}, y_{1:t-1}, \tilde{y}) \in A \} \big) 
        =
        0, 
    \end{align*}
    for $Q_{1:t-1, 1:t-1}$-almost every $(x_{1:t-1}, y_{1:t-1}) \in \mathcal{X}_{1:t-1} \times \mathcal{Y}_{1:t-1}$; this implies that $Q_{1:t, 1:t}(A) = 0$. The claim thus follows by induction.
\end{proof}

\subsection{Separable Kantorovich duality}
The following result is a version of the classical Kantorivich OT duality (see, for example, \cite[Theorem 1.3]{Villani2003}), where the infimum on the primal side is taken over the set of relaxed couplings, and where the supremum on the dual side is taken over a set of separable functions. It is used in the proof of \cref{thm:strong_duality}.
\begin{proposition} [Separable Kantorovich duality] \label{prop:Markovian_Kantorovich_duality}
    Let $\mu$ and $\nu$ be probability measures on $\mathcal{X}$ and $\mathcal{Y}$, respectively, and let the cost function $c \in SC_b(\mathcal{X} \times \mathcal{Y})$. Then the problem 
    \begin{align*} \label{eqn:relaxed_OT} \tag{P}
        \inf_{\pi \in \Pi_{\text{r}}(\mu, \nu)}
        \int c \mathrm{d} \pi
    \end{align*}
    has a dual problem given by 
    \begin{align*} \label{eqn:OT_separable_dual} \tag{D}
        \sup_{\substack{\varphi \in SL_b^1(\mathcal{X}), \\
        \psi \in SL_b^1(\mathcal{Y}) : \\
        \varphi + \psi \le c }}
        \int_{\mathcal{X}} \varphi \mathrm{d} \mu 
        +
        \int_{\mathcal{Y}} \psi \mathrm{d} \nu,
    \end{align*}
    and strong duality between the two holds --- that is, the problem values are equal. Moreover, the value of problem \eqref{eqn:OT_separable_dual} remains the same if instead the supremum is taken over the set $\{ (\varphi, \psi) \in SC_b(\mathcal{X}) \oplus SC_b(\mathcal{Y}): \varphi(x) + \psi(y) \le c(x,y) \}$.
\end{proposition}
The notation used for giving the feasible set of problem \eqref{eqn:OT_separable_dual} should be interpreted as a pointwise inequality on $\mathcal{X} \times \mathcal{Y}$. To prove \cref{prop:Markovian_Kantorovich_duality} we will apply the Fenchel-Rockafellar duality theorem; it is stated below for the reader's convenience. 
    \begin{theorem}[Fenchel-Rockafellar duality, {\cite[Theorem 1.9]        {Villani2003}}] 
    \label{thm:fenchel-rockafellar_duality}
        Let $E$ be a normed vector space, $E^*$ its topological dual space, and $\Theta, \Xi : E \rightarrow \mathbb{R} \cup \{+ \infty \}$ two convex functions. Let $\Theta^*$ and $\Xi^*$ be the Legendre-Fenchel transforms\footnote{See, for example, \cite[p. 23]{Villani2003}.} of $\Theta$ and $\Xi$, respectively. Assume that there exists $z_0 \in E$ such that $\Theta(z_0), \Xi(z_0) < + \infty$ and such that $\Theta$ is continuous at $z_0$. Then 
        \begin{align*}
            \inf_{z \in E} \Theta(z) + \Xi(z) = \max_{z^* \in E^*} - \Theta^*(- z^*) - \Xi^*(z^*).
        \end{align*}
    \end{theorem}
    
    We will now identify the topological dual space of $SC_b(\mathcal{X} \times \mathcal{Y})$ and the corresponding dual pairing. To do so, we note that $SC_b(\mathcal{X} \times \mathcal{Y})$ is a subset of $C_b(\mathcal{X} \times \mathcal{Y})$, whose topological dual space is the set $\mathcal{M}(\mathcal{X} \times \mathcal{Y})$ of signed and regular Radon measures on $\mathcal{X} \times \mathcal{Y}$, with the dual pairing given by
       \begin{align} \label{eqn:thm_separable_Kantorovich_duality_pf1.5}
           \langle \pi, v \rangle
           =
           \int v \mathrm{d} \pi, \quad v \in C_b(\mathcal{X} \times \mathcal{Y}),
       \end{align}
       for each measure $\pi \in \mathcal{M}(\mathcal{X} \times \mathcal{Y})$  (cf. Riesz' representation theorem). It is here understood that $C_b(\mathcal{X} \times \mathcal{Y})$ is equipped with the supremum norm, that $SC_b(\mathcal{X} \times \mathcal{Y})$ inherits this norm, and that $\mathcal{M}(\mathcal{X} \times \mathcal{Y})$ has the total variation norm. Then, by \cite[Theorem 1.10.16]{Megginson1998}, there is an isometric isomorphism that identifies the topological dual space of $SC_b(\mathcal{X} \times \mathcal{Y})$ with the quotient space $\mathcal{M}(\mathcal{X} \times \mathcal{Y}) / SC_b(\mathcal{X} \times \mathcal{Y})^\perp$, where
       \begin{align*}
            SC_b(\mathcal{X} \times \mathcal{Y})^\perp
            :=& 
             \big \{
                \pi \in \mathcal{M}( \mathcal{X} \times \mathcal{Y} ) : \int u \mathrm{d} \pi = 0, 
                \quad \forall u \in SC_b(\mathcal{X} \times \mathcal{Y})
            \big \} \\
            =&
            \big \{
                \pi \in \mathcal{M}( \mathcal{X} \times \mathcal{Y} ) : \pi_{t-1:t, t-1:t} \equiv 0, 
                \quad t \in \mathbb{T}_{\backslash 1}
            \big \}; 
        \end{align*}
        we let the notation $\pi_{t-1:t, t-1:t}$ for $\pi \in \mathcal{M}(\mathcal{X} \times \mathcal{Y})$ be defined analogously as was given for probability measures in \cref{sec:notation and conventions}. Note that $SC_b(\mathcal{X} \times \mathcal{Y})^\perp$ is a closed subset of $\mathcal{M}(\mathcal{X} \times \mathcal{Y})$ (see, for example, \cite[Proposition 1.10.15 (a)]{Megginson1998}), and hence the resulting quotient space is a Banach space with respect to the quotient norm (see, for example, \cite[Definition 1.7.3, Theorems 1.7.4 and 1.7.7]{Megginson1998}); we remind the reader that the quotient space $\mathcal{M}(\mathcal{X} \times \mathcal{Y}) / SC_b(\mathcal{X} \times \mathcal{Y})^\perp$ is the set of all equivalence classes for the equivalence relation $\sim$ on $\mathcal{M}(\mathcal{X} \times \mathcal{Y})$ defined via
        \begin{align*}
            \gamma \sim \pi 
            \quad 
            \Leftrightarrow
            \quad 
            \gamma - \pi \in SC_b(\mathcal{X \times \mathcal{Y}})^\perp,
        \end{align*}
        equipped with the natural vector space operations (see, for example, \cite[p. 50]{Megginson1998}). It is immediate that an equivalent criterion for the two measures $\gamma$ and $\pi$ to be equivalent under $\sim$ is that their pairwise projections coincide, that is, $\gamma_{t-1:t, t-1:t} = \pi_{t-1:t, t-1:t}$ for $t \in  \mathbb{T}_{\backslash 1}$. Let the equivalence class of a measure $\pi \in \mathcal{M}(\mathcal{X} \times \mathcal{Y})$ modulo $\sim$ be denoted by $[ \pi ]$; recall that $\alpha [\pi] = [ \alpha \pi ]$ for any scalar $\alpha \in \mathbb{R}$ and measure $\pi \in \mathcal{M}(\mathcal{X} \times \mathcal{Y})$. The dual pairing of an element $[\pi ] \in \mathcal{M}(\mathcal{X} \times \mathcal{Y}) / SC_b(\mathcal{X} \times \mathcal{Y})^\perp$ and a function $u \in SC_b(\mathcal{X} \times \mathcal{Y})$ is by \cite[Theorem 1.10.16]{Megginson1998} given by 
        \begin{align*}
            \langle [\pi ], u \rangle 
            =
            \langle \pi , u \rangle,
        \end{align*}
        where the right-hand side is evaluated using \eqref{eqn:thm_separable_Kantorovich_duality_pf1.5}, and it follows that it is enough to consider a representative $\pi \in \mathcal{M}(\mathcal{X} \times \mathcal{Y})$ of the class $[\pi]$ in order to evaluate the pairing.

    We now give the proof of \cref{prop:Markovian_Kantorovich_duality}.

    \begin{proof}[Proof of \cref{prop:Markovian_Kantorovich_duality}.]
       The proof proceeds in three steps. 

       \begin{enumerate}
           \item First we show that when the cost function $c$ is non-negative, 
           \begin{align} \label{eqn:thm_separable_Kantorovich_duality_pf1}
               \min_{\pi \in \Pi_{\text{r}}(\mu, \nu)}
               \int c \mathrm{d} \pi
               =
               \sup_{\substack{\varphi \in SC_b(\mathcal{X}), \\ \psi \in SC_b(\mathcal{Y}) : \\ \varphi + \psi \le c }}
               \int_{\mathcal{X}} \varphi \mathrm{d} \mu + \int_{\mathcal{Y}} \psi \mathrm{d} \nu.
           \end{align}
       To this end, suppose that the cost function $c$ is non-negative and set $E = SC_b(\mathcal{X} \times \mathcal{Y})$; it follows from the above that $E^* = \mathcal{M}(\mathcal{X} \times \mathcal{Y}) / SC_b(\mathcal{X} \times \mathcal{Y})^\perp$. Define the functionals $\Theta, \Xi : SC_b(\mathcal{X} \times \mathcal{Y}) \rightarrow \mathbb{R} \cup + \{ \infty \}$ by
       \begin{align*}
            \Theta(u)
            :=
            \begin{cases}
                0, & \text{if } u(x,y) \ge - c(x,y) \text{ for } (x,y) \in \mathcal{X} \times \mathcal{Y}, \\
                + \infty, & \text{else},
            \end{cases}
       \end{align*}
       and
       \begin{align*}
           \Xi&(u) \\
           &:=
           \begin{cases}
               \int_{\mathcal{X}} \varphi \mathrm{d} \mu + \int_{\mathcal{Y}} \psi \mathrm{d} \nu, & \text{if } u(x,y) = \varphi(x) + \psi(y) \text{ for } (x,y) \in \mathcal{X} \times \mathcal{Y}, \text{ for }  (\varphi, \psi) \in SC_b(\mathcal{X}) \oplus SC_b(\mathcal{Y}), \\
               + \infty, & \text{else},
           \end{cases}
       \end{align*}
       for $u \in SC_b(\mathcal{X} \times \mathcal{Y})$, and note that they are convex. Moreover, note that the assumptions of \cref{thm:fenchel-rockafellar_duality} are satisfied with $z_0 \equiv 1$ --- indeed, for every $\varepsilon > 0$ we may take any $\delta \in (0, 1)$, and then $|\Theta(z_0) - \Theta(u)| = 0 < \varepsilon$ whenever $\norm{z_0 - u}_\infty < \delta$, since then $-c(x,y) \le 0 < 1- \delta < u(x,y)$ for $(x,y) \in \mathcal{X} \times \mathcal{Y}$ --- and hence the Fenchel-Rockafellar duality holds; it remains to evaluate the two sides of this duality. It follows from the definition of the functionals $\Theta$ and $\Xi$ that the left-hand side may be written
        \begin{align*}
            \inf_{u \in SC_b(\mathcal{X} \times \mathcal{Y})} \Theta(u) + \Xi(u)
            =
            -
             \sup_{\substack{\varphi \in SC_b(\mathcal{X}), \\ \psi \in SC_b(\mathcal{Y}): \\ \varphi + \psi \le c}} 
             \int_{\mathcal{X}} \varphi \mathrm{d} \mu 
             + \int_{\mathcal{Y}} \psi \mathrm{d} \nu.
        \end{align*}

       We proceed by computing the Legendre-Fenchel transforms of the functionals $\Theta$ and $\Xi$. Let  $[\pi] \in \mathcal{M}(\mathcal{X} \times \mathcal{Y}) / SC_b(\mathcal{X} \times \mathcal{Y})^\perp$,  then 
        \begin{align*}
            \Theta^*\big(- [\pi] \big )
            :=&
            \sup_{\substack{u \in SC_b(\mathcal{X} \times \mathcal{Y})}}
            \langle - [\pi], u \rangle - \Theta(u)
            =
            \sup_{\substack{u \in SC_b(\mathcal{X} \times \mathcal{Y}) : \\ u \le c}} \int u \mathrm{d} \pi,
        \end{align*}
        where we have used that $-[\pi] = [- \pi]$ to get the second equality. To evaluate the supremum, we make the following observations:
        \begin{itemize}
            \item If the equivalence class $[\pi]$ consists of measures such that for some $t \in \mathbb{T}_{\backslash 1}$ the law $\pi_{t-1:t, t-1:t}$ is \emph{not} a non-negative measure on $\mathcal{X}_{t-1:t} \times \mathcal{Y}_{t-1:t}$, then there exists a non-positive function $v \in C_b(\mathcal{X}_{t-1:t} \times \mathcal{Y}_{t-1:t})$ such that $\int_{\mathcal{X}_{t-1:t} \times \mathcal{Y}_{t-1:t}} v \mathrm{d} \pi_{t-1:t, t-1:t} > 0$; note that in particular, this function satisfies $v(x_{t-1:t}, y_{t-1:t}) \le 0 \le c(x,y)$ for $(x,y) \in \mathcal{X} \times \mathcal{Y}$. Setting $u := \lambda v$ and letting $\lambda \rightarrow + \infty$ shows that the supremum in this case is $+ \infty$.
            \item If, on the other hand, the equivalence class $[\pi]$ consists of measures such that for all $t \in \mathbb{T}_{\backslash 1}$ the laws $\pi_{t-1:t, t-1:t}$ are non-negative measures on $\mathcal{X}_{t-1:t} \times \mathcal{Y}_{t-1:t}$, then there exists a representative $\tilde{\pi} \in [\pi]$ which is a non-negative measure on $\mathcal{X} \times \mathcal{Y}$. Indeed, since for $t \in \mathbb{T}_{\backslash 1}$ the set $\mathcal{X}_{t-1:t} \times \mathcal{Y}_{t-1:t}$ is a compact subset of $\mathbb{R}^4$, the non-negative regular Radon measure $\pi_{t-1:t, t-1:t}$ is $\sigma$-finite. Hence we may define $\tilde{\pi}$ in total analogy to how the Markovian projection (cf. \cref{def:markovian_projection}) was defined, using the disintegration theorem for $\sigma$-finite measures (see, for example, \cite[Theorem 3.4]{Kallenberg2021}). Similar arguments as the ones used in the proof of \cref{lemma:markovian_projection_equal_laws} show that the pairwise laws satisfies 
            $\tilde{\pi}_{t-1:t, t-1:t} = \pi_{t-1:t, t-1:t}$ for $t \in \mathbb{T}_{\backslash 1}$, and hence $\tilde{\pi} \in [\pi]$. This proves the claim, and we may thus write 
            \begin{align*}
                \Theta^*\big(- [\pi] \big )
                =
                \sup_{\substack{u \in SC_b(\mathcal{X} \times \mathcal{Y}) : \\ u \le c}} \int u \mathrm{d} \tilde{\pi}.
            \end{align*}
            Non-negativity of $\tilde{\pi}$ yields that $\int c \mathrm{d} \tilde{\pi} \ge \int u \mathrm{d} \tilde{\pi}$ whenever $c(x,y) \ge u(x,y)$ for $(x,y) \in \mathcal{X} \times \mathcal{Y}$. This shows that the supremum in this case is attained in $u = c$.
        \end{itemize}
        We have thus shown 
        \begin{align*}
             \Theta^*\big(- [\pi] \big )
             =
             \begin{cases}
                 \int c \mathrm{d} \pi, & \text{if } \pi_{t-1:t, t-1:t} \ge 0 \text{ for } t \in \mathbb{T}_{\backslash 1}, \\
                 + \infty, & \text{else}.
             \end{cases}
        \end{align*}
        Similarly, we derive 
        \begin{align*}
            \Xi^*\big( [\pi] \big )
            &:= 
            \sup_{\substack{u \in SC_b(\mathcal{X} \times \mathcal{Y})}}
            \langle [\pi] , u \rangle - \Xi(u) 
            =
            \sup_{\substack{u \in SC_b(\mathcal{X} \times \mathcal{Y}): \\ 
            u = \varphi + \psi}} 
            \int
            u \mathrm{d} \pi
            - \int_{\mathcal{X}} \varphi \mathrm{d} \mu 
            - \int_{\mathcal{Y}} \psi \mathrm{d} \nu \\
            &=
            \sup_{\substack{\varphi \in SC_b(\mathcal{X}), \\ \psi \in SC_b(\mathcal{Y})}}
             \sum_{t=2}^T 
             \int_{\mathcal{X}_{t-1:t} \times \mathcal{Y}_{t-1:t}}
             \varphi_t + \psi_t 
             \mathrm{d} \pi_{t-1:t, t-1:t}
             -
             \int_{\mathcal{X}_{t-1:t}}
             \varphi_t \mathrm{d} \mu_{t-1:t}
             -
             \int_{\mathcal{Y}_{t-1:t}}
             \psi_t \mathrm{d} \nu_{t-1:t},
        \end{align*}
        where $\varphi_t \in L_b^1(\mathcal{X}_{t-1:t})$ and $\psi_t \in L_b^1(\mathcal{Y}_{t-1:t})$, $t \in \mathbb{T}_{\backslash 1}$, are functions such that $\varphi = \sum_{t=2}^T \varphi_t$ and  $\psi = \sum_{t=2}^T \psi_t$. We note that the supremum equals zero precisely when $\pi_{t-1:t, 0} = \mu_{t-1:t}$ and $\pi_{0, t-1:t} = \nu_{t-1:t}$ for $t \in \mathbb{T}_{\backslash 1}$; otherwise the value of the supremum is $+ \infty$. Therefore,
         \begin{align*}
             \Xi^*\big( [\pi] \big )
             =
             \begin{cases}
                 0, & \text{if } \pi_{t-1:t, 0} = \mu_{t-1:t} \text{ and }  \pi_{0, t-1:t} = \nu_{t-1:t} \text{ for } t \in \mathbb{T}_{\backslash 1}, \\
                 + \infty, & \text{else}.
             \end{cases}
        \end{align*}

        We have thus shown that the Legendre-Fenchel transforms of the functionals $\Theta$ and $\Xi$ can be viewed as indicators for the sets $\{ [\pi] \in E^* : \pi_{t-1:t, t-1:t} \ge 0, \; t \in \mathbb{T}_{\backslash 1}  \}$ and $\{ [\pi] \in E^* : \pi_{t-1:t,0} = \mu_{t-1:t} \text{ and } \pi_{0, t-1:t} = \nu_{t-1:t}, \; t \in \mathbb{T}_{\backslash 1} \}$, respectively. The intersection of these two sets is the set 
        \begin{align*}
            \big \{
                [\pi] \in E^* : \pi_{t-1:t, t-1:t} \in \Pi(\mu_{t-1:t}, \nu_{t-1:t}), \;  t \in   \mathbb{T}_{\backslash 1}
            \big \} ,
        \end{align*}
        where $\Pi(\mu_{t-1:t}, \nu_{t-1:t})$ is defined as the set of probability measures on $\mathcal{X}_{t-1:t} \times \mathcal{Y}_{t-1:t}$ whose marginals equal $\mu_{t-1:t}$ and $\nu_{t-1:t}$, respectively, since any non-negative, regular Radon measure on $\mathcal{X}_{t-1:t} \times \mathcal{Y}_{t-1:t}$ which satisfies $\pi_{t-1:t, 0} = \mu_{t-1:t}$ and $\pi_{0, t-1:t} = \nu_{t-1:t}$, $t \in \mathbb{T}_{\backslash 1 }$, is necessarily a probability measure. By relying on the above construction of the non-negative representative $\pi$, we see that any element $[\pi]$ of the above set admits a representative in $\Pi_{\text{r}}(\mu, \nu)$, and the right-hand side of the Fenchel-Rockafellar duality can thus be written
        \begin{align*}
            \max_{ [\pi] \in E^*}
            - \Theta^* \big( -[\pi] \big )
            -  \Xi^*\big( [\pi] \big )
            =
            \max_{\substack{ [\pi] \in E^* : \\ \pi_{t-1:t, t-1:t} \in \Pi(\mu_{t-1:t}, \nu_{t-1:t}), \\ t \in \mathbb{T}_{\backslash 1}}}
            - \int c \mathrm{d} \pi 
            = 
            - \min_{\pi \in \Pi_{\text{r}}(\mu, \nu)} \int c \mathrm{d} \pi.
        \end{align*}
        Combining the above display with the previously established expression for the left-hand side of the Fenchel-Rockafellar duality yields \eqref{eqn:thm_separable_Kantorovich_duality_pf1}.

        \item  We now generalize \eqref{eqn:thm_separable_Kantorovich_duality_pf1} to cost functions taking values in $\mathbb{R}$. Therefore, let $\tilde{c} \in SC_b(\mathcal{X} \times \mathcal{Y})$ and let $m = \min_{(x,y) \in \mathcal{X} \times \mathcal{Y}} \tilde{c}(x,y)$; suppose that $m < 0$, since else there is nothing to show. Define another function $c : \mathcal{X} \times \mathcal{Y} \rightarrow \mathbb{R}$ as $c := \tilde{c} - m$, it then satisfies $c(x,y) \ge 0$ for $(x,y) \in \mathcal{X} \times \mathcal{Y}$. Hence
        \begin{align*}
            &\min_{\pi \in \Pi_{\text{r}}(\mu, \nu) }
            \int \tilde{c} \mathrm{d} \pi = 
            m + 
             \min_{\pi \in \Pi_{\text{r}}(\mu, \nu) }
            \int c \mathrm{d} \pi 
            =
            m + 
            \sup_{\substack{\varphi \in SC_b(\mathcal{X}), \\ \psi \in SC_b(\mathcal{Y}): \\ \varphi + \psi \le c }} \int_{\mathcal{X}} \varphi \mathrm{d} \mu + \int_{\mathcal{Y}} \psi \mathrm{d} \nu 
            =
            \sup_{\substack{\tilde{\varphi} \in SC_b(\mathcal{X}), \\ \tilde{\psi} \in SC_b(\mathcal{Y}): \\ \tilde{\varphi} + \tilde{\psi} \le \tilde{c} }} 
            \int_{\mathcal{X}} \tilde{\varphi} \mathrm{d} \mu + \int_{\mathcal{Y}} \tilde{\psi}\mathrm{d} \nu,
        \end{align*}
        where the second equality is due to \eqref{eqn:thm_separable_Kantorovich_duality_pf1} for the non-negative cost function $c$.

      \item The last step is to replace the supremum taken over separable and continuous functions by a supremum taken over separable, bounded and measurable functions --- that is, to show $\eqref{eqn:relaxed_OT} = \eqref{eqn:OT_separable_dual}$. The inclusion $SC_b(\mathcal{X}) \oplus SC_b(\mathcal{Y}) \subset SL_b^1(\mathcal{X}) \oplus SL_b^1(\mathcal{Y})$ combined with \eqref{eqn:thm_separable_Kantorovich_duality_pf1} yields  $\eqref{eqn:relaxed_OT} \le \eqref{eqn:OT_separable_dual}$. To show the opposite inequality, let $(\varphi, \psi) \in \{ SL_b^1(\mathcal{X}) \oplus SL_b^1(\mathcal{Y}) : \varphi(x) + \psi(y) \le c(x,y) \}$ and note that
        \begin{align*}
            \int c \mathrm{d} \pi 
            \ge 
            \int \varphi(x) + \psi(y)  \pi(\mathrm{d} x, \mathrm{d} y) 
            = 
            \int_{\mathcal{X}} \varphi \mathrm{d} \mu 
            + \int_{\mathcal{Y}} \psi \mathrm{d} \nu, \quad \pi \in \Pi_{\text{r}}(\mu, \nu).
        \end{align*}
        In particular, we get the weak duality $\eqref{eqn:relaxed_OT} \ge \eqref{eqn:OT_separable_dual}$. This completes the proof. \qedhere
    \end{enumerate}
    \end{proof}

\subsection{The relative entropy of Markov probability measures}
The following result gives a variational representation of the relative entropy, specifically for the case when the probability measures at hand are Markov. It is used in the proof of \cref{thm:strong_duality}, and it highlights the duality between Markov probability measures and separable functions (cf. \cref{rem:markovian_assumptions}).
\begin{proposition} \label{prop:var_repr}
    Let $P$ and $Q$ be Markov probability measures on $\mathcal{X} \times \mathcal{Y}$. Then the relative entropy of $Q$ with respect to $P$ has the variational representations
    \begin{align*}
        D_{\text{KL}}(Q | P)
        &=
        \sup_{f \in C_b(\mathcal{X}_{1:2} \times \mathcal{Y}_{1:2}) \oplus \dots \oplus C_b(\mathcal{X}_{T-1:T} \times \mathcal{Y}_{T-1:T})} 
        \int f \mathrm{d} Q
        - \int e^{f} \mathrm{d} P + 1 
        =
        \sup_{f \in SC_b(\mathcal{X} \times \mathcal{Y})} 
        \int f \mathrm{d} Q
        - \int e^{f} \mathrm{d} P + 1.
    \end{align*}
\end{proposition}

\begin{proof}
	It is enough to consider the case when $Q \ll P$, since else $D_{\text{KL}}(Q | P) = + \infty$, and hence the first claim trivially holds. Therefore, suppose that $Q \ll P$, let $t \in \mathbb{T}$ and note that by, for example, \cite[Lemma 1.3]{Nutz2022} we have 
	\begin{align}
		D_{\text{KL}}(Q_{1:t, 1:t} | P_{1:t, 1:t}) 
		&= 
		\sup_{f \in C_b(\mathcal{X}_{1:t} \times \mathcal{Y}_{1:t})} 
		\int_{\mathcal{X}_{1:t} \times \mathcal{Y}_{1:t}} f \mathrm{d} Q_{1:t, 1:t} 
		- \log 
		\int_{\mathcal{X}_{1:t} \times \mathcal{Y}_{1:t}} e^f \mathrm{d} P_{1:t, 1:t} \nonumber \\ 
		&=
		\sup_{f \in C_b(\mathcal{X}_{1:t} \times \mathcal{Y}_{1:t})}
		\int_{\mathcal{X}_{1:t} \times \mathcal{Y}_{1:t}} 
		f 
		\mathrm{d} Q_{1:t, 1:t}
		- 
		\int_{\mathcal{X}_{1:t} \times \mathcal{Y}_{1:t}}
		e^f
		\mathrm{d} P_{1:t, 1:t} + 1, \label{eqn:prop_var_repr_pf0}
	\end{align}
	where the second equality follows from the identity $- \log z  = \sup_{\alpha \in \mathbb{R}} \alpha - e^\alpha z + 1$, $z > 0$.
	
	Let $t \in \{3, \dots, T \}$ and suppose that 
	\begin{equation} \label{lemma:var_repr_pf1}
		\begin{aligned}
			&D_{\text{KL}}(Q_{1:j, 1:j} | P_{1:j, 1:j}) \\
			&=
			\sup_{f \in C_b(\mathcal{X}_{1:2} \times \mathcal{Y}_{1:2}) \oplus \dots \oplus C_b(\mathcal{X}_{j-1:j} \times \mathcal{Y}_{j-1:j} )}
			\int_{\mathcal{X}_{1:j} \times \mathcal{Y}_{1:j}} 
			f \mathrm{d} Q_{1:j, 1:j} 
			-  \int_{\mathcal{X}_{1:j} \times \mathcal{Y}_{1:j}} 
			e^{f} \mathrm{d} P_{1:j, 1:j} + 1,
		\end{aligned}
	\end{equation}
	for $j \in \{2, \dots , t-1\}$; we will now show that the above holds also for $j=t$; we remind the reader that by \cref{lemma:disintegration_and_projection_of_dom_measures} (cf. item (i) in the first part) $Q_{1:t, 1:t} \ll P_{1:t, 1:t}$, since $Q \ll P$. By definition of the relative entropy,
	\begin{align*}
		&D_{\text{KL}}(Q_{1:t, 1:t} | P_{1:t, 1:t})
		= 
		\int_{\mathcal{X}_{1:t} \times \mathcal{Y}_{1:t}} 
		\log \frac{\mathrm{d} Q_{1:t, 1:t}}{\mathrm{d} P_{1:t, 1:t}} \mathrm{d} Q_{1:t, 1:t} \\
		&=
		D_{\text{KL}}(Q_{1:t-1, 1:t-1} | P_{1:t-1, 1:t-1})
		+
		\int_{\mathcal{X}_{t-1:t} \times \mathcal{Y}_{t-1:t}} 
		\log \frac{\mathrm{d} Q_{t, t}^{\mathcal{X}_{t-1}, \mathcal{Y}_{t-1}}}{\mathrm{d} P_{t, t}^{\mathcal{X}_{t-1}, \mathcal{Y}_{t-1}}} \mathrm{d} Q_{t-1:t, t-1:t} \\
		&=
		\sup_{f \in C_b(\mathcal{X}_{1:2} \times \mathcal{Y}_{1:2}) \oplus \dots \oplus C_b(\mathcal{X}_{t-2:t-1} \times \mathcal{Y}_{t-2:t-1})} 
		\bigg \{
		\int_{\mathcal{X}_{1:t-1} \times \mathcal{Y}_{1:t-1}}
		f \mathrm{d} Q_{1:t-1, 1:t-1}
		-  \int_{\mathcal{X}_{1:t-1} \times \mathcal{Y}_{1:t-1}} 
		e^{f} \mathrm{d} P_{1:t-1, 1:t-1} + 1 \bigg \} \\
		&\hspace{0.5cm} +
		\int_{\mathcal{X}_{t-1:t} \times \mathcal{Y}_{t-1:t}} \log \frac{\mathrm{d} Q_{t, t}^{\mathcal{X}_{t-1}, \mathcal{Y}_{t-1}}}{\mathrm{d} P_{t, t}^{\mathcal{X}_{t-1}, \mathcal{Y}_{t-1}}} \mathrm{d} Q_{t-1:t, t-1:t},
	\end{align*}
	where the second equality follows from \cref{lemma:disintegration_and_projection_of_dom_measures} (cf. \cref{eqn:RN_derivative_disintegration}). Let $f_t := \log \chi $ for the non-negative and Borel-measurable function $\chi$ on $\mathcal{X}_{t-1:t} \times \mathcal{Y}_{t-1:t}$ given by \cref{lemma:disintegration_and_projection_of_dom_measures} (cf. item (ii) in the first part). It satisfies
	\begin{align*}
		\int_{\mathcal{X}_{t-1:t} \times \mathcal{Y}_{t-1:t}} 
		\log \frac{\mathrm{d} Q_{t, t}^{\mathcal{X}_{t-1}, \mathcal{Y}_{t-1}}}{\mathrm{d} P_{t, t}^{\mathcal{X}_{t-1}, \mathcal{Y}_{t-1}}} 
		\mathrm{d} Q_{t-1:t, t-1:t}
		=
		\int_{\mathcal{X}_{t-1:t} \times \mathcal{Y}_{t-1:t}} 
		f_t 
		\mathrm{d} Q_{t-1:t, t-1:t},
	\end{align*}
    since it is a version of the Radon-Nikodym derivative $\mathrm{d} Q_{t,t}^{\mathcal{X}_{t-1}, \mathcal{Y}_{t-1}}/ \mathrm{d} P_{t,t}^{\mathcal{X}_{t-1}, \mathcal{Y}_{t-1}}$ $Q_{t-1, t-1}$-a.e., and\\ $\int_{\mathcal{X}_t \times \mathcal{Y}_t} e^{f_t} \mathrm{d} P_{t,t}^{\mathcal{X}_{t-1}, \mathcal{Y}_{t-1}} = 1$ $P_{t-1, t-1}$-a.e. on $\mathcal{X}_{t-1} \times \mathcal{Y}_{t-1}$. It follows that 
	\begin{align*}
		\int_{\mathcal{X}_{1:t} \times \mathcal{Y}_{1:t}} e^{f + f_t} \mathrm{d} P_{1:t, 1:t}
		=
		\int_{\mathcal{X}_{1:t-1} \times \mathcal{Y}_{1:t-1}}
		e^{f} \mathrm{d}P_{1:t-1, 1:t-1}, \quad f \in C_b(\mathcal{X}_{1:t-1} \times \mathcal{Y}_{1:t-1}),
	\end{align*}
	and hence 
	\begin{align*}
		&D_{\text{KL}}( Q_{1:t, 1:t} | P_{1:t, 1:t}) \\
		&\le
		\sup_{\substack{f \in C_b(\mathcal{X}_{1:2} \times \mathcal{Y}_{1:2}) \oplus \dots \oplus C_b(\mathcal{X}_{t-2:t-1} \times \mathcal{Y}_{t-2:t-1}), \\ f_t \text{ meas. on } \mathcal{X}_{t-1:t} \times \mathcal{Y}_{t-1:t} \text{ s.t. } \int_{\mathcal{X}_t \times \mathcal{Y}_t} \hspace{-0.25cm} e^{f_t} \mathrm{d} P_{t,t}^{\mathcal{X}_{t-1}, \mathcal{Y}_{t-1}} < + \infty}} 
		\int_{\mathcal{X}_{1:t} \times \mathcal{Y}_{1:t}}  \hspace{-0.5cm}
		f + f_t\mathrm{d} Q_{1:t, 1:t}
		-  \int_{\mathcal{X}_{1:t} \times \mathcal{Y}_{1:t}} \hspace{-0.5cm}
		e^{f + f_t} \mathrm{d} P_{1:t, 1:t} + 1 \\
		&=
		\sup_{\substack{f \in C_b(\mathcal{X}_{1:2} \times \mathcal{Y}_{1:2}) \oplus \dots \oplus C_b(\mathcal{X}_{t-2:t-1} \times \mathcal{Y}_{t-2:t-1}), \\ 
				f_t \text{ meas. and bdd. on }  \mathcal{X}_{t-1:t} \times \mathcal{Y}_{t-1:t} }}
		\int_{\mathcal{X}_{1:t} \times \mathcal{Y}_{1:t}}  \hspace{-0.5cm}
		f + f_t\mathrm{d} Q_{1:t, 1:t}
		-  \int_{\mathcal{X}_{1:t} \times \mathcal{Y}_{1:t}} \hspace{-0.5cm}
		e^{f + f_t} \mathrm{d} P_{1:t, 1:t} + 1 \\
		&=
		\sup_{\substack{f \in C_b(\mathcal{X}_{1:2} \times \mathcal{Y}_{1:2}) \oplus \dots \oplus C_b(\mathcal{X}_{t-1:t} \times \mathcal{Y}_{t-1:t}) }} 
		\int_{\mathcal{X}_{1:t} \times \mathcal{Y}_{1:t}}  \hspace{-0.5cm}
		f \mathrm{d} Q_{1:t, 1:t}
		-  \int_{\mathcal{X}_{1:t} \times \mathcal{Y}_{1:t}} \hspace{-0.5cm}
		e^{f } \mathrm{d} P_{1:t, 1:t} + 1,
	\end{align*}
	where the inequality given in the definition of the first feasible set is assumed to hold $P_{t-1,t-1}$-a.e. on $\mathcal{X}_{t-1} \times \mathcal{Y}_{t-1}$. The first equality follows from monotone and dominated convergence, while the second equality is due to Lusin's theorem. Application of \eqref{eqn:prop_var_repr_pf0} and the inclusion $C_b(\mathcal{X}_{1:2} \times \mathcal{Y}_{1:2}) \oplus \dots \oplus C_b(\mathcal{X}_{t-1:t} \times \mathcal{Y}_{t-1:t}) \subseteq C_b(\mathcal{X}_{1:t} \times \mathcal{Y}_{1:t})$ then gives that \eqref{lemma:var_repr_pf1} holds also for $j=t$; the result for general $j \in \mathbb{T}_{\backslash 1}$ follows by induction. Combining this with \eqref{eqn:prop_var_repr_pf0} for $t = T$ and the inclusions
	\begin{align*}
		C_b(\mathcal{X}_{1:2} \times \mathcal{Y}_{1:2}) \oplus \dots \oplus C_b(\mathcal{X}_{T-1:T} \times \mathcal{Y}_{T-1:T})
		\subseteq 
		SC_b(\mathcal{X} \times \mathcal{Y})
		\subseteq
		C_b(\mathcal{X} \times \mathcal{Y}), 
	\end{align*}
	yields the second representation given in the assertion.  
\end{proof}

    \section{Additional proofs} \label{app:additional proofs}

    Below follow the proofs that were omitted earlier. 
    
    \begin{proof}[Proof of \cref{lemma:new_reference_measure_is_markov}.]
    Note that boundedness of the function $f$ implies that $e^{-f} > 0$ on $\mathcal{X} \times \mathcal{Y}$, and hence the scaling parameter $\alpha_f$ is non-zero; this shows the measure $R$ is well-defined. Moreover, it is immediate that $\int \mathrm{d} R = 1$, which shows that $R$ is indeed a probability measure on $\mathcal{X} \times \mathcal{Y}$. It remains to show that it is Markov, that is, that for $t \in \{3, 4, \dots, T\}$ its regular conditional probabilities $R_{t,t}^{\mathcal{X}_{1:t-1}, \mathcal{Y}_{1:t-1}}$, satisfying the standard disintegration \eqref{eqn:standard_disintegration}, $R_{1:t-1, 1:t-1}$-a.e. are independent of the variables $(x_{1:t-2}, y_{1:t-2}) \in \mathcal{X}_{1:t-2} \times \mathcal{Y}_{1:t-2}$.

    Let $f_j : \mathcal{X}_{j-1:j} \times \mathcal{Y}_{j-1:j} \rightarrow \mathbb{R}$, $j \in \mathbb{T}_{\backslash 1}$, be bounded and integrable functions such that $f = \sum_{j=2}^T f_j$. Then fix $t \in \{3, 4, \dots, T\}$, and recall that the regular conditional probability $R_{t,t}^{\mathcal{X}_{1:t-1}, \mathcal{Y}_{1:t-1}}$ satisfies (see, for example, \cite[Theorem 8.5]{Kallenberg2021}),
    \begin{align} \label{eqn:lemma_new_reference_measure_is_markovpf2}
        R_{1:t-1, 1:t-1} \otimes 
        R_{t,t}^{\mathcal{X}_{1:t-1}, \mathcal{Y}_{1:t-1}}
        &=
         R_{1:t, 1:t}.
    \end{align}
    We proceed by computing the joint laws in \eqref{eqn:lemma_new_reference_measure_is_markovpf2} and obtain
    \begin{align*}
        R_{1:t,1:t} 
        =
        \alpha_f^{-1}
        e^{-\sum_{j=2}^t f_j}
      	\bigg(
        \int_{\mathcal{X}_{t+1:T} \times \mathcal{Y}_{t+1:T}} \hspace{-1cm}
        e^{-\sum_{j=t+1}^T f_j}
        \mathrm{d} P_{t+1:T, t+1:T}^{\mathcal{X}_t, \mathcal{Y}_t} \bigg)
        P_{1:t, 1:t},
    \end{align*}
    using the Markov property of the reference measure $P$, and similarly for $R_{1:t-1,1:t-1}$. Inserting the expressions for the laws $R_{1:t-1, 1:t-1}$ and $R_{1:t, 1:t}$ into \cref{eqn:lemma_new_reference_measure_is_markovpf2} yields
    \begin{align*}
        \bigg(  
            \int_{\mathcal{X}_{t:T} \times \mathcal{Y}_{t:T}} \hspace{-0.5cm}
                e^{-\sum_{j=t}^{T} f_j}  
                \mathrm{d} P_{t:T, t:T}^{\mathcal{X}_{t-1}, \mathcal{Y}_{t-1}}
        \bigg)
        R_{t,t}^{\mathcal{X}_{1:t-1}, \mathcal{Y}_{1:t-1}}
       =
        e^{-f_t}
        \bigg(  
            \int_{\mathcal{X}_{t+1:T} \times \mathcal{Y}_{t+1:T}} \hspace{-0.9cm}
                e^{-\sum_{j=t+1}^{T} f_j}  
                \mathrm{d} P_{t+1:T, t+1:T}^{ \mathcal{X}_{t}, \mathcal{Y}_{t}}
        \bigg)
        P_{t,t}^{\mathcal{X}_{t-1}, \mathcal{Y}_{t-1}},
    \end{align*}
    using again that the reference measure $P$ is Markov. Since the parenthesis on the left-hand side is a function of the variables $(x_{t-1}, y_{t-1}) \in \mathcal{X}_{t-1} \times \mathcal{Y}_{t-1}$, and since the product of the factor $e^{-f_t}$ and the parenthesis on the right-hand side is a function of the variables $(x_{t-1:t}, y_{t-1:t}) \in \mathcal{X}_{t-1:t} \times \mathcal{Y}_{t-1:t}$, this shows that the regular conditional probability $R_{t,t}^{\mathcal{X}_{1:t-1}, \mathcal{Y}_{1:t-1}}$, $R_{1:t-1, 1:t-1}$-a.e. is independent of the variables $(x_{1:t-2}, y_{1:t-2}) \in \mathcal{X}_{1:t-2} \times \mathcal{Y}_{1:t-2}$. Hence the probability measure $R$ is Markov.
\end{proof}

    \begin{proof}[Proof of \cref{prop:properties_relaxed_bicausal_cpls_general_marginals}.]
    We start by showing the equivalence results. To this end, let  $\pi \in \mathcal{P}(\mathcal{X} \times \mathcal{Y})$.
    \begin{itemize}
        \item[(i)$\Leftrightarrow$(ii):] Suppose that $\pi \in \Pi_{\text{rbc}}(\mu, \nu)$ and note that the equality $\pi_{t-1:t, 0} = \mu_{t-1:t}$ yields that $\pi_{t,0}^{\mathcal{X}_{t-1}, \mathcal{Y}_0} = \mu_t^{\mathcal{X}_{t-1}}$ $\mu_{t-1}$-a.e. for $t \in \mathbb{T}_{\backslash 1}$, and similarly along the other coordinate. This, together with \eqref{eqn:def_relaxed_bicausal}, gives \eqref{eqn:lemma_properties_relaxed_bicausal_cpls_general_marginals},  which shows (i)$\Rightarrow$(ii). Then suppose that $\pi$ satisfies \eqref{eqn:lemma_properties_relaxed_bicausal_cpls_general_marginals}, and note that for $t \in \mathbb{T}_{\backslash 1}$ the right-hand side of \eqref{eqn:lemma_properties_relaxed_bicausal_cpls_general_marginals_mut} is independent of the variables $y_{t-1} \in \mathcal{Y}_{t-1}$. Therefore, so is the left-hand side; this gives \eqref{eqn:def_relaxed_bicausal_causal}. By similar arguments we get that \eqref{eqn:lemma_properties_relaxed_bicausal_cpls_general_marginals_nut} implies  \eqref{eqn:def_relaxed_bicausal_anticausal}, and hence the measure $\pi$ is relaxed bicausal. Combining \eqref{eqn:lemma_properties_relaxed_bicausal_cpls_general_marginals_mut} with \eqref{eqn:def_relaxed_bicausal_causal}, and \eqref{eqn:lemma_properties_relaxed_bicausal_cpls_general_marginals_nut} with \eqref{eqn:def_relaxed_bicausal_anticausal} gives together with \eqref{eqn:lemma_properties_relaxed_bicausal_cpls_general_marginals_mu0} and \eqref{eqn:lemma_properties_relaxed_bicausal_cpls_general_marginals_nu0} that $\pi$ belongs to the set $\Pi_{\text{r}}(\mu, \nu)$, therefore also to the set $\Pi_{\text{rbc}}(\mu, \nu)$. This shows (ii)$\Rightarrow$(i).
        \item[(ii)$\Leftrightarrow$(iii):] Equations \eqref{eqn:lemma_properties_relaxed_bicausal_cpls_general_marginals_mut} and \eqref{eqn:lemma_properties_relaxed_bicausal_cpls_general_marginals_nut} are equivalent to
    	\begin{subequations} \label{eqn:lemma_properties_relaxed_bicausal_cpls_general_marginals_pf2}
    		\begin{align}
    			&\pi_{t-1, t-1}
    			\otimes
    			\mu_t^{\mathcal{X}_{t-1}}
    			=
    			\pi_{t-1:t, t-1}, \label{eqn:lemma_properties_relaxed_bicausal_cpls_general_marginals_pf2a} && t \in \mathbb{T}_{\backslash 1}, \\
    			&\pi_{t-1, t-1}
    			\otimes
    			\nu_t^{\mathcal{Y}_{t-1}}
    			=
    			\pi_{t-1, t-1:t},
    			 && t \in \mathbb{T}_{\backslash 1}, \label{eqn:lemma_properties_relaxed_bicausal_cpls_general_marginals_pf2b}
    		\end{align}
    	\end{subequations}
        where \eqref{eqn:lemma_properties_relaxed_bicausal_cpls_general_marginals_pf2a} implies that 
    	\eqref{eqn:lemma_properties_relaxed_bicausal_cpls_general_marginals2a} holds, and  \eqref{eqn:lemma_properties_relaxed_bicausal_cpls_general_marginals_pf2b} implies that 
    	\eqref{eqn:lemma_properties_relaxed_bicausal_cpls_general_marginals2b} holds --- this shows (ii)$\Rightarrow$(iii). The reverse direction follows from the fact that continuous functions are point separating on $\mathcal{P}(\mathcal{X}_{t-1:t} \times \mathcal{Y}_{t-1})$ and $\mathcal{P}(\mathcal{X}_{t-1} \times \mathcal{Y}_{t-1:t})$ (see, for example, \cite[Theorem 1.2]{Billingsley1999}); indeed, this yields that \eqref{eqn:lemma_properties_relaxed_bicausal_cpls_general_marginals2a} implies \eqref{eqn:lemma_properties_relaxed_bicausal_cpls_general_marginals_pf2a}, and that  \eqref{eqn:lemma_properties_relaxed_bicausal_cpls_general_marginals2b} implies \eqref{eqn:lemma_properties_relaxed_bicausal_cpls_general_marginals_pf2b}.
    \end{itemize}

    	We proceed by showing convexity of the set $\Pi_{\text{rbc}}(\mu, \nu)$. Let $\hat{\pi}, \tilde{\pi} \in \Pi_{\text{rbc}}(\mu, \nu)$ be such that $\hat{\pi} \neq \tilde{\pi}$, let $\lambda \in (0,1)$ and define another probability measure via $\pi := \lambda \hat{\pi} + (1-\lambda) \tilde{\pi}$. Convexity of the set $\Pi_{\text{r}}(\mu, \nu)$ (cf. \cref{lemma:relaxed_cpls_is_cvx_compact}) directly yields that the measure $\pi \in \Pi_{\text{r}}(\mu, \nu)$, and it remains to show that $\pi$ is relaxed bicausal. Since $\hat{\pi}, \tilde{\pi} \in \Pi_{\text{rbc}}(\mu, \nu)$, item (ii) gives that 
    	\begin{align*}
    		&\hat{\pi}_{t-1, t-1}
    		\otimes
    		\mu_{t}^{\mathcal{X}_{t-1}}
    		=
    		\hat{\pi}_{t-1:t, t-1}, && t \in \mathbb{T}_{\backslash 1},\\
    		&\tilde{\pi}_{t-1, t-1}
    		\otimes
    		\mu_{t}^{\mathcal{X}_{t-1}}
    		=
    		\tilde{\pi}_{t-1:t, t-1}, && t \in \mathbb{T}_{\backslash 1},
    	\end{align*}
    	and similarly for the other given marginal $\nu$. Scaling the first row with $\lambda$ and adding to it a multiple $(1 - \lambda)$ of the second row then yields, using the linearity of marginal projections, \eqref{eqn:lemma_properties_relaxed_bicausal_cpls_general_marginals_pf2a}, from which \cref{eqn:lemma_properties_relaxed_bicausal_cpls_general_marginals_mut} follows. Analogous arguments gives  \eqref{eqn:lemma_properties_relaxed_bicausal_cpls_general_marginals_nut}, which, using that item (ii) implies item (i), shows that the set $\Pi_{\text{rbc}}(\mu, \nu)$ is indeed convex.

    	We now show weak compactness of the set  $\Pi_{\text{rbc}}(\mu, \nu)$. Fix kernels $\tilde{\mu}_t^{\mathcal{X}_{t-1}}: \mathcal{X}_{t-1} \rightarrow \mathcal{P}(\mathcal{X}_t)$ and $\tilde{\nu}_t^{\mathcal{Y}_{t-1}} : \mathcal{Y}_{t-1} \rightarrow \mathcal{P}(\mathcal{Y}_t)$ such that $\tilde{\mu}_t^{\mathcal{X}_{t-1}} = \mu_t^{\mathcal{X}_{t-1}}$ $\mu_{t-1}$-a.e. and  $\tilde{\nu}_t^{\mathcal{Y}_{t-1}} = \nu_t^{\mathcal{Y}_{t-1}}$ $\nu_{t-1}$-a.e., respectively, and note that the maps
    	\begin{subequations} \label{eqn:lemma_properties_relaxed_bicausal_cpls_general_marginals_pf3}
    		\begin{align}
    			\mathcal{X}_{t-1} &\ni x_{t-1} 
    			\mapsto 
    			\tilde{\mu}_t^{x_{t-1}} \in \mathcal{P}(\mathcal{X}_t), && t \in \mathbb{T}_{\backslash 1}, \label{eqn:lemma_properties_relaxed_bicausal_cpls_general_marginals_pf3a} \\
    			\mathcal{Y}_{t-1} &\ni y_{t-1}
    			\mapsto 
    			\tilde{\nu}_t^{y_{t-1}} \in \mathcal{P}(\mathcal{Y}_t), && t \in \mathbb{T}_{\backslash 1},
    			\label{eqn:lemma_properties_relaxed_bicausal_cpls_general_marginals_pf3b}
    		\end{align}
    	\end{subequations}
    	are merely measurable, using the Euclidean topologies $\tau^E_{\mathcal{X}}$ and $\tau^E_{\mathcal{Y}}$ on $\mathcal{X}$ and $\mathcal{Y}$. We would like them to be continuous, and to this end we strengthen the topologies on each of the domains $\mathcal{X}_{t-1}$: By \cite[Theorem 13.11]{Kechris1995} there exists for each $t \in \mathbb{T}_{\backslash 1}$ a Polish topology $\tau_{\mathcal{X}_{t-1}}$ on $\mathcal{X}_{t-1}$, which is stronger than the Euclidean topology $\tau_{\mathcal{X}_{t-1}}^E$, such that the function \eqref{eqn:lemma_properties_relaxed_bicausal_cpls_general_marginals_pf3a} is continuous, and such that the Borel sets of $\tau_{\mathcal{X}_{t-1}}$ are the same as the Borel sets of the Euclidean topology $\tau_{\mathcal{X}_{t-1}}^E$; we keep the Euclidean topology on $\mathcal{X}_T$. Using this family of Polish topologies, we may define a new Polish topology $\tau_{\mathcal{X}}$ on the product space $\mathcal{X}$ as the product topology of the members of this family.
        Note that its Borel sets are the same as the Borel sets of the Euclidean topology $\tau_{\mathcal{X}}^E$ (cf. \cite[p. 68]{Kechris1995}), and hence the marginal law $\mu$ is a probability measure on $(\mathcal{X}, \tau_{\mathcal{X}})$. Moreover, note that $\tau_{\mathcal{X}}$ is stronger than $\tau_{\mathcal{X}}^E$. By a completely analogous argument we obtain a stronger Polish product topology $\tau_{\mathcal{Y}}$ on $\mathcal{Y}$ such that the functions \eqref{eqn:lemma_properties_relaxed_bicausal_cpls_general_marginals_pf3b} are continuous and such that the law $\nu$ is a probability measure on $(\mathcal{Y}, \tau_{\mathcal{Y}})$.

    	Let the weak topology on $\mathcal{P}(\mathcal{X} \times \mathcal{Y})$ induced by $\tau_\mathcal{X} \times \tau_\mathcal{Y}$ be denoted by $\Sigma$, and note that it follows from \cref{lemma:relaxed_cpls_is_cvx_compact} that the set $\Pi_{\text{r}}(\mu, \nu)$ is $\Sigma$-compact. In order to show that $\Pi_{\text{rbc}}(\mu, \nu) \subset \Pi_{\text{r}}(\mu, \nu)$ is $\Sigma$-compact, it is therefore enough to show that it is $\Sigma$-closed. Let $t \in \mathbb{T}_{\backslash 1}$ and note that functions $a_t \in C_b(\mathcal{X}_{t-1:t} \times \mathcal{Y}_{t-1}, \tau_\mathcal{X}^E \times \tau_\mathcal{Y}^E)$ and $b_t \in C_b(\mathcal{X}_{t-1} \times \mathcal{Y}_{t-1:t}, \tau_\mathcal{X}^E \times \tau_\mathcal{Y}^E)$ are also $\tau_\mathcal{X} \times \tau_\mathcal{Y}$-continuous; combining this with continuity of the maps \eqref{eqn:lemma_properties_relaxed_bicausal_cpls_general_marginals_pf3} when $\mathcal{X}$ and $\mathcal{Y}$ are given the topologies $\tau_{\mathcal{X}}$ and $\tau_{\mathcal{Y}}$, respectively, yields that the functions 
    	\begin{align*}
    		\mathcal{X} \times \mathcal{Y}
    		\ni
    		(x, y) 
    		&\mapsto 
    		a_t(x_{t-1:t}, y_{t-1})
    		-
    		\int_{\mathcal{X}_t} 
    		a_t(x_{t-1}, \tilde{x}_t, y_{t-1})
    		\tilde{\mu}_t^{x_{t-1}}(\mathrm{d} \tilde{x}_t), \\
    		\mathcal{X} \times \mathcal{Y}
    		\ni
    		(x, y) 
    		&\mapsto 
    		b_t(x_{t-1}, y_{t-1:t})
    		-
    		\int_{\mathcal{Y}_t} 
    		b_t(x_{t-1}, y_{t-1}, \tilde{y}_t)
    		\tilde{\nu}_t^{y_{t-1}}(\mathrm{d} \tilde{y}_t), 
    	\end{align*}
    	are $\tau_\mathcal{X} \times \tau_\mathcal{Y}$-continuous (see, for example, \cite[Proposition 7.30]{BertsekasShreve1978}). Moreover, recall that any $\pi \in \Pi_{\text{r}}(\mu, \nu)$ satisfies equations \eqref{eqn:lemma_properties_relaxed_bicausal_cpls_general_marginals_mu0} and \eqref{eqn:lemma_properties_relaxed_bicausal_cpls_general_marginals_nu0}, and hence, by \cref{prop:properties_relaxed_bicausal_cpls_general_marginals} (cf. the equivalence between item (i) and item (iii)) we know that the set $\Pi_{\text{rbc}}(\mu, \nu)$ is the intersection of the sets
    	\begin{align*}
    		\bigg \{
    		\pi \in \Pi_{\text{r}}(\mu, \nu) : 
    		\int_{\mathcal{X}_{t-1:t} \times \mathcal{Y}_{t-1}} \hspace{-0.1cm} \bigg[ a_t - \int_{\mathcal{X}_t} \hspace{-0.1cm} a_t \mathrm{d} \tilde{\mu}_t^{\mathcal{X}_{t-1}}  \bigg] \mathrm{d} \pi_{t-1:t,t-1} 
    		=
            0
            =
    		\int_{\mathcal{X}_{t-1} \times \mathcal{Y}_{t-1:t}} \hspace{-0.1cm} \bigg[ b_t - \int_{\mathcal{Y}_t} \hspace{-0.1cm} b_t \mathrm{d} \tilde{\nu}_t^{\mathcal{Y}_{t-1}}  \bigg] \mathrm{d} \pi_{t-1,t-1:t}
    		\bigg \},
    	\end{align*}
    	where $t \in \mathbb{T}_{\backslash 1}$ and where the functions $a_t$ and $b_t$ run through the sets $C_b(\mathcal{X}_{t-1:t} \times \mathcal{Y}_{t-1}, \tau_{\mathcal{X}}^E \times \tau_{\mathcal{Y}}^E)$ and $C_b(\mathcal{X}_{t-1} \times \mathcal{Y}_{t-1:t}, \tau_{\mathcal{X}}^E \times \tau_{\mathcal{Y}}^E)$, respectively. Since the functions given within the square brackets are continuous with respect to the topology $\tau_{\mathcal{X}} \times \tau_{\mathcal{Y}}$, sets of the above form are $\Sigma$-closed; it follows that $\Pi_{\text{rbc}}(\mu, \nu)$ is $\Sigma$-closed, and hence it is $\Sigma$-compact. Compactness in the weak topology on $\mathcal{P}(\mathcal{X} \times \mathcal{Y})$ induced by the original Euclidean topology  $\tau_\mathcal{X}^E \times \tau_\mathcal{Y}^E$ on $\mathcal{X} \times \mathcal{Y}$ follows from this, together with the inclusion $C_b(\mathcal{X} \times \mathcal{Y}, \tau_{\mathcal{Y}}^E \times \tau_{\mathcal{Y}}^E) \subseteq C_b(\mathcal{X} \times \mathcal{Y}, \tau_{\mathcal{Y}} \times \tau_{\mathcal{Y}})$.
    \end{proof}

\begin{remark}
    To the best of our knowledge, the idea of strengthening the topology to achieve continuity of the maps \eqref{eqn:lemma_properties_relaxed_bicausal_cpls_general_marginals_pf3} was in a COT context pioneered in the proof of \cite[Lemma A.1]{AcciaioBackhoffJia2021}. We remark that their lines of argument were slightly different than ours, since they viewed their respective analogues of the maps \eqref{eqn:lemma_properties_relaxed_bicausal_cpls_general_marginals_pf3} collectively as a function from $\mathcal{X}$ into the Polish space $\mathcal{P}(\mathcal{X}_{2:T}) \times \dots \times \mathcal{P}(\mathcal{X}_{T})$, and thereby directly obtained a new, stronger Polish topology on the product space $\mathcal{X}$ as a whole. We, on the other hand, strengthen for $t \in \mathbb{T}_{\backslash 1}$ the topology on each space $\mathcal{X}_{t-1}$ individually, before equipping the product space $\mathcal{X}$ with the corresponding product topology --- this is because our \cref{lemma:relaxed_cpls_is_cvx_compact} requires that $\mathcal{X}$ (and $\mathcal{Y}$) has the product topology. Note that this strategy hinges on the fact that the maps \eqref{eqn:lemma_properties_relaxed_bicausal_cpls_general_marginals_pf3} have non-overlapping domains.
\end{remark}

\begin{proof}[Proof of \cref{lemma:dualspaces_subsets}]
	Let $t \in \mathbb{T}_{\backslash 1}$. By definition we have $\mathcal{F}_{\mu, t} \subseteq L_b^1(\mathcal{X}_{t-1:t} \times \mathcal{Y}_{t-1})$ and $\mathcal{G}_{\nu, t} \subseteq L_b^1(\mathcal{X}_{t-1} \times \mathcal{Y}_{t-1:t})$, and the second inclusion follows.

	Then note that every element of the set $SL^1_b(\mathcal{X})$ also belongs to the set $\mathcal{F}$; indeed, for any function $f \in SL_b^1(\mathcal{X})$, let the functions $f_2 \in  L_b^1(\mathcal{X}_{1:2}), \dots ,f_T \in  L_b^1(\mathcal{X}_{T-1:T})$ be such that $f = \sum_{t=2}^T f_t$, and define a family of functions $a_1 \in L_b^1(\mathcal{X}_1), a_2 \in L_b^1(\mathcal{X}_{1:2}), \dots, a_T \in L_b^1(\mathcal{X}_{T-1:T})$ recursively by $a_T := f_T$ and
	\begin{align*}
		a_t &:= f_t 
		+ \int_{\mathcal{X}_{t+1}} 
        a_{t+1} 
		\mathrm{d} \tilde{\mu}_{t+1}^{\mathcal{X}_t}, \quad t \in \{2, \dots , T-1\}, \\
		a_1 &:= 
		\int_{\mathcal{X}_{2}} 
		a_2
		\mathrm{d} \tilde{\mu}_{2}^{\mathcal{X}_1}.
	\end{align*}
    Then 
	\begin{align*}
		a_1 + \sum_{t=2}^T a_t - \int_{\mathcal{X}_{t}} a_t \mathrm{d} \tilde{\mu}_t^{\mathcal{X}_{t-1}} = \sum_{t=2}^T f_t,
	\end{align*}
	which shows that the function $f$ belongs to the set $\mathcal{F}$. Similar arguments along the $\mathcal{Y}$-coordinates shows that any element of the set $SL_b^{1}(\mathcal{Y})$ belongs to the set $\mathcal{G}$. The first inclusion follows. 
\end{proof}

\bibliographystyle{siam}
\bibliography{references}
    
\end{document}